\documentclass[11pt,a4paper]{article}
\usepackage[margin=28mm]{geometry}
\usepackage{amsmath,amssymb,amsthm}
\newtheorem{thm}{Theorem}[section]
\newtheorem{prop}[thm]{Proposition}
\newtheorem{cor}[thm]{Corollary}
\newtheorem{lem}[thm]{Lemma}
\theoremstyle{definition}
\newtheorem{ex}[thm]{Example}
\newtheorem{rem}[thm]{Remark}
\newcommand{\tabloidthreetwo}[5]{%
  \begin{array}{|c c c|}\hline
    #1&#2&#3\\\hline
    \multicolumn{2}{|c|}{#4\quad #5}&\multicolumn{1}{c}{}\\\cline{1-2}
  \end{array}}
\newcommand{\tabloidtwoone}[3]{%
  \begin{array}{|c c|}\hline
    #1&#2\\\hline
    \multicolumn{1}{|c|}{#3}&\multicolumn{1}{c}{}\\\cline{1-1}
  \end{array}}
\newcommand{\tabloidthreeone}[4]{%
  \begin{array}{|c c c|}\hline
    #1&#2&#3\\\hline
    \multicolumn{1}{|c|}{#4}&\multicolumn{2}{c}{}\\\cline{1-1}
  \end{array}}
\newcommand{\tabloidtwotwo}[4]{%
  \begin{array}{|c c|}\hline
    #1&#2\\\hline
    #3&#4\\\hline
  \end{array}}

\newcommand{\C}{\mathbb C}
\newcommand{\Irr}{\operatorname{Irr}}
\newcommand{\tr}{\operatorname{tr}}

\title{Orthogonal $*$-bases in full symmetry classes of tensors}
\author{Mohammad Shahryari\\[3pt]\small  Sultan Qaboos University, Oman}
\date{}
\begin{document}
\maketitle

\begin{abstract}
The orthogonal $*$-basis problem for higher symmetry classes of tensors goes back more than fifty years. In this paper, we investigate the existence
of orthogonal $*$-bases for full symmetry classes of tensors associated with irreducible characters of the symmetric group $S_m$.
We establish a necessary arithmetic condition for the existence of such bases by means of the integral structure of Specht modules.

Our main result shows that, for every fixed dimension of $V$, all sufficiently large $m$, and any non-linear irreducible character $\chi$ of $S_m$, the associated symmetry class $V_\chi(S_m)$ does not admit  orthogonal $*$-basis. More generally, when either the number of rows or the number of columns of the corresponding partitions is bounded, we settle the problem with at most finitely many exceptions.

We also prove that, for arbitrary $m$, a non-zero full symmetry class admits an orthogonal $*$-basis if and only if its associated character is linear, for several infinite families of partitions, including rectangular partitions, hooks, partitions whose parts greater than one are pairwise distinct, and partitions with at most three rows or at most eleven columns. Finally, we establish the same conclusion for all partitions of $m\leq 50$ and formulate two conjectures, either of which would give a complete solution to the problem.
\end{abstract}



\section{Introduction}
Let $V$ be a finite-dimensional complex inner product space with a fixed orthonormal basis. A full symmetry class of tensors is the image of the symmetrizer associated with an irreducible character of $S_m$ acting on $V^{\otimes m}$. The images of the ordinary basis tensors span this class. We ask when some of these images form an orthogonal basis. Such a basis is called an orthogonal $*$-basis. For the principal and sign characters it exists whenever the class is non-zero. Our question concerns the other irreducible characters.

More than fifty-five years have passed since Stephen Pierce studied the basis problem for higher-degree characters in 1970, \cite{pierce}. Russell Merris subsequently formulated the problem of choosing a basis within each orbital subspace and constructed an orthogonal basis in a special case, \cite{m76}. In 1986 Marvin Marcus and John Chollet explicitly raised the existence question for a whole higher symmetry class, \cite{mc}. Here the word \emph{higher} refers to the degree of the character. To the best of the author's knowledge, a complete answer for the individual non-linear characters of $S_m$ is still open.

Holmes in \cite{h95} showed that for a $2$-transitive group acting on at least three letters, with $\dim V\ge2$, the whole tensor power has no orthogonal basis of standard symmetrized tensors taken over all characters. For $S_m$ his proof uses the character corresponding to the partition $(m-1,1)$. Bessenrodt, Pournaki and Reifegerste,\cite{bpr}, proved non-existence for the conjugate hook $(2,1^{m-2})$. Dias da Silva and Torres \cite{dt} studied the orthogonal dimension of a critical orbital set, the largest number of mutually orthogonal tensors it contains. Torres and Silva in \cite{ts12} related this number to constant-weight codes for hook partitions. Dias da Silva, Rodrigues, Silva and Torres in \cite{ds17} constructed bases of critical orbital spaces indexed by standard tableaux and studied their realization as Specht modules.

The author first studied symmetry classes of tensors  in his master's thesis, around 30 years ago. His earlier paper, \cite{s}, gave a numerical necessary condition for an orthogonal $*$-basis. After many years away from the subject, he returned to the problem out of curiosity about whether artificial intelligence could help answer it. In the course of  discussion, the author  was assisted by OpenAI's public model GPT-6.2(6.3) Astra to develop the proofs and the verification programs. The arguments have been simplified by the author so that the reader can understand them easily.

Here is the core idea of our work: for a sequence $\alpha=(\alpha_1, \ldots, \alpha_m)$, write $O_\alpha$ for its $S_m$-orbit (see the next section for details).  There are $N=|O_\alpha|$ decomposable tensors $e^{\otimes}_{\beta}$ indexed by this orbit. Their images under the symmetrizer $S_{\chi^{\lambda}}$ span an orbital subspace $V^*_{\alpha}$ of dimension $D$, and each image $e^*_{\beta}$  has squared norm $D/N$. Suppose that for some $B\subseteq O_\alpha$ the family $(e^*_\beta)_{\beta\in B}$ forms an orthogonal basis of $V^*_\alpha$. Let $\mathbf p$ and $\mathbf q$ be any two tensors in $V^*_\alpha$. In the basis of decomposable tensors indexed by $O_\alpha$, write
$$
 \mathbf p=\sum_{\beta\in O_\alpha}p_\beta e_\beta^\otimes,
 \qquad
 \mathbf q=\sum_{\beta\in O_\alpha}q_\beta e_\beta^\otimes.
$$
Since $e^*_\beta$ is the orthogonal projection of $e_\beta^\otimes$ onto $V^*_\alpha$, we have $\langle\mathbf p,e^*_\beta\rangle=p_\beta$
and $\langle\mathbf q,e^*_\beta\rangle=q_\beta$. Each $e^*_\beta$ has squared norm $D/N$, so Parseval's identity in the chosen orthogonal
basis gives
$$
 \frac{D}{N}\langle\mathbf p,\mathbf q\rangle
 =\sum_{\beta\in B}p_\beta\overline{q_\beta}.
$$

The main idea is to choose $\mathbf p$ and $\mathbf q$ whose coefficients $p_\beta$ and $q_\beta$ are integers. The sum on the right is then an
integer. Hence the existence of an orthogonal $*$-basis requires
$$
 N\mid D\langle\mathbf p,\mathbf q\rangle
$$
for every such pair. This divisibility condition can be tested without knowing $B$, since $\langle\mathbf p,\mathbf q\rangle$ can be computed
directly from the coefficients of the two tensors. A single pair for which the divisibility fails therefore proves that $V^*_\alpha$ admits
no orthogonal $*$-basis.

Let $\lambda=(\lambda_1,\ldots,\lambda_s)$ be a partition of $m$ with $\chi^\lambda(1)>1$. For a critical orbit of shape $\lambda$ we can obtain such integral tensors from polytabloids. Taking the gcd $d_\lambda$ of their pairings gives the necessary condition
$$
 m!\mid\chi^\lambda(1)(\lambda_1!\cdots\lambda_s!)d_\lambda .
$$
Theorem~\ref{allmu} gives the corresponding condition for every non-zero orbital subspace.

\paragraph{An overview of the sections.}
In Section~\ref{sec:orb}, we recall the basic definitions and properties of symmetry classes of tensors and explain why the problem of the
existence of orthogonal $*$-bases can be reduced to the corresponding problem for orbital subspaces. We then restrict our attention to the
symmetric group $S_m$ and establish the connection between the critical orbital subspace and the Specht module of shape $\lambda$. This enables
us to obtain the divisibility conditions of Theorems~\ref{mainarith} and~\ref{allmu}. We conclude the section by characterizing the orbital subspaces admitting an orthogonal $*$-basis for the character $\chi^{(m-1,1)}$ in terms of real Hadamard matrices (Theorem~\ref{standard-orbits}).

The main purpose of Section~\ref{sec:pair} is to develop methods for applying the divisibility conditions obtained in the preceding section.
Since the exact value of $d_\lambda$ is generally difficult to determine, we give several constructions of pairs of tableaux for which the inner product of the corresponding polytabloids can be computed explicitly. We also investigate how certain modifications of the Young diagram of $\lambda$ enable us to obtain further necessary conditions for the existence of an orthogonal $*$-basis.

In Section~\ref{sec:families}, we apply these results to several infinite families of partitions, including hooks, rectangular partitions and partitions with two rows, three rows or two columns. We then investigate the problem when either the number of rows or the number of columns is bounded. In Theorem~\ref{bounded-rows-or-columns}, we prove that, under either of these assumptions, for all sufficiently large $m$, a non-zero full symmetry class admits an orthogonal $*$-basis if and only if its character is linear. An important consequence of this result is that, for every fixed dimension of $V$ and all sufficiently large $m$, the symmetric power $\operatorname{Sym}^m(V)$ is the only non-zero full symmetry class
in $V^{\otimes m}$ admitting an orthogonal $*$-basis (Corollary~\ref{fixed-dimension}).

In Section~\ref{sec:finite}, we combine our theoretical results with finite computations to obtain a complete answer for all partitions with at most eleven columns, without any restriction on $m$, and also for all partitions of $m$ when $m\le50$. We conclude the section by formulating two conjectures, either of which, if proved, would give a complete solution to the problem for full symmetry classes of tensors.

Finally, Appendix~\ref{app:python} contains the Python programs used in the finite verifications of Section~\ref{sec:finite}. In Appendix~\ref{app:gram}, we prove a uniform bound for $d_\lambda$ depending only on the number of rows of $\lambda$. This bound plays an essential role in the proof of Theorem~\ref{fixedheight}.

\section{Orbital spaces and integral inner products}\label{sec:orb}
\paragraph{Symmetry classes of tensors.}
For background on symmetry classes of tensors and a formulation of the orthogonal $*$-basis problem, see Merris \cite[p.~167]{merris97}.

Let $G\le S_m$ and let $V$ be a complex inner product space of dimension $n$ with orthonormal basis $e_1,\ldots,e_n$. We take inner products
linear in the first argument. On the tensor power $\bigotimes^mV$ the inner product is determined by
$$
 \langle u_1\otimes\cdots\otimes u_m,v_1\otimes\cdots\otimes v_m\rangle
 =\prod_{i=1}^m\langle u_i,v_i\rangle .
$$
Write $\Gamma_n^m$ for all sequences $\alpha=(\alpha_1,\ldots,\alpha_m)$ with entries in $\{1,\ldots,n\}$. The tensors $e_\alpha^\otimes=e_{\alpha_1}\otimes\cdots\otimes e_{\alpha_m}$ form an orthonormal basis of $\bigotimes^mV$. For $g\in G$ put $\alpha^g=\alpha\circ g^{-1}$ and define an operator
$$
P_g: \bigotimes^mV\to \bigotimes^mV
$$
by
$$
 P_g(u_1\otimes\cdots\otimes u_m)
 =u_{g^{-1}(1)}\otimes\cdots\otimes u_{g^{-1}(m)} .
$$
Then $P_g(e_\alpha^\otimes)=e_{\alpha^g}^\otimes$. Each $P_g$ is unitary because it permutes an orthonormal basis.
Since $P_gP_h=P_{gh}$ and $P_1=I$, the map
$$
 G\longrightarrow\mathrm{GL}\bigl(\bigotimes^m V\bigr),\qquad
 g\longmapsto P_g
$$
is a unitary representation of $G$.

For $\chi\in\Irr(G)$ put $d=\chi(1)$. The {\em symmetrizer} corresponding to $G$ and $\chi$ is the orthogonal projection
$$
 S_\chi=\frac d{|G|}\sum_{g\in G}\chi(g^{-1})P_g.
$$
The image of this symmetrizer is called the {\em symmetry class of tensors} associated to $G$ and $\chi$ over $V$:
$$
V_\chi(G)=S_\chi(V^{\otimes m}).
$$
Write $u^*=u_1*\cdots*u_m=S_\chi(u_1\otimes\cdots\otimes u_m)$ for a {\em decomposable symmetrized tensor} and $e_\alpha^*=S_\chi ( e_\alpha^\otimes)$. The inner product of two decomposable symmetrized tensors is given by
$$
 \langle u^*,v^*\rangle
 =\frac d{|G|}\sum_{g\in G}\chi(g^{-1})
     \prod_{i=1}^m\langle u_{g^{-1}(i)},v_i\rangle ,
$$
and in particular,
$$
 \langle e_\alpha^*,e_\beta^*\rangle
 =\frac d{|G|}\sum_{\{g\in G:\ \alpha^g=\beta\}}\chi(g^{-1}).
$$
The sum is empty if $\alpha$ and $\beta$ are in different orbits and hence the inner product is zero in this case. If $c(g)$ is the number of disjoint cycles in the decomposition of  $g$ (including cycles of length one), then $P_g$ fixes exactly $n^{c(g)}$ decomposable basis tensors, since a fixed sequence is constant on each cycle. Taking the trace of the projection gives
$$
 \dim V_\chi(G)=\frac d{|G|}\sum_{g\in G}\chi(g^{-1})n^{c(g)}.
$$

Let $\alpha^G=\{\alpha^g:g\in G\}$ and $G_\alpha=\{g\in G:\alpha^g=\alpha\}$. Choose a set $\Delta$ of orbit representatives. Put $V_\alpha^*=\langle e_\beta^*: \beta\in\alpha^G\rangle$ and $\bar\Delta=\{\alpha\in\Delta:V_\alpha^*\ne0\}$. The decomposable tensors on one orbit afford the permutation representation on $G/G_\alpha$ via $gG_\alpha\mapsto e_{\alpha^g}^\otimes$. Its character is induced from the trivial character of $G_\alpha$. By Frobenius reciprocity the multiplicity of $\chi$ is $r_\alpha=[\chi,1_{G_\alpha}]_{G_\alpha}$, where brackets denote the character inner product. Thus
$$
 \dim V_\alpha^*=d r_\alpha=\chi(1)[\chi,1_{G_\alpha}]_{G_\alpha}\qquad
 V_\chi(G)=\bigoplus_{\alpha\in\bar\Delta}V_\alpha^*
 \quad\text{(orthogonal direct sum).}
$$
The inner product formula with $\beta=\alpha$ gives squared norm $dr_\alpha/[G:G_{\alpha}]=\dim V_\alpha^*/|\alpha^G|$.

\paragraph{Full symmetry classes.}
Henceforth $G=S_m$. Write $O_\alpha$ for $\alpha^{S_m}$ and $\operatorname{Stab}(\alpha)$ for the stabilizer. We use the irreducible character $\chi=\chi^\lambda$ indexed by a partition of $m$. Every permutation is conjugate to its inverse, so $\chi(g^{-1})=\chi(g)$.
For each $\alpha\in\Gamma_n^m$ put
$$
 W_\alpha=\langle e_\beta^\otimes:\beta\in O_\alpha\rangle,\qquad
 T(\chi, \alpha)=S_\chi\big|_{W_\alpha}.
$$
Each $P_g$ permutes the basis of decomposable tensors of $W_\alpha$. Thus $T(\chi, \alpha)$ maps $W_\alpha$ into itself and is the orthogonal projection onto $V_\alpha^*$. Put
$$
 N=\dim W_\alpha=|O_\alpha|=[S_m:\operatorname{Stab}(\alpha)],\qquad
 D=\dim V_\alpha^*=\chi(1)r_\alpha.
$$

Distinct orbits in $\Gamma_n^m$ give orthogonal spaces $W_\alpha$ because their sets of decomposable basis tensors are disjoint. The corresponding orbital subspaces $V_\alpha^*\subseteq W_\alpha$ are therefore mutually orthogonal.
Suppose that the whole symmetry class has an orthogonal $*$-basis. For each $\alpha\in\bar\Delta$, the basis vectors indexed by $O_\alpha$ form an orthogonal $*$-basis of $V_\alpha^*$. Indeed, expand any vector of $V_\alpha^*$ in the given basis and project the expansion orthogonally onto $V_\alpha^*$. This projection fixes the terms indexed by $O_\alpha$ and annihilates all other terms.
Conversely, the union of orthogonal $*$-bases of the non-zero orbital subspaces, one for each $\alpha\in\bar\Delta$, is an orthogonal $*$-basis of the whole class.

Fix $\alpha\in\bar\Delta$, so that $D>0$, and write $T=T(\chi, \alpha)$. For $\beta\in O_\alpha$ we have $\|T(e^{\otimes}_{\beta})\|^2=\langle T(e^{\otimes}_{\beta}),e^{\otimes}_{\beta}\rangle$, since $T=T^*=T^2$. For $g\in S_m$,
$$
 \langle T(e^{\otimes}_{\beta^g}),e^{\otimes}_{\beta^g}\rangle
 =\langle P_gT(e^{\otimes}_{\beta}),P_g(e^{\otimes}_{\beta})\rangle
 =\langle T(e^{\otimes}_{\beta}),e^{\otimes}_{\beta}\rangle.
$$
Here centrality of the symmetrizer gives the first equality and unitarity the second. All $N$ diagonal entries of $T$ are consequently equal. Their sum is its trace, which is $D$ because $T$ acts as the identity on its image and as zero on its orthogonal complement. It follows that
\begin{equation}\label{eq:constantnorm}
 \|e_\beta^*\|^2=D/N\qquad(\beta\in O_\alpha).
\end{equation}

For $\mathbf p\in V_\alpha^*$, write
$$
  \mathbf p=\sum_{\beta\in O_\alpha}p_\beta e_\beta^\otimes,
  \qquad p_\beta=\langle\mathbf p,e_\beta^\otimes\rangle.
$$
Let
$$
  L_\alpha=V_\alpha^*\cap
  \bigoplus_{\beta\in O_\alpha}\mathbb Z e_\beta^\otimes.
$$
Thus $\mathbf p\in L_\alpha$ precisely when all its coefficients $p_\beta$ are integers. This lattice spans $V_\alpha^*$ over $\C$: the characters of $S_m$ are integer-valued, so $T(\chi, \alpha)$ has rational entries in the basis of decomposable tensors. Choose $D$ independent columns and
clear their denominators to obtain $D$ independent elements of $L_\alpha$.

\begin{thm}\label{parse}
Suppose that $B\subseteq O_\alpha$ and that the family $(e_\beta^*)_{\beta\in B}$ is an orthogonal $*$-basis of $V_\alpha^*$. Then
\begin{equation}\label{eq:orbital-pairing}
  \frac{D}{N}\langle\mathbf p,\mathbf q\rangle
  =\sum_{\beta\in B}p_\beta\overline{q_\beta}
  \end{equation}
for all $\mathbf p,\mathbf q\in V_\alpha^*$. In particular $\mathbf p,\mathbf q\in L_\alpha$ implies that
$$
  N\mid D\langle\mathbf p,\mathbf q\rangle.
$$
\end{thm}

\begin{proof}
Let $T=T(\chi, \alpha)$ be the restriction of the symmetrizer to $W_\alpha$. Since $T$ is the orthogonal projection onto $V_\alpha^*$, we have
$T(\mathbf p)=\mathbf p$ for every $\mathbf p\in V_\alpha^*$. Hence
$$
  \langle\mathbf p,e_\beta^*\rangle
  =\langle\mathbf p,T(e_\beta^\otimes)\rangle
  =\langle T(\mathbf p),e_\beta^\otimes\rangle
  =p_\beta.
$$
By \eqref{eq:constantnorm}, each $e_\beta^*$ has squared norm $D/N$. Expansion in the given orthogonal basis therefore gives
$$
  \langle\mathbf p,\mathbf q\rangle
  =\sum_{\beta\in B}
    \frac{\langle\mathbf p,e_\beta^*\rangle
          \overline{\langle\mathbf q,e_\beta^*\rangle}}
         {\|e_\beta^*\|^2}
  =\frac{N}{D}\sum_{\beta\in B}p_\beta\overline{q_\beta}.
$$
This proves \eqref{eq:orbital-pairing}. If $\mathbf p,\mathbf q\in L_\alpha$, then their inner product and all products $p_\beta q_\beta$ are integers. Multiplying \eqref{eq:orbital-pairing} by $N$ gives the asserted divisibility.
\end{proof}

Conversely, if $B\subseteq O_\alpha$ has $D$ elements, it suffices to check \eqref{eq:orbital-pairing} with $\mathbf p=\mathbf q=e_\gamma^*$ for each $\gamma\in B$. Indeed, the left side then equals $(D/N)^2$, and the term $\beta=\gamma$ on the right already equals $(D/N)^2$. The remaining terms are
$|\langle e_\gamma^*,e_\beta^*\rangle|^2$, so each must vanish. Thus the $D$ selected tensors are mutually orthogonal and form a basis of $V_\alpha^*$.

This gives a test for a specified set $B$. To rule out every possible
$B$ at once, we use the integer consequence of Theorem~\ref{parse}.
For any two tensors in $L_\alpha$, their inner product can be computed
in the full basis of decomposable tensors before any candidate basis is chosen.

\begin{cor}\label{int}
Suppose that $V_\alpha^*$ admits an orthogonal $*$-basis. Then
$$
  \frac{N}{\gcd(N,D)}\mid\langle\mathbf p,\mathbf q\rangle
$$
for all $\mathbf p,\mathbf q\in L_\alpha$. Moreover, if $\mathbf p_1,\ldots,\mathbf p_D$ are linearly independent elements of $L_\alpha$ with Gram matrix $A$, then $(D/N)^D\det A$ is the square of a positive integer.
\end{cor}

\begin{proof}
Put $g=\gcd(N,D)$. By Theorem~\ref{parse},
$$
  \frac{N}{g}\mid\frac{D}{g}\langle\mathbf p,\mathbf q\rangle.
$$
Since $N/g$ and $D/g$ are relatively prime, the first assertion follows.

For the second assertion, let $B=\{\beta_1,\ldots,\beta_D\}$ index an orthogonal $*$-basis and form the integer matrix
$$
  M_{ij}=\langle\mathbf p_i,e_{\beta_j}^\otimes\rangle.
$$
Row $i$ lists the coefficients of $\mathbf p_i$ at the selected indices. The $(i,j)$ entry of $MM^{\mathsf T}$ is the inner product of rows $i$ and $j$, namely $\sum_{k=1}^D M_{ik}M_{jk}$. All entries are integers, so conjugation is removed. By \eqref{eq:orbital-pairing} this sum equals $(D/N)\langle\mathbf p_i,\mathbf p_j\rangle$, the $(i,j)$ entry of $(D/N)A$. Hence
$$
  MM^{\mathsf T}=\frac{D}{N}A.
$$
Taking determinants yields $(D/N)^D\det A=(\det M)^2$. Since the $\mathbf p_i$ are linearly independent, $A$ is positive definite. Hence $|\det M|$ is a positive integer.
\end{proof}

\paragraph{Diagrams, tabloids and Specht modules.}
A partition $\lambda=(\lambda_1,\ldots,\lambda_s)$ of $m$, written $\lambda\vdash m$, is a weakly decreasing sequence of positive integers with sum $m$. Its length is $\ell(\lambda)=s$. Its Young diagram consists of $\lambda_i$ left-justified boxes in row $i$, with rows numbered from the top. The corresponding conjugate partition $\lambda'$ has parts $\lambda'_j=|\{i:\lambda_i\ge j\}|$, the lengths of the columns. A tableau $t$ of shape $\lambda$ places $1,\ldots,m$ in the boxes of the Young diagram, each exactly once. A standard tableau, usually denoted by capital letters like $T$, has increasing entries along each row and down each column.  The tabloid $\{t\}$ is the class of all tableaux of shape $\lambda$ having the same set of entries as $t$ in each corresponding row. Thus two tableaux give the same tabloid precisely when one is obtained from the other by permuting entries within rows. For example, the Young diagram of shape $\lambda=(3,2)\vdash 5$, a standard tableau of that shape, and its tabloid are
$$
 \begin{array}{|c|c|c|}\hline
 \phantom{1}&\phantom{2}&\phantom{3}\\\hline
 \phantom{4}&\phantom{5}&\multicolumn{1}{c}{}\\\cline{1-2}
 \end{array}
 \qquad
 T=\begin{array}{|c|c|c|}\hline 1&2&3\\\hline
 4&5&\multicolumn{1}{c}{}\\\cline{1-2}\end{array}
 \qquad
 \{T\}=\tabloidthreetwo{1}{2}{3}{4}{5}.
$$
Each row of the tabloid is drawn as a single box because its entries form a set.

Write $M^\lambda_{\mathbb Z}$ for the free abelian group generated by the tabloids of shape $\lambda$ and $M^\lambda_{\C}$ for the complex vector space with the same basis. We give this space the Hermitian inner product in which the tabloids are orthonormal. A permutation $g\in S_m$ replaces every entry $x$
of $t$ by $g(x)$. This gives the action $g\{t\}=\{gt\}$ on tabloids. Let $R_t$ and $C_t$ be the subgroups that preserve each row and each
column of $t$, respectively. Their orders are
$$
 R_\lambda=\prod_i\lambda_i!,\qquad C_\lambda=\prod_j\lambda'_j!.
$$
The polytabloid of $t$ is the vector
$$
 v_t=\sum_{g\in C_t}\operatorname{sgn}(g)\{gt\}\in M^\lambda_{\mathbb Z}.
$$
For the displayed $T$, the two columns of length two allow the independent interchanges $(1\,4)$ and $(2\,5)$. Consequently
$$
\begin{aligned}
 v_T &= \{T\}-\{(1\,4)T\}-\{(2\,5)T\}+\{(1\,4)(2\,5)T\}\\
     &= \tabloidthreetwo{1}{2}{3}{4}{5}
      - \tabloidthreetwo{2}{3}{4}{1}{5}
      - \tabloidthreetwo{1}{3}{5}{2}{4}
      + \tabloidthreetwo{3}{4}{5}{1}{2}.
\end{aligned}
$$
In general, $\{gt\}=\{ht\}$ for $g,h\in C_t$ implies $h^{-1}g\in R_t\cap C_t$. Every element of this intersection fixes each entry, since its row and column meet in a single box. The $C_\lambda$ terms are therefore distinct and $\|v_t\|^2=C_\lambda$.

The integral span of the $v_t$ is the Specht lattice $S^\lambda_{\mathbb Z}$. Its complex span $S^\lambda_{\C}$ is an $S_m$-module, since
$gC_tg^{-1}=C_{gt}$ and hence $gv_t=v_{gt}$. The Specht module theorem states that $S^\lambda_{\C}$ is irreducible, that its character is
$\chi^\lambda$, and that these modules, as $\lambda$ varies, give all irreducible complex representations of $S_m$ up to isomorphism
(see \cite{james}). The hook of the box $(i,j)$ consists of that box, the boxes to its right in row $i$, and the boxes below it in column $j$.
Its length, the product of all hook lengths, and the degree are
$$
 h(i,j)=1+\lambda_i-j+\lambda'_j-i,\qquad
 H_\lambda=\prod_{(i,j)\in[\lambda]}h(i,j),\qquad
 \chi^\lambda(1)=\frac{m!}{H_\lambda}.
$$
Here $[\lambda]$ denotes the Young diagram and the last equality is the hook-length formula. For $(3,2)$ the hook lengths in the two rows are $(4,3,1)$ and $(2,1)$. Thus $H_\lambda=24$, $\chi^\lambda(1)=5$, $R_\lambda=12$, and $C_\lambda=4$.

\paragraph{The correspondence between tabloids and decomposable tensors.}
We now describe the correspondence between tabloids and decomposable tensors. Let $b_1,\ldots,b_r$ be the distinct entries of $\alpha\in\Gamma_n^m$. Number them in decreasing order of frequency, placing the smaller entry
first in case of a tie. Put $\mu_i=|\alpha^{-1}(b_i)|$. The partition $\mu=(\mu_1,\ldots,\mu_r)$ is called the multiplicity partition of
$\alpha$. Every sequence in $O_\alpha$ has these same entries and frequencies. Conversely any sequence with these data lies in $O_\alpha$:
choose a bijection from the positions of each distinct entry in $\alpha$ to its positions in the given sequence. Together these bijections give a
permutation of $1,\ldots,m$.

We construct a map
$$
 \Phi_\alpha:M^\mu_{\C}\longrightarrow W_\alpha.
$$
Let $F=\{t\}$ be a tabloid of shape $\mu$ and write $F_i$ for its $i$th row. The sets $F_1,\ldots,F_r$ are disjoint and cover $\{1,\ldots,m\}$. Define a  new sequence $\beta(t)$ by
$$
  \beta(t)_j=b_i\quad\text{if }j\in F_i.
$$
The sequence depends only on $F$ and contains exactly $\mu_i$ copies of $b_i$, so it belongs to $O_\alpha$. Conversely, given $\beta\in O_\alpha$, its corresponding tabloid has $i$th row $\beta^{-1}(b_i)$. This recovers every numbered row and gives the inverse bijection. Define $\Phi_\alpha(\{t\})=e_{\beta(t)}^\otimes$ and extend linearly.  For example, with $\alpha=(1,1,1,2,2)$, the multiplicity partition is $\mu=(3, 2)$ and
$$
 \left\{\begin{array}{|c|c|c|}\hline 2&4&5\\\hline
 1&3&\multicolumn{1}{c}{}\\\cline{1-2}\end{array}\right\}
 \quad\longmapsto\quad (2,1,2,1,1)
 \quad\longmapsto\quad e_2\otimes e_1\otimes e_2\otimes e_1\otimes e_1 .
$$

Two properties of this map will be used. First, it sends an orthonormal basis bijectively to an orthonormal basis. If $x=\sum_F a_F F$ and $y=\sum_F b_F F$, then
$$
 \langle\Phi_\alpha(x),\Phi_\alpha(y)\rangle
 =\sum_F a_F\overline{b_F}=\langle x,y\rangle .
$$
In particular it is unitary, and it carries $M^\mu_{\mathbb Z}$ onto $\bigoplus_{\beta\in O_\alpha}\mathbb Z e_\beta^\otimes$.

Second, $\Phi_\alpha$ respects the $S_m$-action. Indeed, $j$ belongs to row $i$ of $gt$ exactly when $g^{-1}(j)$ belongs to row $i$ of $t$.
Hence $\beta(gt)_j=\beta(t)_{g^{-1}(j)}$, so
$$
 \Phi_\alpha(g\{t\})
 =e_{\beta(t)^g}^\otimes=P_g\Phi_\alpha(\{t\}).
$$
Let $\chi=\chi^{\lambda}$ and $S_\chi$ act on $M^\mu_{\C}$ by the same character sum as on the tensor space, using the tabloid action in that sum. Multiplying the last identity by the character coefficients and summing gives
$$
 \Phi_\alpha(S_\chi (\mathbf{x}))=T(\chi, \alpha)\Phi_\alpha(\mathbf{x})
 \qquad(\mathbf{x}\in M^\mu_{\C}).
$$
Since $\Phi_\alpha$ is onto $W_\alpha$, it maps $S_\chi(M^\mu_{\C})$ onto $V_\alpha^*$. In particular a {\em symmetrized} tabloid $S_\chi\{t\}$ goes to $e_{\beta(t)}^*$. The image of a polytabloid is obtained by applying $\Phi_\alpha$ to its signed sum of ordinary tabloids.

\paragraph{Young's rule and the critical orbital subspace.}
A semi-standard tableau of shape $\lambda$ and content $\mu$ fills $[\lambda]$ with $\mu_i$ occurrences of $i$ for each $i$. Entries increase weakly along rows and strictly down columns. The Kostka number $K_{\lambda\mu}$ counts these fillings. Young's rule (see \cite{james}) states that $M^\mu_{\C}$ contains $K_{\lambda\mu}$ copies of $S^\lambda_{\C}$ in its decomposition into irreducible modules. Thus for $\chi=\chi^\lambda$, the correspondence just proved gives
$$
 D=K_{\lambda\mu}\chi^\lambda(1),\qquad
 N=\frac{m!}{R_\mu}.
$$
The second equality holds because $\operatorname{Stab}(\alpha)$ permutes the positions of each of the $r$ symbols independently.

For example, take $\lambda=(3,2)$ and $\mu=(2,2,1)$ \cite[Example~2.1]{shahryari-kostka}. Both ones must lie in the top row. The bottom row has either one or two twos: it cannot have no twos because only one three is available. In each case the remaining entries
are forced. The two fillings are
$$
 \begin{array}{|c|c|c|}\hline 1&1&2\\\hline
 2&3&\multicolumn{1}{c}{}\\\cline{1-2}\end{array}
 \qquad
 \begin{array}{|c|c|c|}\hline 1&1&3\\\hline
 2&2&\multicolumn{1}{c}{}\\\cline{1-2}\end{array}.
$$
Thus $K_{(3,2),(2,2,1)}=2$. On the orbit of $(1,1,2,2,3)$ we have $N=30$ and $D=2\cdot5=10$. Corollary~\ref{int} requires every integral pairing on this orbital subspace to be divisible by three if an orthogonal $*$-basis exists.

For the relation between vanishing and the permutation character on the tensor power, see Shahryari and Shahabi \cite{shahryari-shahabi}.
In fact $V_\chi(G)\ne0$ exactly when $[\chi^\nu,\chi]_G>0$ for some $\nu\vdash m$ with $\ell(\nu)\le n$. In particular,
$$
 V_{\chi^\lambda}(S_m)\ne0\quad\Longleftrightarrow\quad n\ge\ell(\lambda).
$$

Fix $\chi=\chi^\lambda$ again. An orbital subspace $V^*_{\alpha}$ is called \emph{critical} when $\mu(\alpha)=\lambda$. The tensors $e_\beta^*$ with $\beta\in O_\alpha$ form its critical orbital set \cite{dt,ds17}. Whenever the full class is non-zero we can use the sequence
$$
  (\underbrace{1,\ldots,1}_{\lambda_1},
   \underbrace{2,\ldots,2}_{\lambda_2},
   \ldots,
   \underbrace{s,\ldots,s}_{\lambda_s}).
$$

We have $K_{\lambda\lambda}=1$. Therefore $M^\lambda_{\C}$ contains just one copy of $S^\lambda_{\C}$. The polytabloids already span such a copy, so their span is exactly $S_\chi(M^\lambda_{\C})$. Restriction of $\Phi_\alpha$ now gives a unitary $S_m$-module isomorphism $S^\lambda_{\C}\to V_\alpha^*$.
For every tableau $t$ its value on the corresponding polytabloid is
$$
 \Phi_\alpha(v_t)=\sum_{g\in C_t}\operatorname{sgn}(g)
 e_{\beta(gt)}^\otimes\in L_\alpha .
$$
Membership in $L_\alpha$ uses both conclusions: the vector lies in $V_\alpha^*$ and has integer coefficients in the basis of decomposable
tensors. On this orbit $D=\chi^\lambda(1)$ and $N=m!/R_\lambda$, so
\begin{equation}\label{eq:ratio}
 \frac DN=\frac{\chi^\lambda(1)R_\lambda}{m!}.
\end{equation}

\begin{rem}
We compare our identification with the map defined in \cite{ds17}. In the notation of that paper, $S^\lambda$ is the Specht module, $V^\lambda$ is the critical orbital space for the canonical sequence $\alpha$, and $\xi(T)(j)$ is the row of the standard tableau $T$ containing $j$. Theorem~7 of \cite{ds17} states that the tensors $e_{\xi(T)}^{*\lambda}$, with $T$ standard, form a basis of $V^\lambda$. Since the standard polytabloids $v_T$ form a basis of $S^\lambda$, the assignment
$$
 \Xi_\lambda(v_T)=e_{\xi(T)}^{*\lambda}
 \qquad(T\text{ standard})
$$
defines a linear isomorphism $\Xi_\lambda:S^\lambda\to V^\lambda$. Theorem~9 of \cite{ds17} asserts further that this particular map commutes with the action of $S_m$. The following example shows that this assertion fails. Take $\lambda=(2,1)$ and let $T$ and $T'$ be the standard tableaux
$$
 T=
 \begin{array}{|c|c|}\hline
 1&2\\\hline
 3&\multicolumn{1}{c}{}\\\cline{1-1}
 \end{array}
 \qquad\text{and}\qquad
 T'=
 \begin{array}{|c|c|}\hline
 1&3\\\hline
 2&\multicolumn{1}{c}{}\\\cline{1-1}
 \end{array}.
$$
For the canonical sequence $\alpha=(1,1,2)$, our notation gives $\beta(T)=(1,1,2)$ and $\beta(T')=(1,2,1)$. These are the Yamanouchi symbols denoted by $\xi(T)=112$ and $\xi(T')=121$
in \cite{ds17}.

Let $x_i$ be the tabloid whose second row is $\{i\}$. Reading the first column of each tableau gives
$$
 v_T=x_3-x_1,\qquad v_{T'}=x_2-x_1.
$$
Put $g=(1\,2)$. Since $g x_i=x_{g(i)}$, we obtain
$$
 g v_T=x_3-x_2=v_T-v_{T'}.
$$
On the other hand, $g$ fixes $e_{112}^{*\lambda}$ because the first two entries of $112$ are equal. Hence
$$
 \Xi_\lambda(g v_T)
 =e_{112}^{*\lambda}-e_{121}^{*\lambda},
 \qquad
 g\Xi_\lambda(v_T)=e_{112}^{*\lambda}.
$$
Since $e_{121}^{*\lambda}\ne0$ by Theorem~7 of \cite{ds17}, these two vectors are different. The point missed in the proof of Theorem~9 is that $g T$ need not be standard. In that case, $\Xi_\lambda(v_{g T})$ must be computed by expanding $v_{g T}$ in the standard polytabloid basis, as above.

The map $\Phi_\alpha$ on the permutation module sends each tabloid to its corresponding decomposable tensor. By linearity, it sends each polytabloid to the same signed sum of decomposable tensors. Its restriction to the Specht module gives the $S_m$-module isomorphism $S^\lambda\cong V^\lambda$. For example, with $\alpha=112$,
$$
 \Phi_\alpha(v_{T})
 =\Phi_\alpha(x_3-x_1)
 =e_{112}^{\otimes}-e_{211}^{\otimes}.
$$
This is the identification used in our inner product calculations.
\end{rem}

\paragraph{The integers $d_\lambda$ and $q_\lambda$.}
Two integers play a crucial role in our divisibility criteria. The first integer concerns the inner product on the Specht lattice. Put
$$
 d_\lambda=\gcd_{t,t'}\langle v_t,v_{t'}\rangle ,
$$
where $t$ and $t'$ vary independently over all tableaux of shape $\lambda$.  The pairings are integers because tabloids
are orthonormal; at least one pairing is positive since $\langle v_t,v_t\rangle=C_\lambda$. For $x=\sum_t a_t v_t$ and $y=\sum_{t'} b_{t'}v_{t'}$ with integer coefficients we have
$$
 \langle x,y\rangle=\sum_{t,t'} a_t b_{t'}\langle v_t,v_{t'}\rangle .
$$
It follows that every inner product on $S^\lambda_{\mathbb Z}$ is a multiple of $d_\lambda$. Conversely, any integer dividing all lattice pairings divides all the polytabloid pairings. Thus $d_\lambda\mathbb Z$ is the ideal generated by all lattice pairings with this normalization of the form.

If $A$ is the Gram matrix in any integral basis of the lattice, the same expansion in that basis shows that $d_\lambda$ is the gcd of all entries of $A$. It is also the first invariant factor of $A$. Indeed, the integral row and column operations used in Smith normal form replace entries by integral linear combinations of the old entries. Their inverses do the same, so the ideal of entries is preserved in both directions. Since $A$ is non-singular, all its invariant factors are non-zero.
Choose them positive and write $a_1\mid a_2\mid\cdots\mid a_D$.
The entries of the Smith normal form therefore generate the ideal
$a_1\mathbb Z$, and hence $a_1=d_\lambda$. For Smith normal form
over a Euclidean domain, see \cite[Chapter~10]{Shah-book}.

For a prime $p$, $v_p(d_\lambda)$ denotes the largest $e$ for which $p^e\mid d_\lambda$. Every lattice pairing is divisible by $p^e$, and some polytabloid pairing is not divisible by $p^{e+1}$, since otherwise $p^{e+1}$ would divide their gcd. Thus $e$ measures the exact common power of $p$ in the pairings. This is the $p$-Schaper number in the convention of \cite{jm}.

The second integer is the denominator of $D/N$ in lowest terms on the critical orbit. By \eqref{eq:ratio} and the hook-length formula it is
$$
 q_\lambda=\frac{N}{\gcd(N,D)}
 =\frac{m!}{\gcd(m!,\chi^\lambda(1)R_\lambda)}
 =\frac{H_\lambda}{\gcd(H_\lambda,R_\lambda)} .
$$
Indeed $D/N=R_\lambda/H_\lambda$, and reducing either expression for the same fraction gives the same positive denominator. Since
$\Phi_\alpha(v_t)\in L_\alpha$ and $\Phi_\alpha$ preserves the form, Corollary~\ref{int} requires $q_\lambda$ to divide every polytabloid pairing if a critical orbital space has an orthogonal $*$-basis. Equivalently it requires $q_\lambda\mid d_\lambda$.

For example, return to shape $(2,1)$. Two standard tableaux give polytabloids $x_3-x_1$ and $x_2-x_1$, with inner product $1$. Therefore $d_{(2,1)}=1$. Here $D=2$ and $N=3$, so $q_{(2,1)}=3$. The pairing $1$ violates the required divisibility. This proves that the critical orbital subspace has no orthogonal $*$-basis, and gives the following argument in its smallest non-linear example.

\begin{thm}[Arithmetic obstruction]\label{mainarith}
Let $n\ge s$. If
$$
 m!\nmid \chi^\lambda(1)(\lambda_1!\cdots\lambda_s!)d_\lambda,
$$
then the critical orbital subspace and consequently $V_{\chi^\lambda}(S_m)$ have no orthogonal $*$-basis.
\end{thm}

\begin{proof}
Assume first that a critical orbital space has an orthogonal $*$-basis indexed by $B\subseteq O_\alpha$. Given two tableaux $t,t'$, put $\mathbf{ x}=\Phi_\alpha(v_t)$ and $\mathbf{y}=\Phi_\alpha(v_{t'})$. We have proved both that $\mathbf{x},\mathbf{y}$ belong to the image of the symmetrizer and that their coordinates in the basis $(e^\otimes_\beta)_{\beta\in O_\alpha}$ are integers. Theorem \ref{parse} now gives
$$
 \frac{\chi^\lambda(1)\lambda_1!\cdots\lambda_s!}{m!}\langle v_t,v_{t'}\rangle
 =\frac DN\langle \mathbf{x}, \mathbf{y}\rangle
 =\sum_{\beta\in B} x_\beta y_\beta\in\mathbb Z .
$$
The first equality uses the isometry and \eqref{eq:ratio}. On reducing the fraction $D/N$, its denominator is exactly $q_\lambda$. Thus $q_\lambda\mid\langle v_t,v_{t'}\rangle$ for every $t,t'$. Taking the gcd gives $q_\lambda\mid d_\lambda$, which is equivalent to $m!\mid \chi^\lambda(1)(\lambda_1!\cdots\lambda_s!)d_\lambda$. This proves the contrapositive for the critical space. Since $n\ge s$ guarantees such an orbit, the orbital decomposition above yields the assertion for the whole symmetry class.
\end{proof}

To apply the theorem, suppose that the critical orbital space for $\lambda$ has an orthogonal $*$-basis. Then, for every two tableaux $t,t'$ of shape
$\lambda$, the number
$$
 \frac{R_\lambda}{H_\lambda}\langle v_t,v_{t'}\rangle
$$
must be an integer. Thus a single pair for which this number is not an integer rules out such a basis. We first try $t'=t$, since we already know that $\langle v_t,v_t\rangle=C_\lambda$.

For example, let $\lambda=(3,3,2)$. The hook lengths in its three rows are $(5,4,2)$, $(4,3,1)$, and $(2,1)$. Hence $H_\lambda=960$ and  $R_\lambda=C_\lambda=72$. Taking $t'=t$ gives
$$
 \frac{R_\lambda}{H_\lambda}\langle v_t,v_t\rangle
 =\frac{72\cdot72}{960}=\frac{27}{5}.
$$
This is not an integer. Therefore the critical orbital space, and hence the full symmetry class, has no orthogonal $*$-basis for any $n\ge3$. The diagram $(3,3,2)$ does not satisfy the hypothesis of the matching criterion in \cite{dt}.

For $\lambda=(3,1,1,1)$, we have $H_\lambda=72$, $R_\lambda=6$, and $C_\lambda=24$. Taking $t'=t$ now gives
$$
 \frac{6}{72}\langle v_t,v_t\rangle=\frac{6\cdot24}{72}=2.
$$
This integer gives no contradiction, so we try two different tableaux. The first column has height four and the second has height one. Interchanging their entries in the first row gives a tableau $t'$ for which Theorem~\ref{path} yields $\langle v_t,v_{t'}\rangle=24/\binom41=6$. For this pair we obtain
$$
 \frac{6}{72}\langle v_t,v_{t'}\rangle=\frac{6\cdot6}{72}
 =\frac12.
$$
Thus the critical orbital space and the full symmetry class have no orthogonal $*$-basis for any $n\ge4$.

Fix the irreducible character $\chi=\chi^\lambda$ of $S_m$, and let $\mu=(\mu_1,\ldots,\mu_r)$ be a partition of $m$. We now allow $\mu$ to differ from $\lambda$. A sequence $\alpha\in\Gamma_n^m$ with multiplicity partition $\mu$ exists precisely when $r\le n$, since such a sequence uses exactly $r$ distinct entries. Choose one such $\alpha$. Its stabilizer permutes the positions of each distinct entry independently, so
$$
 |\operatorname{Stab}(\alpha)|=\mu_1!\cdots\mu_r!=R_\mu.
$$
By Young's rule, the multiplicity of $\chi$ in the tabloid module $M^\mu_{\mathbb C}$ is the Kostka number $K_{\lambda\mu}$. Since this module affords the permutation character induced from the trivial character of $\operatorname{Stab}(\alpha)$, Frobenius reciprocity gives
$$
 K_{\lambda\mu}
 =[\chi, 1_{\operatorname{Stab}(\alpha)}]_
   {\operatorname{Stab}(\alpha)}.
$$
The symmetrizer $S_{\chi}$ projects onto the sum of all the copies of $S^\lambda_{\mathbb C}$ in $M^\mu_{\mathbb C}$. Its image therefore has dimension $K_{\lambda\mu}\chi(1)$. Under $\Phi_\alpha$ this image corresponds to $V_\alpha^*$. In particular, $V_\alpha^*\ne0$ precisely when $K_{\lambda\mu}>0$, which we assume from now on.

To apply Theorem~\ref{parse} on this orbit, we need vectors in $V_\alpha^*$ whose coefficients in the basis of decomposable tensors are integers. We can describe all such vectors using tabloids. Put
$$
 L_{\lambda\mu}
 =S_{\chi}(M^\mu_{\mathbb C})\cap M^\mu_{\mathbb Z}.
$$
Thus a vector $u=\sum_F a_F F$, where $F$ ranges over the $\mu$-tabloids, belongs to $L_{\lambda\mu}$ precisely when all $a_F$ are integers and $S_{\chi}(u)=u$. The latter condition expresses membership in the image of the symmetrizer, since $S_{\chi}$ is a projection. The map $\Phi_\alpha$ sends each tabloid to its corresponding basis tensor and preserves every coefficient. It follows that
$$
 \Phi_\alpha(L_{\lambda\mu})
 =V_\alpha^*\cap\bigoplus_{\beta\in O_\alpha}\mathbb Z e_\beta^\otimes
 =L_\alpha.
$$
This describes the integral vectors in the whole orbital subspace even when several copies of $S^\lambda_{\mathbb C}$ occur.

If $u=\sum_F a_F F$ and $v=\sum_F b_F F$ belong to $L_{\lambda\mu}$, then the tabloids are orthonormal and their coefficients are integers, so
$$
 \langle u,v\rangle=\sum_F a_F b_F\in\mathbb Z.
$$
Define
$$
 d_{\lambda\mu}
 =\gcd\{\,\langle u,v\rangle:u,v\in L_{\lambda\mu}\,\}.
$$
To see that at least one of these pairings is non-zero, recall that the matrix of $S_{\chi}$ in the tabloid basis has rational entries. Indeed, each permutation acts by a permutation matrix and the character $\chi$ is integer-valued. We may therefore choose $K_{\lambda\mu}\chi(1)$ linearly independent columns of this matrix and clear their denominators. The resulting vectors belong to $L_{\lambda\mu}$ and still span the image over $\mathbb C$. In particular, the lattice contains a non-zero vector $u$, for which $\langle u,u\rangle$ is a positive integer. Thus $d_{\lambda\mu}$ is well defined as a positive gcd. Since $\Phi_\alpha$ maps $L_{\lambda\mu}$ isometrically onto $L_\alpha$, this same integer is the gcd of all inner products of pairs of tensors in $L_\alpha$. It depends only on $\lambda$ and $\mu$, so it can be computed using any sequence $\alpha$ with multiplicity partition $\mu$.

\begin{thm}[Orbital divisibility condition]\label{allmu}
Suppose $\ell(\mu)\le n$ and $K_{\lambda\mu}>0$. If the orbital space for $\chi$ and a sequence $\alpha$ of multiplicity partition $\mu$ has an orthogonal $*$-basis, then
$$
 m!\mid \chi(1)K_{\lambda\mu}\Bigl(\prod_i\mu_i!\Bigr)d_{\lambda\mu}.
$$
Equivalently, $[S_m:\mathrm{Stab}(\alpha)]\mid (\dim V_\alpha^*)\,d_{\lambda\mu}$.
\end{thm}

\begin{proof}
Let $\alpha$ have multiplicity partition $\mu=(\mu_1,\ldots,\mu_r)$, and suppose that $V_\alpha^*$ admits an orthogonal $*$-basis. Write $N=|O_\alpha|$ and $D=\dim V_\alpha^*$. A permutation fixes $\alpha$ precisely when it preserves the set of positions occupied by each distinct entry of $\alpha$. These sets have sizes $\mu_1,\ldots,\mu_r$, and the positions in each set may be permuted independently. Hence
$$
 |\operatorname{Stab}(\alpha)|=\prod_{i=1}^r\mu_i!=R_\mu,
 \qquad
 N=[S_m:\operatorname{Stab}(\alpha)]=\frac{m!}{R_\mu}.
$$
By Young's rule, $S^\lambda_{\mathbb C}$ occurs in $M^\mu_{\mathbb C}$ with multiplicity $K_{\lambda\mu}$. Each copy has dimension $\chi(1)$, and $\Phi_\alpha$ maps their sum isomorphically onto $V_\alpha^*$. Thus
$$
 D=K_{\lambda\mu}\chi(1).
$$

We now apply Corollary~\ref{int}. Take any $u,v\in L_{\lambda\mu}$ and put $\mathbf p=\Phi_\alpha(u)$ and $\mathbf q=\Phi_\alpha(v)$.
As shown above, $\mathbf p,\mathbf q\in L_\alpha$ and $\langle\mathbf p,\mathbf q\rangle=\langle u,v\rangle$. Since $V_\alpha^*$ admits an orthogonal $*$-basis, Corollary~\ref{int} gives
$$
 \frac{N}{\gcd(N,D)}\mid\langle u,v\rangle.
$$
This holds for every pair $u,v\in L_{\lambda\mu}$. Consequently, $N/\gcd(N,D)$ divides the gcd of all these pairings, namely $d_{\lambda\mu}$. Since $N/\gcd(N,D)$ is the denominator of $D/N$ in lowest terms, this is equivalent to
$$
 \frac{D}{N}\,d_{\lambda\mu}\in\mathbb Z,
 \qquad\text{or equivalently}\qquad
 N\mid Dd_{\lambda\mu}.
$$
Substituting the values of $D$ and $N$, we obtain
$$
 \frac{\chi(1)K_{\lambda\mu}R_\mu d_{\lambda\mu}}{m!}
 \in\mathbb Z.
$$
Since $R_\mu=\prod_{i=1}^r\mu_i!$, this is the stated divisibility.

\end{proof}

We first explain how Theorem~\ref{allmu} implies the critical case $\mu=\lambda$. Since $K_{\lambda\lambda}=1$, we already know that
$S_{\chi}(M^\lambda_{\mathbb C})=S^\lambda_{\mathbb C}$. Thus $L_{\lambda\lambda}=S^\lambda_{\mathbb C}\cap M^\lambda_{\mathbb Z}$.
To recover Theorem~\ref{mainarith}, we show that
$$
 S^\lambda_{\mathbb C}\cap M^\lambda_{\mathbb Z}
 =S^\lambda_{\mathbb Z}.
$$
One inclusion follows from the definition, since every polytabloid is an integral linear combination of tabloids. For the reverse inclusion, we must show that a vector in the complex Specht module whose tabloid coefficients are integers also has integer coefficients when expanded in the basis of standard polytabloids.

To prove this, consider a tabloid $F$ and let $\rho_F(j)$ be the number of the row containing $j$, in other words $\rho_F(j)=i$ if and only if $j$ belongs to the $i$th row of $F$. Order the tabloids lexicographically by the sequences $(\rho_F(1),\ldots,\rho_F(m))$. Thus, to compare two distinct tabloids, we find the smallest entry whose row numbers differ and compare those two row numbers. Let $T$ be a standard tableau and let $g\in C_T$ be a non-identity permutation. Take the smallest entry $j$ moved by $g$. In $gT$, the entry $j$ occupies the box that contained $g^{-1}(j)$ in $T$. Now $g^{-1}(j)$ is also moved by $g$, so $g^{-1}(j)>j$. These two entries lie in the same column of $T$, and the entries of that column increase from top to bottom. Therefore $j$ lies in a lower row in $gT$ than in $T$. Every entry
smaller than $j$ stays in its original box. It follows that $\{T\}$ precedes $\{gT\}$ in the chosen order. Hence $\{T\}$ is the first tabloid occurring in $v_T$, and its coefficient is $1$.

List the standard tableaux as $T_1,\ldots,T_D$ in increasing order of their tabloids. Their tabloids are distinct because the entries in each row of a standard tableau are already in increasing order. Let $A_{ij}$ be the coefficient of $\{T_i\}$ in $v_{T_j}$. By the preceding paragraph, $A_{jj}=1$ and $A_{ij}=0$ whenever $i<j$. Thus $A$ is a lower triangular integer matrix with diagonal entries equal to $1$. By the standard basis theorem (see \cite{james}), every $x\in S^\lambda_{\mathbb C}$ has a unique expansion
$$
 x=\sum_{j=1}^D c_jv_{T_j},\qquad c_j\in\mathbb C.
$$
Suppose now that $x\in M^\lambda_{\mathbb Z}$, and let $b_i$ be its coefficient at $\{T_i\}$. Comparing coefficients in the displayed expansion gives
$$
 b_i=c_i+\sum_{j<i}A_{ij}c_j\qquad(1\le i\le D).
$$
Each $b_i$ is an integer. The first equation gives $c_1=b_1$, and the successive equations show inductively that every $c_i$ is an integer. Hence $x\in S^\lambda_{\mathbb Z}$, as required.

Now, we have proved that $L_{\lambda\lambda}=S^\lambda_{\mathbb Z}$. Since the inner product in both definitions is the one for which the tabloids are orthonormal, taking the gcd of the lattice pairings gives $d_{\lambda\lambda}=d_\lambda$. Substituting this equality and $K_{\lambda\lambda}=1$ into Theorem~\ref{allmu} gives precisely the critical divisibility condition of Theorem~\ref{mainarith}.

It remains to clarify what the divisibility condition tells us about the existence of an orthogonal $*$-basis. Fix a non-zero orbital subspace $V_\alpha^*$. Such a basis exists precisely when there is a subset $B\subseteq O_\alpha$ of size $D$ for which the identity
$$
 \frac{D}{N}\langle\mathbf p,\mathbf q\rangle
 =\sum_{\beta\in B}p_\beta\overline{q_\beta}
$$
holds for every $\mathbf p,\mathbf q\in V_\alpha^*$. The forward implication is Theorem~\ref{parse}, and the converse was proved immediately after that theorem. The same set $B$ must work for every pair. To obtain Theorem~\ref{allmu}, we used the fact that when $\mathbf p,\mathbf q\in L_\alpha$, the sum on the right is an integer. Thus failure of divisibility rules out every possible choice of $B$. If divisibility holds, we know that all the scaled lattice pairings are integers, but we still have to determine whether one set $B$ realizes the displayed identity. For this reason, Conjecture~B
in the final section asks whether, for each non-linear $\chi$, one can find a partition $\mu$ on which divisibility fails. A single such $\mu$ with $K_{\lambda\mu}>0$ and $\ell(\mu)\le\ell(\lambda)$ would rule out an orthogonal $*$-basis in every dimension for which $V_{\chi}(S_m)$ is non-zero.

\begin{ex}[The character $\chi^{(m-1,1)}$ on an orbit of multiplicity partition $(m-k,k)$]\label{incid} Let $n\ge2$ and $2\le k\le m/2$. Fix the  character indexed by $\lambda=(m-1,1)$, and take
$$
  \alpha=(\underbrace{1,\ldots,1}_{m-k},
          \underbrace{2,\ldots,2}_{k}).
$$
Thus $\mu(\alpha)=(m-k,k)$. We shall prove that if $V_\alpha^*$ admits an orthogonal $*$-basis, then $m\mid k^2$.

Each sequence in $O_\alpha$ is determined by the positions occupied by its $k$ entries equal to $2$. More precisely, for each $k$-element subset $X$ of $\{1,\ldots,m\}$, let $\beta(X)$ be the sequence whose $j$th entry is $2$ if $j\in X$ and $1$ otherwise. Write
$$
  e_X^\otimes=e_{\beta(X)}^\otimes.
$$
For example, when $m=5$ and $X=\{2,4\}$, this tensor is $e_1\otimes e_2\otimes e_1\otimes e_2\otimes e_1$. The tensors $e_X^\otimes$ form an orthonormal basis of $W_\alpha$. In particular, $N=|O_\alpha|=\binom{m}{k}$.

For $1\le i\le m$, put
$$
  \mathbf{x}_i=\sum_{\substack{X\subseteq\{1,\ldots,m\}\\ |X|=k,\ i\in X}}
       e_X^\otimes.
$$
Thus $\mathbf{x}_i$ is the sum of all decomposable tensors in this basis whose $i$th factor is $e_2$. We claim that every difference $\mathbf{x}_i-\mathbf{x}_j$ belongs to $V_\alpha^*$.

To see this, let $f_1,\ldots,f_m$ be the standard basis of the space $\mathbb C^m$  with the permutation action of $S_m$ defined as $g\cdot f_i=f_{g(i)}$. Since $P_g (e_X^\otimes)=e_{g(X)}^\otimes$, we have $P_g (\mathbf{x}_i)=\mathbf{x}_{g(i)}$. Hence the linear map $F:\mathbb C^m\to W_\alpha$ defined by $F(f_i)=\mathbf{x}_i$ commutes with the action of $S_m$. Recall that the submodule
$$
  U=\left\{\sum_{i=1}^m c_i f_i:\ \sum_{i=1}^m c_i=0\right\}
$$
affords the irreducible character $\chi^{(m-1,1)}$. If $i\ne j$, there is a $k$-subset containing $i$ and omitting $j$, so $F(f_i-f_j)=\mathbf{x}_i-\mathbf{x}_j\ne0$. Thus $F|_U$ is non-zero and, by irreducibility, injective. Since $F(U)$ affords $\chi^{(m-1,1)}$, the symmetrizer associated with this character acts as the identity on $F(U)$. Hence $F(U)\subseteq V_\alpha^*$. In particular,
$$
  \mathbf p=\mathbf{x}_1-\mathbf{x}_2,\qquad \mathbf q=\mathbf{x}_1-\mathbf{x}_3
$$
belong to $V_\alpha^*$. Their coefficients in the basis $(e_X^\otimes)_{|X|=k}$ are integers.

We next compute $D=\dim V_\alpha^*$. The stabilizer of $\alpha$ is $H=S_{m-k}\times S_k$, acting separately on the first $m-k$ and the last $k$ positions. By Frobenius reciprocity, the multiplicity of $U$ in $W_\alpha$ is $\dim U^H$. An $H$-fixed vector in $\mathbb C^m$ has a common coefficient $a$ in the first $m-k$ positions and a common coefficient $b$ in the last $k$ positions. It belongs to $U$ precisely when $(m-k)a+kb=0$. Thus $\dim U^H=1$, so $V_\alpha^*$ contains exactly one copy of $U$ and $D=m-1$.

It remains to compute $\langle\mathbf p,\mathbf q\rangle$. By orthonormality, $\langle \mathbf{x}_i,\mathbf{x}_j\rangle$ counts the $k$-subsets that contain both $i$ and $j$. Hence
$$
  \langle \mathbf{x}_i,\mathbf{x}_i\rangle=\binom{m-1}{k-1},\qquad
  \langle \mathbf{x}_i,\mathbf{x}_j\rangle=\binom{m-2}{k-2}\quad(i\ne j).
$$
Expanding the inner product gives
\begin{align*}
  \langle\mathbf p,\mathbf q\rangle
  &=\langle \mathbf{x}_1, \mathbf{x}_1\rangle-\langle \mathbf{x}_1, \mathbf{x}_3\rangle
    -\langle \mathbf{x}_2, \mathbf{x}_1\rangle+\langle \mathbf{x}_2, \mathbf{x}_3\rangle\\
  &=\binom{m-1}{k-1}-\binom{m-2}{k-2}
   =\binom{m-2}{k-1}.
\end{align*}
If $V_\alpha^*$ admits an orthogonal $*$-basis, Theorem~\ref{parse} therefore requires
$$
  \frac{D}{N}\langle\mathbf p,\mathbf q\rangle
  =\frac{m-1}{\binom{m}{k}}\binom{m-2}{k-1}
  =\frac{k(m-k)}{m}
  =k-\frac{k^2}{m}
  \in\mathbb Z.
$$
Consequently we must have $m\mid k^2$.

For example, take $m=5$ and $k=2$. Then $\lambda=(4,1)$, $\mu=(3,2)$ and $m$ does not divide $k^2$.  Thus this non-critical orbital subspace has no orthogonal $*$-basis.
\end{ex}

The following theorem determines exactly which orbital spaces for character $\chi=\chi^{(m-1,1)}$ have an orthogonal $*$-basis. Recall that a  real Hadamard matrix of order $m$ is an $m$ by $m$ matrix with entries $1,-1$ and mutually orthogonal rows.

\begin{thm}\label{standard-orbits}
Let $m\ge3$,  $\chi=\chi^{(m-1,1)}$, and  $V_\alpha^*\ne0$. Then $V_\alpha^*$ has an orthogonal $*$-basis if and only if $m$ is even, $\mu(\alpha)=(m/2,m/2)$, and a real Hadamard matrix of order $m$ exists.
\end{thm}

\begin{proof}
Let $b_1,\ldots,b_r$ be the distinct entries of $\alpha$. Put
$$
 I_j=\{i:\alpha_i=b_j\},\qquad
 \mu_j=|I_j|,\qquad p_j=\frac{\mu_j}{m}
 \quad(1\le j\le r).
$$
We first show that the existence of an orthogonal $*$-basis forces $r=2$ and $\mu_1=\mu_2$. We shall then describe the projected tensors
explicitly in this case.

Recall from Example~\ref{incid} that $S_m$ acts on $\mathbb C^m$ by $g f_i=f_{g(i)}$ and that the subspace
$$
 U=\left\{\sum_{i=1}^m c_i f_i:\ \sum_{i=1}^m c_i=0\right\}
$$
affords $\chi^{(m-1,1)}$. Let $H=\operatorname{Stab}(\alpha)$. Its elements permute the indices within each $I_j$ independently.
Thus a vector $\sum_i c_i f_i$ is fixed by $H$ precisely when, for each $j$, all the $c_i$ with $i\in I_j$ have a common value $d_j$.
Such a vector belongs to $U$ if and only if
$$
 \mu_1d_1+\cdots+\mu_rd_r=0.
$$
This is one non-trivial linear equation in $r$ unknowns, so $\dim U^H=r-1$.  Since the action of
$S_m$ on $O_\alpha$ is transitive, the map
$$
 gH\longmapsto \alpha^g
$$
is an $S_m$-equivariant bijection from the set of left cosets of $H$ in $S_m$ onto $O_\alpha$. Hence the action of $S_m$ on $W_\alpha=\langle e^{\otimes}_{\beta}:\ \beta\in O_\alpha\rangle$ is equivalent to the permutation representation of $S_m$ on the left cosets of $H$. In particular, the character afforded by $W_\alpha$ is $\operatorname{Ind}_H^{S_m}(1_H)$, where $1_H$ denotes the trivial character of $H$. By Frobenius reciprocity, the multiplicity of $U$ in $W_\alpha$ is
$$
 \begin{aligned}
 {}[\chi,\operatorname{Ind}_H^{S_m}(1_H)]
 &=[\chi|_H,1_H]\\
 &=\dim U^H\\
 &=r-1.
 \end{aligned}
$$
The second equality follows from the fact that the multiplicity of the trivial character in the restriction of $\chi$ to $H$ is equal to the dimension of the subspace of $H$-fixed vectors in $U$.

We now explain how the symmetrizer acts on the irreducible summands of $W_\alpha$. Recall that
$$
 S_\chi=\frac{\chi(1)}{m!}
 \sum_{g\in S_m}\chi(g^{-1})P_g.
$$
Let $M$ be an arbitrary irreducible $S_m$-submodule of $W_\alpha$ affording the character $\psi$. We have
$$
 S_\chi|_M=
 \begin{cases}
 I_M,&\text{if }\psi=\chi,\\
 0,&\text{if }\psi\ne\chi.
 \end{cases}
$$
and, by complete reducibility and the multiplicity calculation above
$$
 W_\alpha=U_1\oplus\cdots\oplus U_{r-1}
 \oplus M_1\oplus\cdots\oplus M_l,
$$
where each $U_i$ is isomorphic to $U$ and each $M_k$ affords an irreducible character different from $\chi$. Hence
$$
 S_\chi(U_i)=U_i,\qquad S_\chi(M_k)=0
$$
and consequently,
$$
 V_\alpha^*=S_\chi(W_\alpha)
 =U_1\oplus\cdots\oplus U_{r-1}.
$$
Since $\dim U_i=\chi^{(m-1,1)}(1)=m-1$ for every $i$, we obtain
$$
 D=\dim V_\alpha^*=(m-1)(r-1).
$$
In particular, our assumption $V_\alpha^*\ne0$ implies that
$r\ge2$.

Suppose that a subset $B\subseteq O_\alpha$ gives an orthogonal $*$-basis. Thus $|B|=D$. We compare the number of occurrences of $b_j$ in a fixed position $i$ among the sequences in $B$ with the corresponding number among all the sequences in $O_\alpha$. For this purpose put
$$
 \mathbf x_{ij}=\sum_{\substack{\beta\in O_\alpha\\\beta_i=b_j}}
                  e_\beta^\otimes,\qquad
 \mathbf z_{ij}=\mathbf x_{ij}
                 -p_j\sum_{\beta\in O_\alpha}e_\beta^\otimes .
$$
We shall apply Theorem~\ref{parse} to $\mathbf z_{ij}$. We must first verify that this tensor belongs to $V_\alpha^*$.

Fix $j$ and define $F_j:\mathbb C^m\to W_\alpha$ by $F_j(f_i)=\mathbf x_{ij}$. Since $(\beta^g)_{g(i)}=\beta_i$, the permutation $g$ sends the sequences occurring in $\mathbf x_{ij}$ bijectively onto those occurring in $\mathbf x_{g(i),j}$. Therefore $P_gF_j(f_i)=F_j(gf_i)$ for every $i$, so $F_j$ commutes with the action of $S_m$. In the sum $\sum_k\mathbf x_{kj}$ each $e_\beta^\otimes$ occurs exactly $\mu_j$ times, once for each
occurrence of $b_j$ in $\beta$. It follows that
$$
 F_j\left(f_i-\frac1m\sum_{k=1}^m f_k\right)
 =\mathbf x_{ij}-\frac{\mu_j}{m}
            \sum_{\beta\in O_\alpha}e_\beta^\otimes
 =\mathbf z_{ij}.
$$
The vector in parentheses belongs to $U$. Since $U$ is irreducible, the kernel of $F_j|_U$ is either $U$ or zero. Thus $F_j(U)$ is either zero or a copy of $U$ in $W_\alpha$. In both cases $F_j(U)\subseteq V_\alpha^*$, as required.

Write $N=|O_\alpha|$ and put
$$
 n_{ij}=|\{\beta\in O_\alpha:\beta_i=b_j\}|,\qquad
 c_{ij}=|\{\beta\in B:\beta_i=b_j\}|.
$$
Fix $j$ and choose distinct $i,k\in\{1,\ldots,m\}$. The transposition $(i\,k)$ gives a bijection
$$
 \{\beta\in O_\alpha:\beta_i=b_j\}
 \longrightarrow
 \{\beta\in O_\alpha:\beta_k=b_j\}.
$$
Hence $n_{ij}=n_{kj}$, showing that $n_{ij}$ is independent of $i$. It follows that
$$
 \sum_{k=1}^m n_{kj}=m n_{ij}.
$$
On the other hand, the sum on the left counts the total number of occurrences of $b_j$ in all the sequences belonging to $O_\alpha$. Since every sequence in $O_\alpha$ is obtained by permuting the entries of $\alpha$, each of them contains exactly $\mu_j$ entries equal to $b_j$. As there are $N$ such sequences, we obtain
$$
 \sum_{k=1}^m n_{kj}=N\mu_j.
$$
Comparing these two equalities, we conclude that
$$
 n_{ij}=\frac{N\mu_j}{m}=Np_j.
$$
The coefficient of $e_\beta^\otimes$ in $\mathbf z_{ij}$ is $1-p_j$ if $\beta_i=b_j$ and $-p_j$ otherwise. Since the decomposable basis tensors are orthonormal, we obtain
$$
 \|\mathbf z_{ij}\|^2
 =Np_j(1-p_j)^2+(N-Np_j)p_j^2=Np_j(1-p_j).
$$

Among the $D$ sequences in $B$, exactly $c_{ij}$ give the first coefficient and $D-c_{ij}$ give the second. Applying Theorem~\ref{parse} with $\mathbf p=\mathbf q=\mathbf z_{ij}$ therefore gives
$$
 Dp_j(1-p_j)=\frac DN\|\mathbf z_{ij}\|^2
 =c_{ij}(1-p_j)^2+(D-c_{ij})p_j^2.
$$
The right hand side is $c_{ij}(1-2p_j)+Dp_j^2$. Subtracting $Dp_j^2$ from both sides and collecting terms gives
$$
 (1-2p_j)(c_{ij}-Dp_j)=0.
$$
Thus $c_{ij}=Dp_j$ whenever $p_j\ne1/2$.

Fix $i$. If at most one of the $p_j$ equals $1/2$, then in fact $c_{ij}=Dp_j$ for every $j$. Indeed, each sequence in $B$ belongs to exactly one of the sets $\{\beta\in O_\alpha:\beta_i=b_j\}$, so
$$
 \sum_{j=1}^r c_{ij}=|B|=D=\sum_{j=1}^r Dp_j.
$$
If none of the $p_j$ is equal to $1/2$, then we have $c_{ij}=Dp_j$ for every $j$. Otherwise, suppose that $p_k=1/2$. Then $c_{ij}=Dp_j$
for every $j\ne k$. Since
$$
 \sum_{j=1}^r c_{ij}=D,\qquad
 \sum_{j=1}^r p_j=1,
$$
we obtain
$$
 \begin{aligned}
 c_{ik}
 &=D-\sum_{j\ne k}c_{ij}\\
 &=D-D\sum_{j\ne k}p_j\\
 &=D-D(1-p_k)\\
 &=Dp_k.
 \end{aligned}
$$
This proves the claim. Now, recalling that $D=(m-1)(r-1)$ and $p_j=\mu_j/m$, we obtain
$$
 c_{ij}=Dp_j=\frac{(m-1)(r-1)\mu_j}{m}
 \qquad(1\le j\le r).
$$
Since $c_{ij}$ is a non-negative integer, it follows that
$$
 m\mid(m-1)(r-1)\mu_j
 \qquad(1\le j\le r).
$$
Since $\gcd(m,m-1)=1$, we have $m\mid(r-1)\mu_j$ for every $j$. The $r$ numbers $(r-1)\mu_j/m$ are therefore positive integers. Their sum equals $(r-1)(\mu_1+\cdots+\mu_r)/m=r-1<r$, which is impossible.

We conclude that at least two of the $p_j$ equal $1/2$. All $p_j$ are positive and their sum is one. Hence $r=2$, $p_1=p_2=1/2$, and $m$ is even. In particular, $D=m-1$.

Now let $m=2k$ and $\mu(\alpha)=(k,k)$. We no longer assume that a basis has been chosen. As in Example~\ref{incid}, identify each sequence with the $k$-subset $X$ of positions occupied by $b_2$. Write $e_X^\otimes$ for its decomposable tensor and $e_X^*=T(\chi,\alpha)e_X^\otimes$. Our aim is to compute $\langle e_X^*,e_Y^*\rangle$ for two $k$-subsets $X, Y$.

For each $i\in\{1,\ldots,m\}$ put
$$
 \mathbf x_i=\sum_{\substack{X\subseteq\{1,\ldots,m\}\\ |X|=k,\ i\in X}}e_X^\otimes .
$$
Thus $\mathbf x_i$ is the sum over all $k$-subsets containing $i$. Since $X$ records the positions occupied by $b_2$, we have $\mathbf x_i=\mathbf x_{i2}$ in the notation used earlier in the proof.
Let $J:U\to W_\alpha$ be the restriction of $F_2$ to $U$. For $u=\sum_{i=1}^m u_i f_i\in U$ we have
$$
 Ju=\sum_{i=1}^m u_i\mathbf x_i
    =\sum_{|X|=k}\left(\sum_{i\in X}u_i\right)e_X^\otimes .
$$
We have already proved that $J(U)\subseteq V_\alpha^*$. By Example~\ref{incid}, the inner product $\langle\mathbf x_i,\mathbf x_j\rangle$ is
$a=\binom{m-1}{k-1}$ for $i=j$ and $b=\binom{m-2}{k-2}$ for $i\ne j$. For $u,v\in U$ this gives
$$
\begin{aligned}
 \langle Ju,Jv\rangle
 &=a\sum_i u_i\overline{v_i}
   +b\sum_{i\ne j}u_i\overline{v_j}\\
 &=(a-b)\sum_i u_i\overline{v_i}
   +b\left(\sum_i u_i\right)\overline{\left(\sum_j v_j\right)}
 =c\langle u,v\rangle ,
\end{aligned}
$$
where $c=a-b=\binom{m-2}{k-1}>0$. In particular $\|Ju\|^2=c\|u\|^2$, so $J$ is injective. Since both $U$ and $V_\alpha^*$ have dimension $m-1$, it follows that $J(U)=V_\alpha^*$.

Let $\mathbf f=\sum_{i=1}^m f_i$ and $\mathbf f_X=\sum_{i\in X}f_i$. The vector $w_X=\mathbf f_X-\frac12\mathbf f$ belongs to $U$, since the sum
of its coefficients is $k-m/2=0$. We claim that
$$
 e_X^*=\frac1c Jw_X.
$$
Indeed, for every $u\in U$, the coefficient formula for $Ju$ gives
$$
 \langle Ju,e_X^\otimes\rangle
 =\sum_{i\in X}u_i
 =\langle u,w_X\rangle
 =\left\langle Ju,\frac1c Jw_X\right\rangle .
$$
The middle equality uses $\sum_i u_i=0$. Thus $e_X^\otimes-c^{-1}Jw_X$ is perpendicular to $J(U)=V_\alpha^*$. Since $c^{-1}Jw_X$ belongs to this space, it is the orthogonal projection of $e_X^\otimes$ onto it. This proves the claim.

Put $h_X=2w_X=2\mathbf f_X-\mathbf f$ and write $h_X=(h_{X,1},\ldots,h_{X,m})$. Then $h_{X,i}=1$ if $i\in X$ and $h_{X,i}=-1$ otherwise. The formula just proved gives
$$
 \langle e_X^*,e_Y^*\rangle
 =\frac{1}{4c^2}\langle Jh_X,Jh_Y\rangle
 =\frac{1}{4c}\langle h_X,h_Y\rangle .
$$
Hence two of the projected tensors are orthogonal precisely when the corresponding sign vectors are orthogonal.

Since $m=2k$, each $h_X$ has $k$ entries equal to $1$ and $k$ entries equal to $-1$. It follows that
$$
 \langle h_X,\mathbf f\rangle=2k-m=0,\qquad
 \|h_X\|^2=m.
$$
Taking $Y=X$ in the preceding inner product formula gives
$$
 \|e_X^*\|^2=\frac{m}{4c}>0.
$$

Suppose first that $V_\alpha^*$ admits an orthogonal $*$-basis. Since $\dim V_\alpha^*=m-1$, there exist $k$-element subsets $X_1,\ldots,X_{m-1}$ of
$\{1,\ldots,m\}$ such that
$$
 \{e_{X_1}^*,\ldots,e_{X_{m-1}}^*\}
$$
is an orthogonal basis of $V_\alpha^*$. By the above equivalence, the vectors
$$
 h_{X_1},\ldots,h_{X_{m-1}}
$$
are mutually orthogonal. Since each of these vectors is also perpendicular to $\mathbf f$, we obtain $m$ mutually orthogonal vectors
$$
 \mathbf f,h_{X_1},\ldots,h_{X_{m-1}}
$$
in $\mathbb R^m$, each having squared norm $m$. Consider the $m\times m$ matrix
$$
 H=
 \begin{pmatrix}
  1&1&\cdots&1\\
  h_{X_1,1}&h_{X_1,2}&\cdots&h_{X_1,m}\\
  h_{X_2,1}&h_{X_2,2}&\cdots&h_{X_2,m}\\
  \vdots&\vdots&\ddots&\vdots\\
  h_{X_{m-1},1}&h_{X_{m-1},2}&\cdots&h_{X_{m-1},m}
 \end{pmatrix}.
$$
Every entry of $H$ is either $1$ or $-1$. Furthermore, the $(i,j)$-entry of $HH^{\mathsf T}$ is the inner product of the $i$th and $j$th rows of $H$. Hence
$$
 HH^{\mathsf T}=mI_m,
$$
showing that $H$ is a real Hadamard matrix of order $m$.

Conversely, suppose that $H=(h_{ij})$ is a real Hadamard matrix of order $m$. We first show that we may assume that every entry in the first row of $H$ is $1$. For this purpose, put
$$
 P=\operatorname{diag}(h_{11},h_{12},\ldots,h_{1m})
$$
and let $\widetilde H=HP$. Thus $\widetilde H$ is obtained from $H$ by multiplying its $j$th column by $h_{1j}$ for every $1\le j\le m$. Since $h_{1j}=\pm1$, we have
$$
 PP^{\mathsf T}=I_m.
$$
It follows that
$$
 \widetilde H\widetilde H^{\mathsf T}
 =HPP^{\mathsf T}H^{\mathsf T}
 =HH^{\mathsf T}=mI_m.
$$
Moreover, every entry of $\widetilde H$ is still either $1$ or $-1$, and its $(1,j)$-entry is $h_{1j}^2=1$. Thus $\widetilde H$ is a Hadamard matrix whose first row consists entirely of ones. We continue to denote the normalized matrix by $H=(h_{ij})$. For each $2\le i\le m$, put
$$
 A_{i-1}=\{j:1\le j\le m,\ h_{ij}=1\}.
$$
Since the $i$th row of $H$ is perpendicular to its first row, we have
$$
 \begin{aligned}
 0
 &=\sum_{j=1}^mh_{ij}h_{1j}\\
 &=\sum_{j=1}^mh_{ij}\\
 &=|A_{i-1}|-(m-|A_{i-1}|)\\
 &=2|A_{i-1}|-m.
 \end{aligned}
$$
Consequently,
$$
 |A_{i-1}|=\frac m2=k.
$$
Thus the $i$th row of $H$ is precisely the vector $h_{A_{i-1}}$. In particular, the vectors
$$
 h_{A_1},\ldots,h_{A_{m-1}}
$$
are mutually orthogonal. Hence, for $1\le i,j\le m-1$, we obtain
$$
 \begin{aligned}
 \langle e_{A_i}^*,e_{A_j}^*\rangle
 &=\frac{1}{4c}\langle h_{A_i},h_{A_j}\rangle\\
 &=
 \begin{cases}
 \displaystyle\frac{m}{4c},&\text{if }i=j,\\[2mm]
 0,&\text{if }i\ne j.
 \end{cases}
 \end{aligned}
$$
Since $c>0$, all the tensors $e_{A_1}^*,\ldots,e_{A_{m-1}}^*$ are non-zero and mutually orthogonal.  Finally, since $\dim V_\alpha^*=m-1$, the family
$$
 \{e_{A_1}^*,\ldots,e_{A_{m-1}}^*\}
$$
is an orthogonal $*$-basis of $V_\alpha^*$.
\end{proof}

\begin{rem}
Let $\chi=\chi^{(m-1,1)}$ as in Theorem~\ref{standard-orbits}. Suppose that $m=2k$ and $\mu(\alpha)=(k,k)$. Let $X$ and $Y$ be $k$-subsets of $\{1,\ldots,m\}$. Since $h_X=2\mathbf f_X-\mathbf f$, we have
$$
\begin{aligned}
 \langle h_X,h_Y\rangle
 &=4|X\cap Y|-2|X|-2|Y|+m\\
 &=4|X\cap Y|-m.
\end{aligned}
$$
Consequently,
$$
 e_X^*\perp e_Y^*
 \quad\Longleftrightarrow\quad
 |X\cap Y|=\frac{m}{4}.
$$
In particular, if $m\equiv2\pmod4$, then no two members of the family $(e_\beta^*)_{\beta\in O_\alpha}$ are orthogonal.
\end{rem}

\begin{cor}
Let $m\ge3$ and $\chi=\chi^{(m-1,1)}$. If $4\nmid m$, then no non-zero orbital subspace $V_\alpha^*$ admits an orthogonal $*$-basis.
\end{cor}

\begin{proof}
This follows immediately from Theorem~\ref{standard-orbits} and the preceding remark, since in the balanced case $\dim V_\alpha^*=m-1\ge2$.
\end{proof}

The Hadamard conjecture asserts that a real Hadamard matrix exists for every positive order divisible by four. By Theorem~\ref{standard-orbits} and the preceding corollary, this conjecture is equivalent to the following assertion. For every $m\ge3$, every $n\ge2$ and $\chi=\chi^{(m-1,1)}$, a non-zero orbital subspace $V_\alpha^*$ admits an orthogonal $*$-basis if and only if
$$
 4\mid m\qquad\text{and}\qquad
 \mu(\alpha)=(m/2,m/2).
$$
Indeed, if the Hadamard conjecture holds, the corollary gives the necessary divisibility by four, and Theorem~\ref{standard-orbits} gives the condition on $\mu(\alpha)$ and the converse.
To see that the assertion implies the conjecture, let $m$ be any positive multiple of four. Take $n=2$ and let $\alpha$ consist of $m/2$ ones followed by $m/2$ twos. Since $r=2$, the dimension formula in the proof of Theorem~\ref{standard-orbits} gives $\dim V_\alpha^*=m-1>0$. The assertion gives an orthogonal $*$-basis of this space. Theorem~\ref{standard-orbits} now gives a real Hadamard matrix of order $m$.

\section{Integral pairings in tabloid modules}\label{sec:pair}
\paragraph{A test using a single inner product.}\quad We use Theorem~\ref{allmu} as follows. Let $\alpha\in\Gamma_n^m$ have multiplicity partition $\mu$
with $K_{\lambda\mu}>0$. Suppose that $V_\alpha^*$ admits an orthogonal $*$-basis. Since $\dim V_\alpha^*=\chi^\lambda(1)K_{\lambda\mu}$,
Theorem~\ref{allmu} gives
$$
 |O_\alpha|\mid \chi^\lambda(1)K_{\lambda\mu}d_{\lambda\mu}.
$$
For any $\mathbf p,\mathbf q\in L_{\lambda\mu}$, their inner product is an integer multiple of $d_{\lambda\mu}$ by definition. Consequently
$$
 |O_\alpha|\mid
 \chi^\lambda(1)K_{\lambda\mu}\langle\mathbf p,\mathbf q\rangle.
$$
Thus a single pair for which this divisibility fails proves that $V_\alpha^*$ has no orthogonal $*$-basis. We can use this test even when
the exact value of $d_{\lambda\mu}$ is unknown.

We begin with the critical orbit $\mu=\lambda$, where $L_{\lambda\lambda}=S^\lambda_{\mathbb Z}$. Here we can take our two vectors to be polytabloids $v_t,v_{t'}$ of shape $\lambda$. Later, in Proposition~\ref{moveone}, we shall use these same polytabloids to test an orbit of a different multiplicity partition. We describe the map used for that purpose now.

Fix a partition $\lambda=(\lambda_1,\ldots,\lambda_s)$, a row index $i<s$, and an integer $k\ge1$. Write $a=\lambda_i$ and $b=\lambda_{i+1}$
and assume $a-k\ge b+k$. Define $\mu$ by
$$
 \mu_i=a-k,\qquad \mu_{i+1}=b+k,\qquad
 \mu_j=\lambda_j\quad(j\ne i,i+1).
$$

The inequality ensures that the two new parts remain in decreasing order. A tabloid $F$ of shape $\lambda$ is determined by its numbered
row sets $F_1,\ldots,F_s$. For each $k$-element subset $A\subseteq F_i$, let $F^A$ be the tabloid with row sets
$$
 (F^A)_j=
 \begin{cases}
   F_i\setminus A,&j=i,\\
   F_{i+1}\cup A,&j=i+1,\\
   F_j,&j\ne i,i+1 .
 \end{cases}
$$
These sets still partition $\{1,\ldots,m\}$, and their sizes are $\mu_1,\ldots,\mu_s$. Thus $F^A$ is a tabloid of shape $\mu$. Define
$$
 F_{\lambda,i,k}:M^\lambda_{\mathbb Z}\longrightarrow M^\mu_{\mathbb Z},
 \qquad
 F_{\lambda,i,k}(F)=\sum_{\substack{A\subseteq F_i\\|A|=k}}F^A,
$$
and extend by $\mathbb Z$-linearity. There are $\binom{a}{k}$ distinct summands because the entries removed from row $i$ recover $A$. The notation $F_k$ in Proposition~\ref{moveone} abbreviates $F_{\lambda,i,k}$ once $\lambda$ and $i$ have been fixed. Thus $a$ and $b$ are the lengths of the two specified rows. The definition applies to any number of rows.

For example, for $\lambda=(3,1)$, $i=1$ and $k=1$ we obtain
$$
 F_{(3,1),1,1}\!\left(\tabloidthreeone{1}{2}{3}{4}\right)
 =
 \tabloidtwotwo{2}{3}{1}{4}
 +\tabloidtwotwo{1}{3}{2}{4}
 +\tabloidtwotwo{1}{2}{3}{4}.
$$
For an example where the chosen rows are not the first two, take $\lambda=(3,3,1)$, $i=2$ and $k=1$. Suppose the three row sets of $F$ are $\{1,2,3\}$, $\{4,5,6\}$ and $\{7\}$, respectively. We choose $A=\{4\},\{5\}$ or $\{6\}$ from the second row. In the first summand the rows are $\{1,2,3\}$, $\{5,6\}$ and $\{4,7\}$. The other two summands are obtained by moving $5$ or $6$ in the same way. All three have shape $(3,2,2)$ and the same first row $\{1,2,3\}$.

In Proposition~\ref{moveone} we shall prove that $F_k(v_t)$ belongs to $L_{\lambda\mu}$ and that
$$
 \langle F_k(v_t),F_k(v_{t'})\rangle
 =\binom{a-b}{k}\langle v_t,v_{t'}\rangle.
$$
This explains why we shall introduce a second orbit: once the proposition is proved, computing the pairing on the right will also give an integral
pairing on that orbit. We now return to the critical orbit. The following calculation uses only the definition of a polytabloid and the orthonormality of the tabloids.

\paragraph{The row--column intersection criterion.}
To compute $\langle v_t,v_{t'}\rangle$, we first ask a simpler question. Given a tableau $t$ and a tabloid $F$ of the same shape, can we rearrange the entries \emph{within the columns of $t$} so that the rows of the resulting tableau are the rows of $F$? If so, the sign of this permutation is the coefficient of $F$ in $v_t$.

Consider the following tableau and tabloid of shape $(2,1)$:
$$
 t=\begin{array}{|c|c|}\hline 1&2\\\hline
 3&\multicolumn{1}{c}{}\\\cline{1-1}\end{array}
 \qquad\qquad F=\tabloidtwoone{2}{3}{1}.
$$
In any rearrangement allowed by $t$, the entries $1$ and $3$ must stay in the first column, and $2$ must stay in the second column. Now look at the bottom box. The bottom row of $F$ is $\{1\}$, so we must put $1$ in that box. This forces $3$ into the top box of the first column. The entry $2$ stays where it is. The resulting top row contains $3$ and $2$, as required. We have found exactly one rearrangement, the transposition $(1\,3)$. It contributes $-F$ to $v_t$. The only other column permutation is the identity, so the whole expansion is
$$
 v_t=\tabloidtwoone{1}{2}{3}-\tabloidtwoone{2}{3}{1}.
$$
For comparison, consider $E=\tabloidtwoone{1}{3}{2}$. Its bottom box would have to contain $2$. That box is in the first column of $t$, whose entries are $1$ and $3$. Thus $E$ cannot occur in $v_t$.

The same argument works for any shape. The following observation lets us decide what to put in each box. Fix a column of $t$, and write $C$ for its set of entries and $h$ for its height. Write $F_r$ for the set of entries in row $r$ of $F$. The box in row $r$ of the chosen column must receive an entry from $C$, because we permute within columns. It must also receive an entry from $F_r$, because the resulting row must be $F_r$. Thus the candidates for this box are exactly the entries in $C\cap F_r$. In the preceding example the first column gives
$$
 C=\{1,3\},\qquad
 C\cap F_1=\{3\},\qquad C\cap F_2=\{1\}.
$$
These two intersections tell us at once how to fill both boxes.

More generally, the required rearrangement exists if and only if, for every column of $t$ with entry set $C$ and height $h$,
$$
 |C\cap F_r|=1\qquad (1\le r\le h).
$$
Indeed, in a successful rearrangement, precisely one entry of that column lies in each of its $h$ rows. Conversely, suppose the displayed
condition holds. Fill the box in row $r$ of the column with the unique entry of $C\cap F_r$. The row sets of a tabloid are disjoint, so this
uses $h$ different entries. Since $C$ has exactly $h$ entries, the column is filled with all its original entries. Repeat this in each
column. Every entry is now in its prescribed row, and every box was filled in the only possible way. This proves both existence and uniqueness. We call this necessary and sufficient condition {\em row-column intersection criterion}.

It will be convenient to express this test using the row numbers $\rho_F(x)$. Read the entries of one column of $t$ from top to bottom, and replace each entry $x$ by the number $\rho_F(x)$ of its row in $F$. For the first column in our example we read $1,3$ and obtain $2,1$: the upper entry must go down and the lower entry must go up. In a column of height $h$ the test just proved says that the list must contain each of $1,\ldots,h$ exactly once. If it does, the list describes a permutation of the row positions. Its sign is the sign of the required rearrangement in that column: interchanging two entries interchanges their two positions, and both operations have sign $-1$. Rearrangements in different columns act on disjoint sets of entries, so their signs multiply. For instance, if two columns each require one interchange and all other entries stay in place, the coefficient of $F$ is $(-1)(-1)=+1$.

Write $\epsilon_t(F)$ for the coefficient of $F$ in $v_t$. It is zero when some column fails the test. Otherwise it is the product of the column signs just described. To see how these coefficients give an inner product, return to shape $(2,1)$ and write $x_j$ for the tabloid whose bottom row is $\{j\}$. The tableau $t$ above gives $v_t=x_3-x_1$. Choose $t'$ with top row $1,3$ and bottom row $2$. Its first column contains $1,2$, so $v_{t'}=x_2-x_1$. Since distinct tabloids are orthogonal and each has norm one,
$$
 \langle v_t,v_{t'}\rangle=\langle x_3-x_1,x_2-x_1\rangle
 =(-1)(-1)\langle x_1,x_1\rangle=1.
$$
Only $x_1$ occurs in both expansions. Its contribution is the product of its two coefficients.

For arbitrary $t,t'$, let $\operatorname{supp}(v_t)$ denote the set of tabloids occurring in $v_t$ with non-zero coefficient. Expanding both polytabloids in the orthonormal tabloid basis gives, in exactly the same way,
\begin{equation}\label{eq:signed}
 \langle v_t,v_{t'}\rangle=
 \sum_{F\in\operatorname{supp}(v_t)\cap\operatorname{supp}(v_{t'})}
           \epsilon_t(F)\epsilon_{t'}(F).
\end{equation}
Each common tabloid contributes $+1$ if its coefficients agree and $-1$ if they have opposite signs. For instance, replacing $t'$ in the example by $(1\,3)t$ gives $v_{t'}=x_1-x_3$. Both common tabloids then have opposite coefficients, so the inner product is $-2$.

\paragraph{James' bounds and their consequences.}
The integer $d_\lambda$ in our work is denoted by James as  $g^\lambda$ in \cite[Definition 10.3]{james}. The following bounds are his Theorem 10.4. See also \cite[Theorem 2.1]{jm}.

\begin{lem}[James' bounds]\label{rev}
Write $m_r=|\{i:\lambda_i=r\}|$ and $A_\lambda=\prod_r(m_r!)^r$. Then
$$
 \prod_r m_r!\mid d_\lambda\mid A_\lambda.
$$
\end{lem}

\begin{cor}\label{regular-prime}
Let $p$ be a prime and suppose $\lambda$ is $p$-regular, that is, each part occurs fewer than $p$ times. If
$$
 v_p\!\left(\frac{m!}{\prod_i\lambda_i!}\right)>v_p\!\left(\chi^\lambda(1)\right),
$$
then the critical orbit has no orthogonal $*$-basis in any dimension $n\ge\ell(\lambda)$.
\end{cor}

\begin{proof}
Since $\lambda$ is $p$-regular, $m_r<p$ for every $r$. Hence $p$ divides none of the factors $m_r!$ of $A_\lambda$. By Lemma~\ref{rev}, $d_\lambda\mid A_\lambda$, so $v_p(d_\lambda)=0$.  Suppose that the critical orbital subspace admits an orthogonal $*$-basis. By Theorem~\ref{mainarith},
$$
 m!\mid \chi^\lambda(1)R_\lambda d_\lambda.
$$
Since $N=m!/R_\lambda$, this is equivalent to $N\mid\chi^\lambda(1)d_\lambda$. As $v_p(d_\lambda)=0$, we obtain $v_p(N)\le v_p(\chi^\lambda(1))$, contrary to the hypothesis.

\end{proof}

\begin{rem}
In Corollary~\ref{regular-prime}, the assumption that $\lambda$ is $p$-regular gives $v_p(d_\lambda)=0$. Suppose instead that $\lambda$ is $p$-singular, so that some part of $\lambda$ occurs at least $p$ times. Then $m_r\ge p$ for some $r$, and James' lower bound $\prod_r m_r!\mid d_\lambda$ gives $p\mid d_\lambda$. One can now ask for the largest exponent $e$ such that $p^e\mid d_\lambda$. By the definition of $d_\lambda$, this is the largest $e$ for which
$$
 p^e\mid\langle v_t,v_{t'}\rangle
 \qquad\text{for every pair of tableaux $t,t'$ of shape $\lambda$.}
$$
This exponent is the $p$-Schaper number of $\lambda$. Its relevance here follows from Theorem~\ref{mainarith}: if the critical orbital subspace admits an orthogonal $*$-basis, then $q_\lambda\mid d_\lambda$, and hence $v_p(q_\lambda)\le v_p(d_\lambda)$ for every prime $p$.

Fayers' criterion, recalled by Jolliffe and Martin~\cite{jm}, characterizes the partitions for which $p^2\mid d_\lambda$. For $p=2$, Jolliffe and Martin also characterize those for which $2^3\mid d_\lambda$ and those for which $2^4\mid d_\lambda$. For two-row and two-column partitions, K\"unzer and Nebe~\cite{kn} determine the elementary divisors of the Specht Gram matrix. Their results determine $d_\lambda$ in these cases, since $d_\lambda$
is the first invariant factor of that matrix.
\end{rem}

We now apply James' upper bound $d_\lambda\mid A_\lambda$ to a different family of partitions. Suppose that the parts greater than one are pairwise distinct and that the part $1$ occurs $b$ times. Then $A_\lambda=b!$. The following corollary follows by comparing this upper bound with the  denominator $q_\lambda$.

\begin{cor}\label{Cor-distinct}
If all parts greater than one are distinct and $\chi^\lambda(1)>1$, then $q_\lambda\nmid d_\lambda$.
\end{cor}

\begin{proof}
Let $b=m_1$, the number of parts equal to one. For $r>1$ we have $m_r\le1$, so $A_\lambda=b!$ and Lemma~\ref{rev} gives $d_\lambda\mid b!$. Since $\chi^\lambda(1)>1$, the diagram has at least two rows and its first row has length greater than one. The last $b$ rows have one box each, with hook lengths $b,b-1,\ldots,1$. In every other row $i$, the hook at $(i,j)$ contains at least the $\lambda_i-j+1$ boxes from $(i,j)$ to the end of that row. At $(1,1)$ the inequality is strict because there is a box below it. Multiplying over the diagram gives
$$
 H_\lambda>b!\prod_{\lambda_i>1}\lambda_i!=b!R_\lambda .
$$
This also covers $b=0$, with $0!=1$. If $q_\lambda\mid d_\lambda$, then $q_\lambda\mid b!$. But $q_\lambda$ is the denominator of $R_\lambda/H_\lambda$ in lowest terms. Thus $b!R_\lambda/H_\lambda$ would be an integer, whereas the displayed inequality places it strictly between zero and one.

\end{proof}

\paragraph{Interchanges between adjacent columns.}
Fayers \cite[Proposition~3.6]{fayers} gives a general signed counting formula for inner products of polytabloids. For tableaux obtained by successive interchanges between adjacent columns, we evaluate the inner product explicitly by counting the common tabloids and determining their signs.

\begin{thm}[Successive column interchanges]\label{path}
Let $\lambda'=(a_1,a_2,\ldots,a_\ell)$, where $a_1\ge a_2\ge\cdots\ge a_\ell$.  Put $k_0=k_\ell=0$, and let $k_1,\ldots,k_{\ell-1}$ be non-negative integers satisfying
$$
 k_{j-1}+k_j\le a_j\qquad(1\le j\le\ell).
$$
For every tableau $t$ of shape $\lambda$, there is a tableau $t'$ of the same shape such that
$$
 \langle v_t,v_{t'}\rangle=\frac{C_\lambda}
 {\displaystyle\prod_{j=1}^{\ell-1}\binom{a_j}{k_j}}.
$$
In particular, $d_\lambda$ divides the right hand side of this equality.
\end{thm}

\begin{proof}
We will construct $t'$ by successive interchanges of entries between columns of $t$. We use the notation $[a]=\{1,\ldots,a\}$. Set $I_0=I_\ell=\varnothing$. We need sets $I_1,\ldots,I_{\ell-1}$ satisfying
$$
 I_j\subseteq[a_{j+1}],\qquad |I_j|=k_j,\qquad
 I_j\cap I_{j+1}=\varnothing\qquad(1\le j<\ell).
$$
Such a choice always exists. Indeed, choose the sets from right to left. If $\ell=1$, there are no sets to choose. Suppose $\ell\ge2$.
First choose any $k_{\ell-1}$ elements from $[a_\ell]$ to form $I_{\ell-1}$. This is possible because $k_\ell=0$ and $k_{\ell-1}+k_\ell\le a_\ell$.

Now proceed from right to left. For $1\le j\le\ell-2$, suppose $I_{j+1}$ has already been chosen. By construction,
$$
 I_{j+1}\subseteq[a_{j+2}]\subseteq[a_{j+1}],
$$
where the second inclusion follows from $a_{j+2}\le a_{j+1}$. To form $I_j$, we may therefore choose any $k_j$ elements from $[a_{j+1}]\setminus I_{j+1}$. There are enough elements because
$$
 \bigl|[a_{j+1}]\setminus I_{j+1}\bigr|
 =a_{j+1}-k_{j+1}\ge k_j.
$$

Fix one such family. Let $t_{ij}$ denote the entry of $t$ in row $i$, column $j$. For $i\in I_j$, exchange $t_{ij}$ with $t_{i,j+1}$. Both boxes exist since $i\le a_{j+1}\le a_j$. Within a column $j$, the two sets of boxes used have row sets $I_{j-1}$ and $I_j$, which are disjoint. Thus each box is used at most once. Write $w$ for the product of these transpositions and put $t'=wt$. Their number is $K=\sum_{j=1}^{\ell-1}k_j$, so $\operatorname{sgn}(w)=(-1)^K$. If $\ell=1$, then $t'=t$ and the asserted pairing is $\|v_t\|^2=C_\lambda$. Assume henceforth that $\ell\ge2$.

For any tableau $q$ of shape $\lambda$, write $C_j(q)$ for the set of entries in its $j$th column. Thus $|C_j(q)|=a_j$.

We use the following form of the row-column intersection criterion. Let $F=(F_1,\ldots,F_s)$ be a tabloid of shape $\lambda$, where $F_r$ is the set of entries in row $r$. Then
$$
 F\in\operatorname{supp}(v_q)
 \quad\Longleftrightarrow\quad
 |F_r\cap C_j(q)|=
 \begin{cases}
  1,&r\le a_j,\\
  0,&r>a_j
 \end{cases}
 \quad\text{for every $r$ and $j$.}
$$
Note that this is also equivalent to saying that there is a unique $g\in C_q$ such that $\{gq\}=F$. In particular, the coefficient of $F$ in $v_q$ is $\epsilon_q(F)=\operatorname{sgn}(g)$.

Fix a tabloid $F\in\operatorname{supp}(v_t)$. We determine when $F$ also occurs in $v_{t'}$. For $1\le j<\ell$, put
$$
 A_j=\{t_{ij}:i\in I_j\},\qquad
 B_j=\{t_{i,j+1}:i\in I_j\}.
$$
Thus $A_j$ is the set of all entries moved from column $j$ to column $j+1$, and $B_j$ is the set of all entries moved in the opposite direction. Consider the union of the first $j$ columns,
$$
 U_j(t)=C_1(t)\cup\cdots\cup C_j(t).
$$
An exchange between two columns both numbered at most $j$ leaves this union unchanged. The same is true of an exchange between two columns both numbered greater than $j$. The only exchange that changes the union is the one between columns $j$ and $j+1$. Consequently,
$$
 U_j(t')=\bigl(U_j(t)\setminus A_j\bigr)\cup B_j.
$$
Intersecting with row $F_r$ and taking cardinalities gives
$$
 |F_r\cap U_j(t')|-|F_r\cap U_j(t)|
 =|F_r\cap B_j|-|F_r\cap A_j|.
$$

Since $F$ already occurs in $v_t$, it is a common tabloid precisely when it also occurs in $v_{t'}$. For $q=t$ or $t'$, put
$$
 c_{rj}(q)=|F_r\cap C_j(q)|,\qquad
 u_{rj}(q)=|F_r\cap U_j(q)|,\qquad u_{r0}(q)=0.
$$
By the row-column intersection criterion, $c_{rj}(t)=1$ if $r\le a_j$ and $c_{rj}(t)=0$ if $r>a_j$. The tableaux $t$ and $t'$ have the same shape, so the criterion prescribes exactly the same values for $c_{rj}(t')$. Therefore
$$
 F\in\operatorname{supp}(v_{t'})
 \quad\Longleftrightarrow\quad
 c_{rj}(t')=c_{rj}(t)\quad\text{for every $r,j$}.
$$
We can check these equalities using the unions of columns. Indeed, $U_j(q)$ is the disjoint union of $C_1(q),\ldots,C_j(q)$, so
$$
 u_{rj}(q)=\sum_{i=1}^j c_{ri}(q),
 \qquad
 c_{rj}(q)=u_{rj}(q)-u_{r,j-1}(q).
$$
The first identity shows that equality of the individual intersection sizes implies equality of their partial sums. The second gives the converse by subtraction. At $j=\ell$ the partial sums for $t$ and $t'$ both equal $|F_r|$. Thus it suffices to compare them for $1\le j<\ell$. For each such $j$, the set $U_j(t')$ is obtained from $U_j(t)$ by removing $A_j$ and inserting $B_j$. Hence
$$
 u_{rj}(t')-u_{rj}(t)=|F_r\cap B_j|-|F_r\cap A_j|.
$$
Combining the equivalences gives
\begin{equation*}
 F\in\operatorname{supp}(v_{t'})
 \quad\Longleftrightarrow\quad
 |F_r\cap A_j|=|F_r\cap B_j|
 \quad(1\le r\le s,\ 1\le j<\ell).
 \tag{*}
\end{equation*}

We now count the tabloids satisfying $(*)$. For an entry $x$, let $\rho_F(x)$ be its row in $F$. By the row-column intersection criterion, the restriction of $\rho_F$ to column $j$ is a bijection
$$
 \phi_j:C_j(t)\longrightarrow[a_j],\qquad
 \phi_j(x)=\rho_F(x).
$$
Conversely, a tuple of such bijections determines $F$ uniquely: its $r$th row is
$$
 F_r=\{\,\phi_j^{-1}(r):1\le j\le\ell,\ r\le a_j\,\}.
$$
These row sets partition the entries of $t$, and $F_r$ has one entry for each column of height at least $r$. Hence $|F_r|=\lambda_r$. This gives a bijection between $\operatorname{supp}(v_t)$ and the set of all tuples $(\phi_1,\ldots,\phi_\ell)$.

Since $A_j\subseteq C_j(t)$ and $\phi_j$ is injective, we have $|F_r\cap A_j|=1$ precisely when $r\in\phi_j(A_j)$, and otherwise $|F_r\cap A_j|=0$. The same statement holds for $B_j$ with $\phi_{j+1}$ in place of $\phi_j$. Thus $(*)$ is equivalent to
$$
 \phi_j(A_j)=\phi_{j+1}(B_j)\qquad(1\le j<\ell).
$$

For $1\le j\le\ell$, let $\mathrm T_j$ be the set of tuples $(\phi_j,\ldots,\phi_\ell)$ satisfying these equalities for $j\le i<\ell$, that is, satisfying $\phi_i(A_i)=\phi_{i+1}(B_i)$ for each such $i$. We have $|\mathrm T_\ell|=a_\ell!$, and $|\mathrm T_1|$ is the required number of common tabloids. To compute $|\mathrm T_j|$ from $|\mathrm T_{j+1}|$, fix $(\phi_{j+1},\ldots,\phi_\ell)\in\mathrm T_{j+1}$ and put
$$
 R_j=\phi_{j+1}(B_j)\subseteq[a_{j+1}]\subseteq[a_j].
$$
An extension of this tuple is a bijection $\phi_j:C_j(t)\to[a_j]$ satisfying $\phi_j(A_j)=R_j$. Restriction to $A_j$ and its complement gives a bijection between the set of extensions and
$$
 \operatorname{Bij}(A_j,R_j)
 \ \times\
 \operatorname{Bij}\bigl(C_j(t)\setminus A_j,\,[a_j]\setminus R_j\bigr),
$$
where $\operatorname{Bij}(-,-)$ denotes the set of bijections between two sets. Indeed, the two restrictions determine $\phi_j$, and any pair of bijections in the displayed product has a unique union $\phi_j$. Since $|A_j|=|R_j|=k_j$, every fixed tuple has exactly $k_j!(a_j-k_j)!$ extensions. Consequently
$$
 |\mathrm T_j|=k_j!(a_j-k_j)!\,|\mathrm T_{j+1}|
 \qquad(1\le j<\ell).
$$
Iterating this equality gives
$$
 \bigl|\operatorname{supp}(v_t)\cap\operatorname{supp}(v_{t'})\bigr|
 =|\mathrm T_1|
 =a_\ell!\prod_{j=1}^{\ell-1}k_j!(a_j-k_j)!
 =\frac{C_\lambda}
        {\displaystyle\prod_{j=1}^{\ell-1}\binom{a_j}{k_j}}.
$$

It remains to find the sign of each contribution. Fix a common tabloid $F$. The permutation $w$ paired each entry of $A_j$ with the entry of $B_j$ in the same row of $t$. We now pair the same two sets by using the rows of $F$. Given $x\in A_j$, put $r=\rho_F(x)$. Then $F_r\cap A_j=\{x\}$, and by $(*)$ there is a unique $y\in F_r\cap B_j$. Pair $x$ with this $y$. As $x$ runs through $A_j$, each entry of $B_j$ is paired exactly once. Let $h$ exchange the members of every such pair, for every $j$. The pairs are disjoint because each selected entry belongs to exactly one exchange.
Consequently $h$ consists of $K$ transpositions, just as $w$ does. Moreover $h$ preserves each row set $F_r$, since its two entries in every transposition lie in the same row of $F$.

To compare the coefficients, let $g\in C_t$ be the unique permutation with $\{gt\}=F$. We claim that the corresponding column permutation for $t'$ is
$$
 g'=hgw^{-1}.
$$
Indeed, both $w$ and $h$ exchange $A_j$ with $B_j$ for each $j$ and fix every unselected entry. Thus they carry each entire column set $C_j(t)$ onto the same set $C_j(t')$, even when they pair the individual entries differently. We can now follow a column set under the three factors:
$$
 C_j(t')\ \xrightarrow{\ w^{-1}\ }\ C_j(t)
          \ \xrightarrow{\ g\ }\ C_j(t)
          \ \xrightarrow{\ h\ }\ C_j(t').
$$
This proves $g'\in C_{t'}$. Also, $g't'=hgt$, whose tabloid is $hF=F$. Hence $g'$ gives the coefficient of $F$ in $v_{t'}$. Since  $\operatorname{sgn}(h)=\operatorname{sgn}(w^{-1})=(-1)^K$, we obtain
$$
 \epsilon_{t'}(F)=\operatorname{sgn}(g')
 =(-1)^K\operatorname{sgn}(g)(-1)^K
 =\epsilon_t(F).
$$
Every common tabloid therefore contributes $\epsilon_t(F)^2=1$ in \eqref{eq:signed}. The inner product equals the count above, and $d_\lambda$ divides this integer by its definition.
\end{proof}

\begin{ex}
We illustrate Theorem~\ref{path} for $\lambda=(3,3,2,2,1)$. Here $\lambda'=(5,4,2)$, so the column heights from left to right are $a_1=5$, $a_2=4$, $a_3=2$. Take $k_1=2$ and $k_2=1$. Starting from the right, choose $I_2=\{1\}\subseteq[2]$ and then $I_1=\{2,3\}\subseteq[4]\setminus I_2$. The resulting tableaux are
$$
 t=
 \begin{array}{|c|c|c|}\hline
 1&2&3\\\hline
 4&5&6\\\hline
 7&8&\multicolumn{1}{c}{}\\\cline{1-2}
 9&10&\multicolumn{1}{c}{}\\\cline{1-2}
 11&\multicolumn{2}{c}{}\\\cline{1-1}
 \end{array}
 \qquad\qquad
 t'=
 \begin{array}{|c|c|c|}\hline
 1&3&2\\\hline
 5&4&6\\\hline
 8&7&\multicolumn{1}{c}{}\\\cline{1-2}
 9&10&\multicolumn{1}{c}{}\\\cline{1-2}
 11&\multicolumn{2}{c}{}\\\cline{1-1}
 \end{array}.
$$
Reading off the exchanged entries gives
$$
\begin{array}{c|c|c|c}
 j&I_j&A_j&B_j\\\hline
 1&\{2,3\}&\{4,7\}&\{5,8\}\\
 2&\{1\}&\{2\}&\{3\}
\end{array}
\qquad
 w=(4\,5)(7\,8)(2\,3),\qquad K=3 .
$$

Fix $F\in\operatorname{supp}(v_t)$. For each row $F_r$, the change in its intersection size with the union of the first $j$ columns is
$$
\begin{aligned}
 u_{r1}(t')-u_{r1}(t)
 &=|F_r\cap\{5,8\}|-|F_r\cap\{4,7\}|,\\
 u_{r2}(t')-u_{r2}(t)
 &=|F_r\cap\{3\}|-|F_r\cap\{2\}|,\\
 u_{r3}(t')-u_{r3}(t)&=0.
\end{aligned}
$$
Indeed, the exchange of $\{4,7\}$ with $\{5,8\}$ takes place within the first two columns, so it makes no contribution to the second
difference. The third difference is zero because all eleven entries belong to $U_3(t)=U_3(t')$.

For $q=t,t'$, put $u_{r0}(q)=0$. Since $c_{rj}(q)=u_{rj}(q)-u_{r,j-1}(q)$, the three column intersection sizes agree for $t$ and $t'$ if and only if their three partial sums agree. The row--column intersection criterion already holds for $t$. It therefore holds for $t'$ precisely when the first two displayed differences vanish for every $r$.

Write $\phi_j(x)=\rho_F(x)$ for $x\in C_j(t)$. Each $\phi_j$ is a bijection onto $[a_j]$. In particular, $4$ and $7$ lie in different rows of $F$, as do $5$ and $8$. The first difference vanishes for every $r$ exactly when the two pairs occupy the same set of rows. The second vanishes for every $r$ exactly when $2$ and $3$ occupy the same row. Thus the two conditions on the column bijections are
$$
 \phi_1(\{4,7\})=\phi_2(\{5,8\}),\qquad
 \phi_2(2)=\phi_3(3).
$$

We count the tuples satisfying these two equalities from right to left. There are $|\mathrm T_3|=2!$ choices of the bijection $\phi_3:\{3,6\}\to[2]$. Fix one and put $R_2=\{\phi_3(3)\}$. Restriction to $\{2\}$ and its complement identifies the extensions $\phi_2$ of this choice with the elements of
$$
 \operatorname{Bij}(\{2\},R_2)\times
 \operatorname{Bij}(\{5,8,10\},[4]\setminus R_2).
$$
Thus each $\phi_3$ has $1!\,3!$ extensions and $|\mathrm T_2|=2!\,1!\,3!=12$.

Next fix $(\phi_2,\phi_3)\in\mathrm T_2$ and put $R_1=\{\phi_2(5),\phi_2(8)\}$. These two row numbers are distinct. The choices for $\phi_1$ are now in bijection with
$$
 \operatorname{Bij}(\{4,7\},R_1)\times
 \operatorname{Bij}(\{1,9,11\},[5]\setminus R_1).
$$
Each of the twelve pairs therefore has $2!\,3!$ extensions. Each resulting triple determines one common tabloid: its $r$th row consists of the entries $\phi_j^{-1}(r)$ for the columns with $a_j\ge r$. Conversely, the rows of the tabloid recover all three maps. Hence
$$
 \bigl|\operatorname{supp}(v_t)\cap\operatorname{supp}(v_{t'})\bigr|
 =|\mathrm T_1|=12\cdot 2!\,3!=144.
$$

To see the sign calculation explicitly, choose $g=(4\,7)\in C_t$. The tabloid $F=\{gt\}$ has row sets
$$
 \{1,2,3\},\quad\{5,6,7\},\quad\{4,8\},\quad
 \{9,10\},\quad\{11\}.
$$
Here $\phi_1(4)=\phi_2(8)=3$, $\phi_1(7)=\phi_2(5)=2$, and $\phi_2(2)=\phi_3(3)=1$. Thus $4$ is paired with $8$, $7$ with $5$, and $2$ with $3$. Hence $h=(4\,8)(7\,5)(2\,3)$. In this particular case $g'=hgw^{-1}=(4\,7)$: the entries $4,7$ are in column $1$ of $t$ and in column $2$ of $t'$. Interchanging them in either tableau produces the displayed row sets. Thus $F$ has coefficient $-1$ in both polytabloids and contributes $+1$. For every other common tabloid the proof gives the same equality of coefficients, since
$h$ and $w$ each have sign $(-1)^3$. We conclude that
$$
 \langle v_t,v_{t'}\rangle
 =144
 =\frac{5!\,4!\,2!}{\binom{5}{2}\binom{4}{1}}.
$$

We now apply this computation to a critical orbital space $V_\alpha^*$ for $\lambda=(3,3,2,2,1)$. Suppose that $V_\alpha^*$ admits an orthogonal $*$-basis. For any two tableaux $t,t'$ of shape $\lambda$, the tensors $\Phi_\alpha(v_t)$ and $\Phi_\alpha(v_{t'})$ belong to $L_\alpha$. Since $\Phi_\alpha$ preserves inner products, Theorem~\ref{parse} gives
$$
 \frac{D}{N}\langle v_t,v_{t'}\rangle
 =\frac{D}{N}\langle\Phi_\alpha(v_t),\Phi_\alpha(v_{t'})\rangle
 \in\mathbb Z.
$$
Here $R_\lambda=3!\,3!\,2!\,2!\,1!=144$. The hook lengths, read row by row, are $(7,5,2)$, $(6,4,1)$, $(4,2)$, $(3,1)$, and $(1)$.
Their product is $H_\lambda=40320$. Thus
$$
 \frac{D}{N}=\frac{R_\lambda}{H_\lambda}
 =\frac{144}{40320}=\frac{1}{280}.
$$
It follows that $280$ must divide every pairing $\langle v_t,v_{t'}\rangle$. The two tableaux in this example have pairing $144$, and $280\nmid144$. This contradiction proves that $V_\alpha^*$ has no orthogonal $*$-basis.

More generally, $q_\lambda$ is the denominator of $D/N$ in lowest terms. Hence Theorem~\ref{path} excludes an orthogonal $*$-basis
for the critical orbital space as soon as one choice of $k_1,\ldots,k_{\ell-1}$ satisfying its hypotheses gives
$$
 q_\lambda\nmid
 \frac{C_\lambda}{\displaystyle\prod_{j=1}^{\ell-1}
                         \binom{a_j}{k_j}}.
$$
Indeed, the integer on the right is the pairing of the two polytabloids constructed in that theorem.
\end{ex}

\paragraph{Two further formulas for inner products.}
We now give two further choices of $t'$ for which we can compute $\langle v_t,v_{t'}\rangle$ explicitly. The first allows us to interchange entries in two columns that need not be adjacent, and the second cyclically permutes the entries in the first row of $t$.  Each resulting inner product gives an explicit multiple of $d_\lambda$ that we can use to test the critical-orbit divisibility condition.

For the first construction, choose two columns of heights $b\le a$ and a set of $k$ rows common to both columns, where $0\le k\le b$.
In each chosen row, interchange the entries of the two columns. The columns need not be adjacent: every other column retains exactly the same entries in $t$ and $t'$. For example, take the tableau $t$ of shape $\lambda=(3,3,2,2,1)$
used above. Choose columns $1$ and $3$, of heights $a=5$ and $b=2$,
respectively. Their common rows are $1$ and $2$. Take $k=1$ and
choose row $2$. The two entries to be interchanged are shown in bold:
$$
 t=
 \begin{array}{|c|c|c|}\hline
 1&2&3\\\hline
 \mathbf{4}&5&\mathbf{6}\\\hline
 7&8&\multicolumn{1}{c}{}\\\cline{1-2}
 9&10&\multicolumn{1}{c}{}\\\cline{1-2}
 11&\multicolumn{2}{c}{}\\\cline{1-1}
 \end{array}
 \qquad\xrightarrow{\ (4\,6)\ }\qquad
 t'=
 \begin{array}{|c|c|c|}\hline
 1&2&3\\\hline
 \mathbf{6}&5&\mathbf{4}\\\hline
 7&8&\multicolumn{1}{c}{}\\\cline{1-2}
 9&10&\multicolumn{1}{c}{}\\\cline{1-2}
 11&\multicolumn{2}{c}{}\\\cline{1-1}
 \end{array}.
$$
In the notation of Theorem~\ref{path}, the column sets satisfy
$$
 C_1(t')=(C_1(t)\setminus\{4\})\cup\{6\},\qquad
 C_2(t')=C_2(t),\qquad
 C_3(t')=(C_3(t)\setminus\{6\})\cup\{4\}.
$$
Thus, if $F$ occurs in $v_t$, it also occurs in $v_{t'}$ precisely
when $\rho_F(4)=\rho_F(6)$. Indeed, replacing $4$ by $6$ in the
first column preserves its intersection size with every row of $F$
exactly when $4$ and $6$ belong to the same row of $F$. The same
condition then takes care of the reverse replacement in column $3$.

In the column of height $b$, choose its row assignment in $b!$ ways. This prescribes the set of rows in $F$ for the $k$ exchanged entries of the column of height $a$. That column therefore has $k!(a-k)!$ possible assignments. Each remaining column $j$ contributes $a_j!$ independently, and the two sign factors from the interchange again multiply to one. Thus the pairing equals $C_\lambda/\binom ak$, and $d_\lambda$ divides this integer. For $k=1$ it gives $d_\lambda\mid C_\lambda/a$. For example, $\lambda=(3,1,1,1)$ has column heights $4,1,1$. Interchanging
one entry of the column of height four with the entry of either singleton column gives a pairing $24/4=6$. On the critical orbit
$D/N=R_\lambda/H_\lambda=6/72$. The scaled pairing is therefore $(6/72)\cdot6=1/2$, which excludes an orthogonal $*$-basis.

Second, write $u_i=t_{1i}$ for the top entry of column $i$. Form $t'$ by replacing the top entry in column $i$ by $u_{i+1}$, with
$u_{\ell+1}=u_1$, leaving every other entry fixed. For a tabloid $F$ in $v_t$, put $r_i=\rho_F(u_i)$ and $r_{\ell+1}=r_1$. In column $i$
the unchanged entries occupy exactly $[a_i]\setminus\{r_i\}$. The incoming entry occupies row $r_{i+1}$ of $F$. Thus $F$ occurs
in $v_{t'}$ precisely when $r_{i+1}=r_i$ for every $i$. The common value lies in $[a_\ell]$, since $a_\ell$ is the height of the shortest column.
For each of its $a_\ell$ choices there are $(a_i-1)!$ ways to assign the remaining rows in column $i$, independently for each column. Moreover,
in each column the top entry has been replaced by an entry in the same row of $F$. Thus the entire list of row numbers, including its
order, is unchanged, and each common tabloid contributes $+1$. We get
$$
 \langle v_t,v_{t'}\rangle
 =a_\ell\prod_{i=1}^{\ell}(a_i-1)!
 =\frac{C_\lambda}{a_1\cdots a_{\ell-1}},
 \qquad
 d_\lambda\mid \frac{C_\lambda}{a_1\cdots a_{\ell-1}}.
$$

\paragraph{The effect of $F_k$ on inner products.}
We now compare the integral forms on $V_\alpha^*$ and $V_\gamma^*$ for two sequences $\alpha,\gamma$ and the same character $\chi^\lambda$. For any sequence $\eta$ of multiplicity partition $\nu$, its orbit has size $|O_\eta|=m!/\prod_j\nu_j!$.

\begin{prop}\label{moveone}
Suppose $\lambda_i=a$ and $\lambda_{i+1}=b>0$. Let $k\ge1$ satisfy $2k\le a-b$, and form $\mu$ by replacing $(a,b)$ with $(a-k,b+k)$. For $n\ge\ell(\lambda)$ take sequences $\alpha,\gamma\in\Gamma_n^m$ of multiplicity partitions $\lambda,\mu$, respectively. Then
$$
 K_{\lambda\mu}=1,\qquad
 d_{\lambda\mu}\mid \binom{a-b}{k}d_\lambda .
$$
If $V_\gamma^*$ has an orthogonal $*$-basis for $\chi^\lambda$, then
$$
 |O_\gamma|\mid \chi^\lambda(1)\binom{a-b}{k}d_\lambda.
$$

\end{prop}
\begin{proof}
Since $a-k\ge b+k$, the new parts form a partition of the same length. We first prove that $K_{\lambda\mu}=1$. Recall that $K_{\lambda\mu}$ is the number of semi-standard tableaux of shape $\lambda$ and content $\mu$. Thus we have to show that there is exactly one such tableau.

Let $s=\ell(\lambda)$ and let $t$ be a semi-standard tableau of shape $\lambda$ and content $\mu$. Recall that the entries of $t$ are weakly increasing along each row and strictly increasing down each column. In particular, every entry in row $j$ is at least $j$. Indeed, if $t_{jh}$ denotes the entry in row $j$ and column $h$, then
$$
 1\le t_{1h}<t_{2h}<\cdots<t_{jh},
$$
and hence $t_{jh}\ge j$. Consequently, all entries belonging to $\{1,\ldots,j\}$ must occur in the first $j$ rows of $t$.

Since $t$ has content $\mu$, the total number of its entries belonging to $\{1,\ldots,j\}$ is
$$
 \mu_1+\cdots+\mu_j.
$$
On the other hand, the total number of boxes in the first $j$ rows of $t$ is
$$
 \lambda_1+\cdots+\lambda_j.
$$
Recall that $\mu$ is obtained from $\lambda$ by replacing the two consecutive parts $a,b$ with $a-k,b+k$, respectively. Therefore
$$
 \sum_{r=1}^j\mu_r=
 \begin{cases}
 \displaystyle\sum_{r=1}^j\lambda_r,
       &\text{if }j<i,\\[6pt]
 \displaystyle\sum_{r=1}^j\lambda_r-k,
       &\text{if }j=i,\\[6pt]
 \displaystyle\sum_{r=1}^j\lambda_r,
       &\text{if }j\ge i+1.
 \end{cases}
$$
It follows that, for every $j\ne i$, the number of entries belonging to $\{1,\ldots,j\}$ is exactly the number of boxes in the first $j$ rows. Since all these entries must occur in the first $j$ rows, they fill these rows completely. In other words, for every $j\ne i$, we have
$$
 t_{rh}\le j
 \qquad(1\le r\le j,\ 1\le h\le\lambda_r).
$$

In particular, taking $r=j$ and recalling that every entry in row $j$ is at least $j$, we obtain
$$
 j\le t_{jh}\le j
 \qquad(1\le h\le\lambda_j).
$$
Thus, for every $j\ne i$, all the entries in row $j$ are equal to $j$. In particular, row $i+1$ consists of exactly $b$ entries equal to $i+1$.

It remains to determine the entries in row $i$. Since every entry in this row is at least $i$, and all the entries in the first $i+1$ rows are at most $i+1$, we have
$$
 i\le t_{ih}\le i+1
 \qquad(1\le h\le a).
$$
Hence the only possible entries in row $i$ are $i$ and $i+1$. By the definition of $\mu$, the total number of entries equal to $i$ is $a-k$, and the total number of entries equal to $i+1$ is $b+k$. Since row $i+1$ already contains $b$ entries equal to $i+1$, row $i$ must contain exactly $a-k$ entries equal to $i$ and $k$ entries equal to $i+1$. Furthermore, the entries in each row are weakly increasing. Therefore the two rows under consideration must have the following form:
$$
 \begin{array}{ll}
 \text{Row }i:
   &\underbrace{i,\ldots,i}_{a-k},
    \underbrace{i+1,\ldots,i+1}_{k},\\[6pt]
 \text{Row }i+1:
   &\underbrace{i+1,\ldots,i+1}_{b}.
 \end{array}
$$

We have thus shown that there is at most one semi-standard tableau of shape $\lambda$ and content $\mu$. It remains to verify that the filling described above is indeed semi-standard.

Clearly, the entries in every row are weakly increasing. To verify the column condition, recall that $2k\le a-b$. Hence
$$
 a-k\ge b+k\ge b.
$$
It follows that the last $k$ boxes of row $i$, namely the boxes in columns
$$
 a-k+1,\ldots,a,
$$
have no boxes below them, since row $i+1$ has length $b$. These are precisely the boxes in row $i$ containing $i+1$. In each of the first $b$ columns, the entries in rows $i$ and $i+1$ are $i$ and $i+1$, respectively. Moreover, every entry above row $i$ in the same column is strictly smaller
than $i$. All other column inequalities follow immediately from the fact that row $j$ consists entirely of $j$'s whenever $j\ne i$.

Thus the entries are strictly increasing down every column, and the prescribed filling is semi-standard. Since we have also proved its uniqueness, we conclude that
$$
 K_{\lambda\mu}=1.
$$

Define $F_k:M^\lambda_{\mathbb Z}\to M^\mu_{\mathbb Z}$ by sending each tabloid to the sum over all $k$-element subsets of its $i$th row, moving the chosen entries into row $i+1$. Relabelling entries commutes with this operation. Thus $F_k$ is equivariant, and since $F_k$ commutes with the action of $S_m$, its complexification commutes with the symmetrizer $S_{\chi^\lambda}$. Hence
$$
  F_k\bigl(S_{\chi^\lambda}(M^\lambda_{\mathbb C})\bigr)
  \subseteq S_{\chi^\lambda}(M^\mu_{\mathbb C}).
$$
In particular $F_k(v_t)\in L_{\lambda\mu}$ for every polytabloid $v_t$.

We next compute the squared norm of $F_k(v_t)$, where $t$ is an arbitrary tableau of shape $\lambda$. Recall that
$$
 v_t=\sum_{g\in C_t}\operatorname{sgn}(g)\{gt\}.
$$
By the linearity of $F_k$, we have
$$
 F_k(v_t)=\sum_{g\in C_t}\operatorname{sgn}(g)F_k(\{gt\}).
$$
By definition, $F_k(\{gt\})$ is the sum of all tabloids obtained from $\{gt\}$ by choosing $k$ entries from row $i$ and moving them to row $i+1$. Our aim is to determine which terms in the above sum cancel each other and then count the remaining terms.

Let $t_{rj}$ denote the entry of $t$ in row $r$ and column $j$. Thus the entry of $gt$ in the same box is $g(t_{rj})$. Since row $i$ has length $a$, its entries in $gt$ are
$$
 g(t_{i1}),g(t_{i2}),\ldots,g(t_{ia}).
$$
Consequently, choosing $k$ entries from this row is equivalent to choosing a $k$-element subset $J$ of $\{1,\ldots,a\}$. For each such $J$, put
$$
 A(g,J)=\{g(t_{ij}):j\in J\}.
$$
Denote by $B(g,J)$ the tabloid of shape $\mu$ obtained from $\{gt\}$ by moving the entries of $A(g,J)$ from row $i$ to row $i+1$. More precisely, if
$$
 \{gt\}=(E_1,\ldots,E_s),
$$
then the row sets of $B(g,J)$ are given by
$$
 B(g,J)_r=
 \begin{cases}
 E_i\setminus A(g,J),&\text{if }r=i,\\
 E_{i+1}\cup A(g,J),&\text{if }r=i+1,\\
 E_r,&\text{otherwise}.
 \end{cases}
$$
It follows that
$$
 F_k(\{gt\})=
 \sum_{\substack{J\subseteq\{1,\ldots,a\}\\ |J|=k}}B(g,J).
$$
Substituting this expression in the expansion of $F_k(v_t)$ and interchanging the order of summation, we obtain
$$
 F_k(v_t)=
 \sum_{\substack{J\subseteq\{1,\ldots,a\}\\ |J|=k}}
 \sum_{g\in C_t}\operatorname{sgn}(g)B(g,J).
$$

We first show that whenever $J\cap\{1,\ldots,b\}\ne\varnothing$, we have
$$
 \sum_{g\in C_t}\operatorname{sgn}(g)B(g,J)=0.
$$
To this end, fix such a set $J$ and choose $j\in J\cap\{1,\ldots,b\}$. Since row $i+1$ has length $b$, both boxes $(i,j)$ and $(i+1,j)$ belong to the Young diagram of $\lambda$. Let
$$
 h=(t_{ij}\;\;t_{i+1,j}).
$$
Since the two entries belong to the same column of $t$, we have $h\in C_t$. Moreover, $h^2=1$ and $\operatorname{sgn}(h)=-1$.

For every $g\in C_t$, consider the two tableaux $gt$ and $ght$. These tableaux differ only in the entries of the two boxes $(i,j)$ and $(i+1,j)$. Indeed, putting
$$
 x=g(t_{ij}),\qquad y=g(t_{i+1,j}),
$$
we have
$$
 \begin{array}{c|cc}
 &gt&ght\\ \hline
 (i,j)&x&y\\
 (i+1,j)&y&x
 \end{array}
$$
and all other entries are the same in the two tableaux.

Since $j\in J$, in forming $B(g,J)$ we move $x$ from row $i$ to row $i+1$, where $y$ already occurs. Similarly, in forming $B(gh,J)$ we move $y$ from row $i$ to row $i+1$, where $x$ already occurs. Thus, in both resulting tabloids, neither $x$ nor $y$ belongs to row $i$, and both belong to
row $i+1$. All other entries are treated in exactly the same way. Consequently,
$$
 B(g,J)=B(gh,J).
$$
On the other hand,
$$
 \operatorname{sgn}(gh)
 =\operatorname{sgn}(g)\operatorname{sgn}(h)
 =-\operatorname{sgn}(g).
$$
Therefore
$$
 \operatorname{sgn}(g)B(g,J)
 +\operatorname{sgn}(gh)B(gh,J)=0.
$$
The map $g\mapsto gh$ is a fixed-point-free involution of $C_t$. Hence it partitions $C_t$ into disjoint pairs $\{g,gh\}$, and the two terms corresponding to each pair cancel. This proves our claim.

It follows that the only sets $J$ which need to be considered are the $k$-element subsets of $\{b+1,\ldots,a\}$. Thus
$$
 F_k(v_t)=
 \sum_{\substack{J\subseteq\{b+1,\ldots,a\}\\ |J|=k}}
 \sum_{g\in C_t}\operatorname{sgn}(g)B(g,J).
$$
Observe that the columns numbered $b+1,\ldots,a$ are precisely the columns of $t$ whose last box belongs to row $i$. Indeed, row $i$ has length $a$, whereas row $i+1$ has length $b$.

We now show that all the tabloids occurring in the last sum are distinct. More precisely, we prove that
$$
 B(g,J)=B(g',J')
 \quad\Longrightarrow\quad
 g=g'\quad\text{and}\quad J=J'.
$$

For each column $j$ of $t$, let $\mathcal C_j$ denote the set of entries in that column. Since $g\in C_t$, the set of entries in column $j$ of $gt$ is also $\mathcal C_j$. In particular, for every $1\le j\le a$, we have
$$
 E_i\cap\mathcal C_j=\{g(t_{ij})\}.
$$
Recall that $B(g,J)$ is obtained by removing from $E_i$ precisely the entries $g(t_{ij})$ with $j\in J$. Hence
$$
 |B(g,J)_i\cap\mathcal C_j|=
 \begin{cases}
 0,&\text{if }j\in J,\\
 1,&\text{if }j\notin J
 \end{cases}
 \qquad(1\le j\le a).
$$
Consequently, the set $J$ can be recovered from the tabloid $B(g,J)$ by the formula
$$
 J=\{j\in\{1,\ldots,a\}:
          B(g,J)_i\cap\mathcal C_j=\varnothing\}.
$$
In particular, if $B(g,J)=B(g',J')$, then $J=J'$.

We next show that the original tabloid $\{gt\}$ can also be recovered from $B(g,J)$. For every $j\in J$, we have $j>b$. Therefore column $j$ of $gt$ has no box in row $i+1$, and hence
$$
 E_{i+1}\cap\mathcal C_j=\varnothing.
$$
After moving the selected entry of column $j$ from row $i$ to row $i+1$, we obtain
$$
 B(g,J)_{i+1}\cap\mathcal C_j=\{g(t_{ij})\}.
$$
It follows that the set of moved entries is uniquely determined by $B(g,J)$ and $J$. In fact,
$$
 A(g,J)=
 \bigcup_{j\in J}
 \bigl(B(g,J)_{i+1}\cap\mathcal C_j\bigr).
$$
Moving these entries back from row $i+1$ to row $i$, we recover all the row sets of $\{gt\}$. Thus
$$
 B(g,J)=B(g',J')
 \quad\Longrightarrow\quad
 \{gt\}=\{g't\}.
$$

Finally, since both $g$ and $g'$ belong to $C_t$, the column sets of $gt$ and $g't$ are identical. We have just proved that their row sets are also identical. For every box $(r,j)$ of the Young diagram of $\lambda$, its entry in $gt$ is uniquely determined by the intersection of row
$r$ with column $j$. Therefore
$$
 \{g(t_{rj})\}
 =E_r\cap\mathcal C_j
 =\{g'(t_{rj})\}.
$$
Hence $g(t_{rj})=g'(t_{rj})$ for every box $(r,j)$. Since the entries of $t$ are precisely $1,\ldots,m$, we conclude that $g=g'$. This completes the proof that all the remaining tabloids are distinct.

There are exactly $\binom{a-b}{k}$ possible choices for $J$, and for each such choice there are $|C_t|$ possible column permutations $g$. Thus $F_k(v_t)$ is a linear combination of exactly
$$
 \binom{a-b}{k}|C_t|
$$
distinct tabloids, each having coefficient $1$ or $-1$. Since the tabloids form an orthonormal basis of $M^\mu_{\mathbb C}$, we obtain
$$
\begin{aligned}
 \|F_k(v_t)\|^2
 &=\sum_{\substack{J\subseteq\{b+1,\ldots,a\}\\ |J|=k}}
   \sum_{g\in C_t}|\operatorname{sgn}(g)|^2\\
 &=\binom{a-b}{k}|C_t|\\
 &=\binom{a-b}{k}C_\lambda.
\end{aligned}
$$
Take adjoints with respect to the tabloid forms. Since the group acts unitarily, $F_k^*F_k$ commutes with $S_m$. Since $K_{\lambda\lambda}=1$, the Specht module $S^\lambda_{\mathbb C}$ is the unique submodule of $M^\lambda_{\mathbb C}$ affording $\chi^\lambda$. Hence $F_k^*F_k$, which commutes with the action of $S_m$, preserves $S^\lambda_{\mathbb C}$ and acts on it by a scalar by Schur's lemma.  Evaluating on $v_t$, whose squared norm is $C_\lambda$, shows that the scalar is $\binom{a-b}{k}$. Consequently for all tableaux $t,t'$,
$$
 \langle F_k(v_t),F_k(v_{t'})\rangle
       =\binom{a-b}{k}\langle v_t,v_{t'}\rangle .
$$
The left side is an integral lattice pairing in $L_{\lambda\mu}$, so $d_{\lambda\mu}$ divides every expression on the right. Their gcd is $\binom{a-b}{k}d_\lambda$. Finally apply Theorem \ref{allmu} with $K_{\lambda\mu}=1$. Since $\ell(\mu)=\ell(\lambda)$, the orbit exists in every stated dimension.
\end{proof}

We now explain how Proposition~\ref{moveone} can be used to obtain a necessary condition for the existence of an orthogonal $*$-basis by computing the norm of a single vector.

Recall that $\alpha$ and $\gamma$ are sequences whose multiplicity partitions are $\lambda$ and $\mu$, respectively, where $\mu$ is obtained from $\lambda$ by replacing the two consecutive parts $a,b$ with $a-k,b+k$. Thus $V_\alpha^*$ is the critical orbital subspace, whereas $V_\gamma^*$ is the
orbital subspace corresponding to the new multiplicity partition $\mu$. Since
$$
 K_{\lambda\lambda}=K_{\lambda\mu}=1,
$$
these two orbital subspaces have the same dimension. More precisely,
$$
 \dim V_\alpha^*=\dim V_\gamma^*=\chi^\lambda(1).
$$
Their corresponding orbits, however, have different sizes.

Let $t$ be an arbitrary tableau of shape $\lambda$. Recall that $v_t\in S^\lambda_{\mathbb Z}$ and
$$
 \langle v_t,v_t\rangle=|C_t|=C_\lambda.
$$
Applying Theorem~\ref{parse} to $\mathbf p=\mathbf q=\Phi_\alpha(v_t)$, we see that the existence of an orthogonal $*$-basis for $V_\alpha^*$ requires
$$
 \frac{\chi^\lambda(1)}{|O_\alpha|}
 \langle v_t,v_t\rangle
 =\frac{\chi^\lambda(1)C_\lambda}{|O_\alpha|}
 \in\mathbb Z.
$$
For convenience, put
$$
 x=\frac{\chi^\lambda(1)C_\lambda}{|O_\alpha|}.
$$
If $x\notin\mathbb Z$, then the critical orbital subspace has no orthogonal $*$-basis and consequently neither does the whole symmetry class. Suppose, however, that $x$ is an integer. In this case the above computation alone does not allow us to draw any conclusion. We shall see that the corresponding computation for $V_\gamma^*$ may still give the desired non-existence result.

Indeed, we have already proved that
$$
 F_k(v_t)\in L_{\lambda\mu}
$$
and that
$$
 \langle F_k(v_t),F_k(v_{t'})\rangle
 =\binom{a-b}{k}\langle v_t,v_{t'}\rangle
$$
for every pair of tableaux $t,t'$ of shape $\lambda$. Taking $t'=t$ in this equality, we obtain
$$
 \|F_k(v_t)\|^2
 =\binom{a-b}{k}\|v_t\|^2
 =\binom{a-b}{k}C_\lambda.
$$
Since $\Phi_\gamma$ is an isometry and $\Phi_\gamma(F_k(v_t))\in L_\gamma$, we may apply Theorem~\ref{parse} to
$$
 \mathbf p=\mathbf q=\Phi_\gamma(F_k(v_t)).
$$
Consequently, if $V_\gamma^*$ admits an orthogonal $*$-basis, then
$$
 \frac{\chi^\lambda(1)}{|O_\gamma|}
 \|F_k(v_t)\|^2\in\mathbb Z.
$$
We now express this number in terms of $x$. We have
$$
\begin{aligned}
 \frac{\chi^\lambda(1)}{|O_\gamma|}
 \|F_k(v_t)\|^2
 &=\frac{\chi^\lambda(1)}{|O_\gamma|}
   \binom{a-b}{k}C_\lambda\\
 &=\frac{\chi^\lambda(1)C_\lambda}{|O_\alpha|}
   \binom{a-b}{k}\frac{|O_\alpha|}{|O_\gamma|}\\
 &=x\binom{a-b}{k}\frac{|O_\alpha|}{|O_\gamma|}.
\end{aligned}
$$

On the other hand, by the orbit-stabilizer theorem,
$$
 |O_\alpha|=\frac{m!}{\lambda_1!\cdots\lambda_s!},
 \qquad
 |O_\gamma|=\frac{m!}{\mu_1!\cdots\mu_s!}.
$$
Since $\lambda_j=\mu_j$ for every $j\ne i,i+1$, all the common factors cancel in the quotient, giving
$$
\begin{aligned}
 \frac{|O_\alpha|}{|O_\gamma|}
 &=\frac{\mu_1!\cdots\mu_s!}
         {\lambda_1!\cdots\lambda_s!}\\
 &=\frac{(a-k)!(b+k)!}{a!b!}\\
 &=\frac{(b+k)!}{k!b!}
   \frac{k!(a-k)!}{a!}\\
 &=\frac{\binom{b+k}{k}}{\binom{a}{k}}.
\end{aligned}
$$
We conclude that the existence of an orthogonal $*$-basis for $V_\gamma^*$ requires
$$
 \boxed{
 x\binom{a-b}{k}
 \frac{\binom{b+k}{k}}{\binom{a}{k}}
 \in\mathbb Z.
 }
$$
In particular, when $k=1$, this necessary condition takes the simpler form
$$
 x\frac{(a-b)(b+1)}{a}\in\mathbb Z.
$$

The importance of this observation is that even when $x$ is an integer, the number
$$
 x\binom{a-b}{k}
 \frac{\binom{b+k}{k}}{\binom{a}{k}}
$$
may fail to be an integer for some admissible choice of $k$. In that case $V_\gamma^*$ has no orthogonal $*$-basis, and since $V_\gamma^*$ is an orbital subspace of $V_{\chi^\lambda}(S_m)$, the whole symmetry class has no orthogonal $*$-basis either.

Finally, the preceding argument uses only the inner products of the form $\langle v_t,v_t\rangle$. If we consider all pairs of tableaux $t,t'$ of shape $\lambda$, then Theorem~\ref{parse} requires
$$
 \frac{\chi^\lambda(1)}{|O_\gamma|}
 \binom{a-b}{k}\langle v_t,v_{t'}\rangle
 \in\mathbb Z
$$
for every such pair. Recalling that
$$
 d_\lambda=\gcd_{t,t'}\langle v_t,v_{t'}\rangle,
$$
we obtain the stronger necessary condition
$$
 \frac{\chi^\lambda(1)}{|O_\gamma|}
 \binom{a-b}{k}d_\lambda\in\mathbb Z,
$$
which is precisely the divisibility condition obtained in Proposition~\ref{moveone}. Since
$$
 d_\lambda\mid\langle v_t,v_t\rangle=C_\lambda,
$$
this condition implies the one obtained by considering a single norm. Thus, using all inner products instead of a single norm allows us to replace $C_\lambda$ by its possibly smaller divisor $d_\lambda$.

\begin{ex}
For $\lambda=(10,5,1)$ take $\alpha$ of multiplicity partition $\lambda$. The hook-length formula gives $\chi^\lambda(1)=20020$, while $|O_\alpha|=48048$ and $C_\lambda=3!(2!)^4=96$. Thus the critical scaled norm is $x=40$. The two possible one-box moves have scaled norms $40(10-5)6/10=120$ and $40(5-1)2/5=64$. Moving two boxes from the first row to the second gives $\mu=(8,7,1)$ and scaled norm
$$
 40\binom52\frac{\binom72}{\binom{10}2}=\frac{560}{3}.
$$
Hence this orbit has no orthogonal $*$-basis. Here the two-box norm detects what both one-box norms miss. The critical orbit also gives an obstruction using all pairings, since the parts are distinct and Lemma \ref{rev} gives $d_\lambda=1$.
\end{ex}

\paragraph{Restriction to a symmetric subgroup.}
Suppose that the diagram of $\lambda$ contains a smaller diagram $\rho$ for which non-existence is known. Can we use this information to rule
out an orthogonal $*$-basis for the critical orbital subspace of shape $\lambda$? We first explain the difficulty with using the branching rule alone.

The ordinary branching rule in characteristic zero, iterated from $S_m$ to $S_{|\rho|}$, gives copies of $S^\rho$ whenever
$\rho\subseteq\lambda$ (see \cite{branch}). Their multiplicity is the number of corner-removal paths from $\lambda$ to $\rho$.
An orthogonal basis of the large space need not project to an orthogonal family in a summand.  A further issue is whether the projected vectors are the prescribed symmetrized tensors of the smaller orbit. To use restriction, we shall keep track of the coefficients of the polytabloids in the tabloid basis. We do this first for a division into complete columns and then for a division into two sets of consecutive rows.

For every non-empty partition $\eta$ let
$$
 N_\eta=\frac{|\eta|!}{R_\eta},\qquad
 D_\eta=\dim S^\eta_{\mathbb C}=\frac{|\eta|!}{H_\eta},\qquad
 z_\eta=\frac{D_\eta}{N_\eta}d_\eta
       =\frac{R_\eta d_\eta}{H_\eta}.
$$
Thus $N_\eta$ is the number of $\eta$-tabloids, and $q_\eta$ is the denominator of $D_\eta/N_\eta$ in lowest terms. In particular,
$$
 z_\eta\in\mathbb Z\quad\Longleftrightarrow\quad q_\eta\mid d_\eta.
$$
By Theorem~\ref{mainarith}, a non-integral value of $z_\eta$ rules out an orthogonal $*$-basis on the critical orbit.

\paragraph{Dividing the diagram into complete columns.}
Divide the columns of $\lambda$ into two non-empty sets and put the columns in each set in decreasing order of height. Let the
resulting shapes be $\rho$ and $\sigma$. Equivalently, $\lambda_i=\rho_i+\sigma_i$ for each $i$, with missing parts
taken as zero. In particular we may take $\rho=(c^r)$ whenever $\lambda$ has at least $c$ columns of height exactly $r$. This
means $c\le\lambda_r-\lambda_{r+1}$, where $\lambda_{s+1}=0$. We require at least one column to remain for $\sigma$.
For example, consider the partition
$$
 \lambda=(6,5,5,2),\qquad \lambda'=(4,4,3,3,3,1).
$$
Take $r=3$ and $c=2$. Since $\lambda_3-\lambda_4=3$, there are exactly three columns of height $3$, namely columns $3,4$ and $5$. We select columns $3$ and $4$, whose boxes are shown in black in the following diagram.

\begingroup
\setlength{\arraycolsep}{0pt}
\renewcommand{\arraystretch}{0}
\newcommand{\YB}{\rule{0pt}{15pt}\kern0.5pt
                 \rule[0.5pt]{14pt}{14pt}\kern0.5pt}
\newcommand{\YW}{\phantom{\YB}}
$$
 \begin{array}{|c|c|c|c|c|c|}\hline
 \YW&\YW&\YB&\YB&\YW&\YW\\\hline
 \YW&\YW&\YB&\YB&\YW&
 \multicolumn{1}{c}{}\\\cline{1-5}
 \YW&\YW&\YB&\YB&\YW&
 \multicolumn{1}{c}{}\\\cline{1-5}
 \YW&\YW&\multicolumn{4}{c}{}\\\cline{1-2}
 \end{array}
$$
Separating the black columns from the remaining columns and preserving their relative order, we obtain the following two Young diagrams:
$$
 \rho=
 \begin{array}{|c|c|}\hline
 \YB&\YB\\\hline
 \YB&\YB\\\hline
 \YB&\YB\\\hline
 \end{array}
 \qquad\qquad
 \sigma=
 \begin{array}{|c|c|c|c|}\hline
 \YW&\YW&\YW&\YW\\\hline
 \YW&\YW&\YW&\multicolumn{1}{c}{}\\\cline{1-3}
 \YW&\YW&\YW&\multicolumn{1}{c}{}\\\cline{1-3}
 \YW&\YW&\multicolumn{2}{c}{}\\\cline{1-2}
 \end{array}.
$$
\endgroup

Thus $\rho=(2,2,2)$ and $\sigma=(4,3,3,2)$. Observe that, upon putting $\rho_4=0$, we have
$$
 \lambda_i=\rho_i+\sigma_i
 \qquad(1\le i\le4).
$$
These observations will be used in the proof of the next proposition.

Before proving the counting formula, we record an observation about the coefficients of an orthonormal basis of a Specht module. We shall use it twice, first for the partition $\sigma$ and then for the partition $\rho$.

\begin{lem}\label{lem:constant-coefficients}
Let $\eta$ be a partition and let $w_1,\ldots,w_{D_\eta}$ be an orthonormal basis of $S^\eta_{\mathbb C}$. Write
$$
 w_j=\sum_G w_{j,G}G
 \qquad(1\le j\le D_\eta),
$$
where $G$ runs over all $\eta$-tabloids. Then, for every $\eta$-tabloid $G$,
\begin{equation}\label{eq:constant-coefficients}
 \sum_{j=1}^{D_\eta}|w_{j,G}|^2=\frac{D_\eta}{N_\eta}.
\end{equation}
\end{lem}

\begin{proof}
Let $\pi_\eta$ be the orthogonal projection of $M^\eta_{\mathbb C}$ onto $S^\eta_{\mathbb C}$. Since the tabloids form an orthonormal basis of $M^\eta_{\mathbb C}$, we have $|\langle G,w_j\rangle|=|w_{j,G}|$. Hence
$$
 \pi_\eta(G)=\sum_{j=1}^{D_\eta}\langle G,w_j\rangle w_j,
 \qquad
 \|\pi_\eta(G)\|^2=\sum_{j=1}^{D_\eta}|w_{j,G}|^2.
$$
It suffices, therefore, to compute the squared norm of the projection of a single tabloid.

Let $G$ and $G'$ be two $\eta$-tabloids. By mapping each row of $G$ bijectively onto the corresponding row of $G'$, we obtain a permutation $g$ of the entries such that $gG=G'$. Since $g$ permutes the tabloid basis, it is unitary. Also, $g$ preserves $S^\eta_{\mathbb C}$, since it sends every polytabloid $v_t$ to $v_{gt}$. It therefore preserves the orthogonal complement of $S^\eta_{\mathbb C}$ as well. Applying $g$ to the orthogonal
decomposition
$$
 G=\pi_\eta(G)+\bigl(G-\pi_\eta(G)\bigr)
$$
shows that $\pi_\eta(G')=g\pi_\eta(G)$. In particular, $\|\pi_\eta(G')\|^2=\|\pi_\eta(G)\|^2$.

Denote this common value by $c_\eta$. There are $N_\eta$ tabloids of shape $\eta$. Summing first over the tabloids and then interchanging the two finite sums, we obtain
$$
\begin{aligned}
 N_\eta c_\eta
 &=\sum_G\sum_{j=1}^{D_\eta}|w_{j,G}|^2
 =\sum_{j=1}^{D_\eta}\sum_G|w_{j,G}|^2\\
 &=\sum_{j=1}^{D_\eta}\|w_j\|^2=D_\eta.
\end{aligned}
$$
Thus $c_\eta=D_\eta/N_\eta$.
\end{proof}

We now explain the connection between the above decomposition of the Young diagram of $\lambda$ and the existence of an orthogonal $*$-basis for the critical orbital subspace.\\

Let $\alpha\in\Gamma_n^m$ be a fixed critical sequence of multiplicity partition $\lambda=(\lambda_1,\ldots,\lambda_s)$, and let $b_1,\ldots,b_s$ be the distinct entries of $\alpha$, where $b_i$ occurs exactly $\lambda_i$ times. Recall from Section~\ref{sec:orb} that there is a one-to-one correspondence between the set of all $\lambda$-tabloids and the orbit $O_\alpha$.

More precisely, let $F=\{t\}$ be a $\lambda$-tabloid with row sets $F_1,\ldots,F_s$. The corresponding sequence $\beta(t)\in O_\alpha$ is defined by
$$
 \beta(t)_j=b_i
 \quad\Longleftrightarrow\quad
 j\in F_i.
$$
Conversely, given a sequence $\beta\in O_\alpha$, we recover the corresponding tabloid $F$ by putting
$$
 F_i=\{j\in\{1,\ldots,m\}:\beta_j=b_i\},
 \qquad 1\le i\le s.
$$
Since this correspondence depends only on the row sets of $t$, we may write $\beta(F)$ instead of $\beta(t)$.

Suppose now that the critical orbital subspace $V_\alpha^*$ admits an orthogonal $*$-basis. For each vector in this basis choose exactly one index $\beta\in O_\alpha$ for which the vector is $e_\beta^*$. Let $B_0$ be the set of chosen indices. Then
$$
 (e_\beta^*)_{\beta\in B_0}
$$
is an orthogonal basis of $V_\alpha^*$. Using the above correspondence, put
$$
 B=\{F:\beta(F)\in B_0\}.
$$
The same basis, indexed by $\lambda$-tabloids, is therefore
$$
 (e_{\beta(F)}^*)_{F\in B}.
$$
Since $F\mapsto\beta(F)$ is a bijection from $B$ onto $B_0$ and we chose one index for each basis vector, we have
$$
 |B|=|B_0|=\dim V_\alpha^*=D_\lambda.
$$

Recall that we have divided the columns of the Young diagram of $\lambda$ into two groups whose corresponding partitions are $\rho$ and $\sigma$. Thus
$$
 \lambda_i=\rho_i+\sigma_i
 \qquad(1\le i\le s),
$$
where missing parts are taken to be zero.

Let $X$ be an arbitrary subset of $\{1,\ldots,m\}$ with $|X|=|\rho|$, and put
$$
 Y=\{1,\ldots,m\}\setminus X.
$$
Clearly, $|Y|=|\sigma|$. We are interested in those tabloids $F\in B$ for which
$$
 |F_i\cap X|=\rho_i
 \qquad(1\le i\le s).
$$
Since $|F_i|=\lambda_i=\rho_i+\sigma_i$, these equalities also imply that
$$
 |F_i\cap Y|=\sigma_i
 \qquad(1\le i\le s).
$$
Consequently, for every such tabloid $F$, the row sets
$$
 E_i=F_i\cap X,\qquad G_i=F_i\cap Y
$$
determine a $\rho$-tabloid $E$ on the set $X$ and a $\sigma$-tabloid $G$ on the set $Y$, respectively. Conversely, given any such pair of tabloids $E$ and $G$, we can reconstruct a $\lambda$-tabloid $F$ by putting
$$
 F_i=E_i\cup G_i
 \qquad(1\le i\le s).
$$

For example, in the preceding decomposition
$$
 \lambda=(6,5,5,2),\qquad
 \rho=(2,2,2),\qquad
 \sigma=(4,3,3,2),
$$
we may choose any six-element subset $X$ of $\{1,\ldots,18\}$. We are interested in those tabloids $F\in B$ for which
$$
 |F_1\cap X|=|F_2\cap X|=|F_3\cap X|=2,
 \qquad |F_4\cap X|=0.
$$
In other words, exactly two elements of $X$ must occur in each of the first three rows of $F$, and none of them may occur in the fourth row.

There are $N_\rho$ possible choices for $E$ and $N_\sigma$ possible choices for $G$. Hence, among all $N_\lambda$ tabloids of shape $\lambda$, exactly $N_\rho N_\sigma$ satisfy the above intersection conditions.

The question is how many of these tabloids must belong to the set $B$ indexing our orthogonal $*$-basis. In the next proposition we show that this number is completely determined by the three partitions $\lambda,\rho,\sigma$ and is independent of the choice of $X$. More precisely, we prove
that the proportion of these tabloids belonging to $B$ is exactly $ D_\lambda/N_\lambda$.

\begin{prop}\label{columns}
Suppose that the critical orbital subspace $V_\alpha^*$ admits an orthogonal $*$-basis indexed by a set $B$ of $\lambda$-tabloids.
For any $X\subseteq\{1,\ldots,m\}$ with $|X|=|\rho|$, put
$$
 B_X=\{F\in B: |F_i\cap X|=\rho_i
                  \text{ for every }1\le i\le s\},
$$
where $F_i$ denotes the $i$th row of $F$. Then
$$
 |B_X|=\frac{D_\lambda}{N_\lambda}N_\rho N_\sigma.
$$
In particular,
$$
 q_\lambda\mid N_\rho N_\sigma,\qquad
 q_\lambda\mid d_\rho N_\sigma,\qquad
 q_\lambda\mid N_\rho d_\sigma.
$$
\end{prop}

\begin{proof}
Fix $X$ and put $Y=\{1,\ldots,m\}\setminus X$. Thus $|Y|=|\sigma|$. We use $X$ as the set of entries of the $\rho$-tableaux and $Y$ as the set of entries of the $\sigma$-tableaux. We first explain why the choice of the sets of entries does not
affect the inner products of polytabloids or the greatest common
divisor of these inner products.

Let $\eta$ be a partition of some number $k$ and let $A$ be any set with
$|A|=k$. Denote by $M^\eta_{\mathbb C}(A)$ the permutation module
whose orthonormal basis consists of all $\eta$-tabloids with
entries in $A$. Choose a bijection
$$
 f:\{1,\ldots,k\}\longrightarrow A.
$$
For every $\eta$-tableau $t$ with entries in $\{1,\ldots,k\}$,
denote by $f(t)$ the tableau obtained from $t$ by replacing each
entry $x$ by $f(x)$. Thus, if $t_{ij}$ is the entry in the box
$(i,j)$ of $t$, then
$$
 (f(t))_{ij}=f(t_{ij}).
$$
Clearly, two tableaux $t$ and $t'$ are row-equivalent if and only
if $f(t)$ and $f(t')$ are row-equivalent. Consequently, the
correspondence
$$
 \{t\}\longmapsto\{f(t)\}
$$
is a well-defined bijection between the two sets of
$\eta$-tabloids. Extending this correspondence by linearity,
we obtain a linear isomorphism
$$
 \Psi_f:M^\eta_{\mathbb C}\longrightarrow M^\eta_{\mathbb C}(A),
 \qquad
 \Psi_f(\{t\})=\{f(t)\}.
$$
Since $\Psi_f$ maps an orthonormal basis bijectively onto an
orthonormal basis, it is an isometry. In particular,
$$
 \langle\Psi_f(u),\Psi_f(v)\rangle=\langle u,v\rangle
 \qquad(u,v\in M^\eta_{\mathbb C}).
$$

We next show that $\Psi_f$ carries each polytabloid $v_t$ to the
polytabloid $v_{f(t)}$. Let $S_A$ denote the symmetric group on
$A$. For every $g\in S_k$, the permutation $fgf^{-1}\in S_A$
satisfies
$$
 (fgf^{-1})(f(x))=f(g(x))
 \qquad(1\le x\le k).
$$
It follows that
$$
 f(gt)=(fgf^{-1})f(t).
$$
Moreover, $g$ permutes the entries within each column of $t$
if and only if $fgf^{-1}$ permutes the entries within each
corresponding column of $f(t)$. Hence $ C_{f(t)}=fC_tf^{-1}$, therefore,
$$
\begin{aligned}
 \Psi_f(v_t)
 &=\Psi_f\left(\sum_{g\in C_t}
        \operatorname{sgn}(g)\{gt\}\right)\\
 &=\sum_{g\in C_t}\operatorname{sgn}(g)\{f(gt)\}\\
 &=\sum_{g\in C_t}\operatorname{sgn}(fgf^{-1})
        \{(fgf^{-1})f(t)\}\\
 &=\sum_{h\in C_{f(t)}}\operatorname{sgn}(h)\{hf(t)\}\\
 &=v_{f(t)}.
\end{aligned}
$$
Consequently, for any two $\eta$-tableaux $t$ and $t'$, we obtain
$$
 \langle v_{f(t)},v_{f(t')}\rangle
 =\langle\Psi_f(v_t),\Psi_f(v_{t'})\rangle
 =\langle v_t,v_{t'}\rangle.
$$
As $f$ is a bijection, every $\eta$-tableau with entries in $A$
is of the form $f(t)$ for a unique $\eta$-tableau $t$ with
entries in $\{1,\ldots,k\}$. Thus the two sets of inner products
of polytabloids are identical. In particular,
$$
 \gcd_{t,t'}\langle v_{f(t)},v_{f(t')}\rangle
 =\gcd_{t,t'}\langle v_t,v_{t'}\rangle
 =d_\eta.
$$

Applying this observation first with $\eta=\rho$ and $A=X$,
and then with $\eta=\sigma$ and $A=Y$, we may use $X$ and $Y$
as the sets of entries of the $\rho$-tableaux and the
$\sigma$-tableaux, respectively, without changing any of the
inner products or the integers $d_\rho$ and $d_\sigma$.
For simplicity, we retain the notations $M^\rho_{\mathbb C}$
and $M^\sigma_{\mathbb C}$ for the corresponding permutation
modules.

We first construct a linear map
$$
 J:M^\rho_{\mathbb C}\otimes M^\sigma_{\mathbb C}
   \longrightarrow M^\lambda_{\mathbb C}.
$$
For a $\rho$-tabloid $E$ on $X$ and a $\sigma$-tabloid $G$ on $Y$, define $J(E\otimes G)=F$ by
$$
 F_i=E_i\cup G_i\qquad(1\le i\le s),
$$
taking absent rows to be empty. Since $X$ and $Y$ are disjoint, the sets $F_i$ are pairwise disjoint, their union is $\{1,\ldots,m\}$, and $|F_i|=\rho_i+\sigma_i=\lambda_i$. Thus $F$ is a $\lambda$-tabloid. We extend $J$ by linearity.

We can recover $E$ and $G$ from $F$ by intersecting each row with $X$ and $Y$, respectively. Hence distinct basis tensors $E\otimes G$ have distinct images. Since these tensors form an orthonormal basis and their images are orthonormal tabloids, $J$ is an isometry.

We next verify that
$$
 J(S^\rho_{\mathbb C}\otimes S^\sigma_{\mathbb C})
 \subseteq S^\lambda_{\mathbb C}.
$$
Let $P$ and $Q$ be tableaux of shapes $\rho$ and $\sigma$ on $X$ and $Y$, respectively. Form a $\lambda$-tableau $T$ by returning the columns of $P$ and $Q$ to their prescribed places in the diagram of $\lambda$, keeping the order of the entries in each column. Extend each $g\in C_P$ to fix $Y$ pointwise and each $h\in C_Q$ to fix $X$ pointwise.

Every column of $T$ is a complete column of either $P$ or $Q$. Consequently, every element of $C_T$ has a unique expression $gh$ with $g\in C_P$ and $h\in C_Q$. Furthermore,
$$
 J(\{gP\}\otimes\{hQ\})=\{ghT\},
$$
since the $i$th row on either side is the union of the $i$th rows of $gP$ and $hQ$. Expanding the two polytabloids gives
$$
\begin{aligned}
 J(v_P\otimes v_Q)
 &=\sum_{g\in C_P}\sum_{h\in C_Q}
   \operatorname{sgn}(g)\operatorname{sgn}(h)
   J(\{gP\}\otimes\{hQ\})\\
 &=\sum_{g\in C_P}\sum_{h\in C_Q}
   \operatorname{sgn}(gh)\{ghT\}\\
 &=\sum_{f\in C_T}\operatorname{sgn}(f)\{fT\}=v_T.
\end{aligned}
$$
The required inclusion follows since the polytabloids span the corresponding Specht modules.

We can now apply Theorem~\ref{parse}. Recall that $\Phi_\alpha$ maps $S^\lambda_{\mathbb C}$ isometrically onto $V_\alpha^*$ and sends each tabloid $F=\{t\}$ to the decomposable tensor indexed by $\beta(t)$. Consequently, for any two vectors
$$
 \mathbf p=\sum_F p_F F,\qquad \mathbf q=\sum_F q_F F
 \quad\text{in }S^\lambda_{\mathbb C},
$$
Theorem~\ref{parse}, applied to $\Phi_\alpha(\mathbf p)$ and $\Phi_\alpha(\mathbf q)$, gives
\begin{equation}\label{eq:tabloid-parseval}
 \sum_{F\in B}p_F\overline{q_F}
 =\frac{D_\lambda}{N_\lambda}\langle\mathbf p,\mathbf q\rangle.
\end{equation}

We choose $\mathbf p$ and $\mathbf q$ so that only the members of $B_X$ can contribute to the sum on the left. Let
$$
 u=\sum_E u_E E,\qquad v=\sum_E v_E E
 \quad\text{in } S^\rho_{\mathbb C},\qquad
 w=\sum_G w_G G\quad\text{in } S^\sigma_{\mathbb C},
$$
and put $\mathbf p=J(u\otimes w)$ and $\mathbf q=J(v\otimes w)$. We have just proved that both vectors belong to $S^\lambda_{\mathbb C}$.
By linearity,
$$
 \mathbf p=\sum_E\sum_G u_Ew_G J(E\otimes G).
$$
For $F\in B_X$, let $E(F)$ and $G(F)$ be the tabloids with rows
$$
 E(F)_i=F_i\cap X,\qquad G(F)_i=F_i\cap Y.
$$
These are the unique tabloids for which $J(E(F)\otimes G(F))=F$. Hence $p_F=u_{E(F)}w_{G(F)}$ and $q_F=v_{E(F)}w_{G(F)}$. For $F\in B\setminus B_X$ there is no such pair, so $p_F=q_F=0$. Since $J$ is an isometry, we also have
$$
 \langle\mathbf p,\mathbf q\rangle
 =\langle u,v\rangle\|w\|^2.
$$
Substitution in \eqref{eq:tabloid-parseval} gives
\begin{equation}\label{eq:before-trace}
 \sum_{F\in B_X}u_{E(F)}\overline{v_{E(F)}}|w_{G(F)}|^2
 =\frac{D_\lambda}{N_\lambda}\langle u,v\rangle\|w\|^2.
\end{equation}

The factor $|w_{G(F)}|^2$ may depend on $F$. To replace it by a constant, we keep $u,v$ fixed and let $w$ run through an orthonormal basis $w_1,\ldots,w_{D_\sigma}$ of $S^\sigma_{\mathbb C}$. Writing $w_j=\sum_G w_{j,G}G$ and summing \eqref{eq:before-trace} over $j$, we obtain
$$
 \sum_{F\in B_X}u_{E(F)}\overline{v_{E(F)}}
 \sum_{j=1}^{D_\sigma}|w_{j,G(F)}|^2
 =\frac{D_\lambda}{N_\lambda}D_\sigma\langle u,v\rangle,
$$
because each $w_j$ has norm one. By Lemma~\ref{lem:constant-coefficients} with $\eta=\sigma$, the inner sum equals $D_\sigma/N_\sigma$ for every $F\in B_X$. Dividing both sides by this positive constant gives
\begin{equation}\label{trace}
 \sum_{F\in B_X}u_{E(F)}\overline{v_{E(F)}}
 =\frac{D_\lambda}{N_\lambda}N_\sigma\langle u,v\rangle.
\end{equation}

To count the members of $B_X$, we use the lemma a second time. Let $u_1,\ldots,u_{D_\rho}$ be an orthonormal basis of $S^\rho_{\mathbb C}$ and write $u_j=\sum_E u_{j,E}E$. Taking $u=v=u_j$ in \eqref{trace} and summing over $j$ gives
$$
 \sum_{F\in B_X}\sum_{j=1}^{D_\rho}|u_{j,E(F)}|^2
 =\frac{D_\lambda}{N_\lambda}N_\sigma D_\rho.
$$
By Lemma~\ref{lem:constant-coefficients} with $\eta=\rho$, each $F\in B_X$ contributes exactly $D_\rho/N_\rho$ to the left hand side. Thus
$$
 |B_X|\frac{D_\rho}{N_\rho}
 =\frac{D_\lambda}{N_\lambda}N_\sigma D_\rho,
 \qquad
 |B_X|=\frac{D_\lambda}{N_\lambda}N_\rho N_\sigma.
$$

Recall that $q_\lambda$ is the denominator of $D_\lambda/N_\lambda$ in lowest terms and hence we have  $q_\lambda\mid N_\rho N_\sigma$.

Next take $u=v_P$ and $v=v_{P'}$ in \eqref{trace}, where $P, P'$ are arbitrary $\rho$-tableaux on $X$. Each coefficient on the left hand side is an integer, so
$$
 \frac{D_\lambda}{N_\lambda}N_\sigma
 \langle v_P,v_{P'}\rangle\in\mathbb Z.
$$
It follows that $q_\lambda$ divides every integer $N_\sigma\langle v_P,v_{P'}\rangle$. Their gcd is $N_\sigma d_\rho$, and hence $q_\lambda\mid N_\sigma d_\rho$.

Finally, $|F_i\cap Y|=\lambda_i-|F_i\cap X|$. Thus the conditions $|F_i\cap X|=\rho_i$ and $|F_i\cap Y|=\sigma_i$ are equivalent. Interchanging $X,\rho$ with $Y,\sigma$ in the preceding argument gives $q_\lambda\mid N_\rho d_\sigma$.
\end{proof}

We can apply the same argument when the columns are divided into more than two groups. In each group we may either take a pair of polytabloids or sum over an orthonormal basis. The first choice gives a factor $d_\eta$ after taking gcds. The second gives a factor $N_\eta$ by  Lemma~\ref{lem:constant-coefficients}.

The argument of Proposition~\ref{columns} can be extended to the case where the columns of the Young diagram of $\lambda$ are divided into any number of non-empty sets. In this way, we obtain the following necessary condition.

\begin{cor}\label{many-columns}
Suppose that the columns of the Young diagram of $\lambda$ are divided into $b$ non-empty disjoint sets. Let $\eta^{(1)},\ldots,\eta^{(b)}$ be the partitions obtained by arranging the columns in each set in decreasing order of height. If the critical orbital subspace $V_\alpha^*$ admits
an orthogonal $*$-basis, then
$$
 q_\lambda\mid
 \prod_{j=1}^b
 \gcd\bigl(d_{\eta^{(j)}},N_{\eta^{(j)}}\bigr).
$$
\end{cor}

\begin{proof}
For simplicity, put
$$
 N_j=N_{\eta^{(j)}},\qquad
 D_j=D_{\eta^{(j)}},\qquad
 d_j=d_{\eta^{(j)}}
 \qquad(1\le j\le b).
$$
Let $\lambda=(\lambda_1,\ldots,\lambda_s)$. Since every column of the Young diagram of $\lambda$ belongs to exactly one of the above sets, we have
$$
 \lambda_i=\eta^{(1)}_i+\cdots+\eta^{(b)}_i
 \qquad(1\le i\le s),
$$
where the missing parts of each partition are taken to be zero.

Choose pairwise disjoint subsets $X_1,\ldots,X_b$ of $\{1,\ldots,m\}$ such that
$$
 X_1\cup\cdots\cup X_b=\{1,\ldots,m\},
 \qquad
 |X_j|=|\eta^{(j)}|
 \quad(1\le j\le b).
$$
As in the proof of Proposition~\ref{columns}, we use $X_j$ as the set of entries of the tableaux of shape $\eta^{(j)}$.

Suppose that $V_\alpha^*$ admits an orthogonal $*$-basis indexed by a set $B$ of $\lambda$-tabloids. Let $B'$ be the set of all tabloids $F\in B$ satisfying
$$
 |F_i\cap X_j|=\eta^{(j)}_i
 \qquad(1\le i\le s,\ 1\le j\le b).
$$
For every $F\in B'$ and every $1\le j\le b$, define the $\eta^{(j)}$-tabloid $E_j(F)$ by
$$
 (E_j(F))_i=F_i\cap X_j
 \qquad(1\le i\le s).
$$
Thus, the entries of $E_j(F)$ are precisely the entries of $F$ belonging to $X_j$, and each of these entries remains in its original row.

We first construct a linear map
$$
 J:M^{\eta^{(1)}}_{\mathbb C}\otimes\cdots\otimes
 M^{\eta^{(b)}}_{\mathbb C}
 \longrightarrow M^\lambda_{\mathbb C}.
$$
For each $j$, let $E_j$ be an $\eta^{(j)}$-tabloid on $X_j$. Define
$$
 J(E_1\otimes\cdots\otimes E_b)=F,
$$
where the $i$th row of $F$ is given by
$$
 F_i=(E_1)_i\cup\cdots\cup(E_b)_i.
$$
Since the sets $X_1,\ldots,X_b$ are pairwise disjoint, we have
$$
 |F_i|=\sum_{j=1}^b|(E_j)_i|
      =\sum_{j=1}^b\eta^{(j)}_i
      =\lambda_i.
$$
Moreover, the sets $F_1,\ldots,F_s$ are pairwise disjoint and their union is $\{1,\ldots,m\}$. Hence $F$ is a well-defined $\lambda$-tabloid.

The tensors $E_1\otimes\cdots\otimes E_b$, as the $E_j$ range independently over their corresponding tabloid bases, form an orthonormal basis of the tensor product. Therefore the above correspondence extends uniquely to a linear map $J$.

Furthermore, we can recover each $E_j$ from $F$ by using the equality
$$
 (E_j)_i=F_i\cap X_j.
$$
Thus distinct members of the above orthonormal basis have distinct images under $J$. Since the $\lambda$-tabloids are orthonormal, it follows that $J$ is an isometry.

We next show that
$$
 J\left(S^{\eta^{(1)}}_{\mathbb C}\otimes\cdots\otimes
 S^{\eta^{(b)}}_{\mathbb C}\right)
 \subseteq S^\lambda_{\mathbb C}.
$$
For each $j$, let $P_j$ be a tableau of shape $\eta^{(j)}$ with entries in $X_j$. Construct a $\lambda$-tableau $T$ by placing the columns of $P_1,\ldots,P_b$ in their original positions in the Young diagram of $\lambda$, keeping the order of the entries within each column.

We regard each element of $C_{P_j}$ as a permutation of $\{1,\ldots,m\}$ fixing every entry outside $X_j$. Since every column of $T$ is a complete column of exactly one of the tableaux $P_1,\ldots,P_b$, we have
$$
 C_T=C_{P_1}\times\cdots\times C_{P_b}.
$$
In particular, every $g\in C_T$ can be written uniquely as
$$
 g=g_1\cdots g_b,\qquad g_j\in C_{P_j}.
$$
By the definition of $J$, we have
$$
 J(\{g_1P_1\}\otimes\cdots\otimes\{g_bP_b\})
 =\{g_1\cdots g_bT\}.
$$
Consequently,
$$
\begin{aligned}
 &J(v_{P_1}\otimes\cdots\otimes v_{P_b})\\
 &\quad=
 \sum_{g_1\in C_{P_1}}\cdots\sum_{g_b\in C_{P_b}}
 \left(\prod_{j=1}^b\operatorname{sgn}(g_j)\right)
 \{g_1\cdots g_bT\}\\
 &\quad=
 \sum_{g\in C_T}\operatorname{sgn}(g)\{gT\}\\
 &\quad=v_T.
\end{aligned}
$$
The required inclusion follows from the fact that the polytabloids span the corresponding Specht modules.

Now, for each $1\le j\le b$, take two arbitrary vectors $u_j,v_j\in S^{\eta^{(j)}}_{\mathbb C}$ and write
$$
 u_j=\sum_E u_{j,E}E,\qquad
 v_j=\sum_E v_{j,E}E,
$$
where $E$ ranges over all $\eta^{(j)}$-tabloids on $X_j$. Put
$$
 \mathbf p=J(u_1\otimes\cdots\otimes u_b),\qquad
 \mathbf q=J(v_1\otimes\cdots\otimes v_b).
$$
By the preceding argument, both $\mathbf p$ and $\mathbf q$ belong to $S^\lambda_{\mathbb C}$.

For $F\in B'$, the unique tensor of tabloids whose image under $J$ is $F$ is
$$
 E_1(F)\otimes\cdots\otimes E_b(F).
$$
Therefore, the coefficients of $\mathbf p$ and $\mathbf q$ at $F$ are respectively
$$
 p_F=\prod_{j=1}^b u_{j,E_j(F)},\qquad
 q_F=\prod_{j=1}^b v_{j,E_j(F)}.
$$
On the other hand, if $F\in B\setminus B'$, then $F$ is not the image under $J$ of any tensor of tabloids. Hence $p_F=q_F=0$.

Since $J$ is an isometry, we also have
$$
 \langle\mathbf p,\mathbf q\rangle
 =\prod_{j=1}^b\langle u_j,v_j\rangle.
$$
Substituting these equalities into \eqref{eq:tabloid-parseval}, we obtain
\begin{equation}\label{eq:many-columns}
 \sum_{F\in B'}\prod_{j=1}^b
 u_{j,E_j(F)}\overline{v_{j,E_j(F)}}
 =\frac{D_\lambda}{N_\lambda}
 \prod_{j=1}^b\langle u_j,v_j\rangle.
\end{equation}

We now explain how to use this equality to obtain the required divisibility. For each $j$, we have two possible choices.

Our first choice is to take $u_j$ and $v_j$ to be any two polytabloids of shape $\eta^{(j)}$. In this case, the coefficients $u_{j,E}$ and $v_{j,E}$ are integers, and the corresponding factor on the right hand side of \eqref{eq:many-columns} is the integer $\langle u_j,v_j\rangle$.

For the second choice, fix an index $k$ and keep all the vectors $u_j,v_j$ with $j\ne k$ fixed. For every $F\in B'$ put
$$
 A_F=\prod_{\substack{1\le j\le b\\j\ne k}}
 u_{j,E_j(F)}\overline{v_{j,E_j(F)}},
$$
and put
$$
 C=\prod_{\substack{1\le j\le b\\j\ne k}}
 \langle u_j,v_j\rangle.
$$
Then \eqref{eq:many-columns} can be written as
$$
 \sum_{F\in B'}A_F
 u_{k,E_k(F)}\overline{v_{k,E_k(F)}}
 =\frac{D_\lambda}{N_\lambda}
 C\langle u_k,v_k\rangle.
$$
Let $w_1,\ldots,w_{D_k}$ be an orthonormal basis of $S^{\eta^{(k)}}_{\mathbb C}$ and write
$$
 w_l=\sum_E w_{l,E}E
 \qquad(1\le l\le D_k).
$$
Taking $u_k=v_k=w_l$ in the preceding equality and summing over $l$, we obtain
$$
 \sum_{F\in B'}A_F
 \sum_{l=1}^{D_k}|w_{l,E_k(F)}|^2
 =\frac{D_\lambda}{N_\lambda}
 C\sum_{l=1}^{D_k}\langle w_l,w_l\rangle.
$$
By Lemma~\ref{lem:constant-coefficients},
$$
 \sum_{l=1}^{D_k}|w_{l,E_k(F)}|^2
 =\frac{D_k}{N_k}
$$
for every $F\in B'$. Moreover, since the $w_l$ are unit vectors,
$$
 \sum_{l=1}^{D_k}\langle w_l,w_l\rangle=D_k.
$$
It follows that
$$
 \frac{D_k}{N_k}\sum_{F\in B'}A_F
 =\frac{D_\lambda}{N_\lambda}CD_k.
$$
Dividing both sides by $D_k/N_k$, we obtain
$$
 \sum_{F\in B'}A_F
 =\frac{D_\lambda}{N_\lambda}CN_k.
$$
Thus, by making the second choice for the index $k$, we remove the factor $u_{k,E_k(F)}\overline{v_{k,E_k(F)}}$ from the left hand side of \eqref{eq:many-columns} and replace the factor $\langle u_k,v_k\rangle$ on the right hand side by $N_k$.

We may make either of these two choices independently for each index $j$. More precisely, let $I\subseteq\{1,\ldots,b\}$ be arbitrary. For each $j\in I$, take $u_j,v_j$ to be arbitrary polytabloids, and apply the second procedure successively to all indices $j\notin I$. We obtain
$$
 \sum_{F\in B'}\prod_{j\in I}
 u_{j,E_j(F)}\overline{v_{j,E_j(F)}}
 =\frac{D_\lambda}{N_\lambda}
 \left(\prod_{j\notin I}N_j\right)
 \left(\prod_{j\in I}\langle u_j,v_j\rangle\right).
$$
Here, as usual, an empty product is equal to one.

All the coefficients occurring on the left hand side are integers, since the remaining vectors are polytabloids. Consequently,
$$
 \frac{D_\lambda}{N_\lambda}
 \left(\prod_{j\notin I}N_j\right)
 \left(\prod_{j\in I}\langle u_j,v_j\rangle\right)
 \in\mathbb Z.
$$
Recall that $q_\lambda$ is the denominator of $D_\lambda/N_\lambda$ in lowest terms. Hence
$$
 q_\lambda\mid
 \left(\prod_{j\notin I}N_j\right)
 \left(\prod_{j\in I}\langle u_j,v_j\rangle\right).
$$

For each $j\in I$, the greatest common divisor of all possible values of $\langle u_j,v_j\rangle$ is $d_j$. Since the pairs of polytabloids can be chosen independently, taking the greatest common divisor with respect to one pair at a time gives
$$
 q_\lambda\mid
 \left(\prod_{j\notin I}N_j\right)
 \left(\prod_{j\in I}d_j\right).
$$
This divisibility holds for every subset $I\subseteq\{1,\ldots,b\}$.

In other words, $q_\lambda$ divides every product
$$
 c_1c_2\cdots c_b,\qquad c_j\in\{N_j,d_j\}.
$$
To complete the proof, put
$$
 a_j=\gcd(N_j,d_j)
 \qquad(1\le j\le b).
$$
By B\'ezout's identity, there exist integers $r_j$ and $s_j$ such that
$$
 a_j=r_jN_j+s_jd_j.
$$
Consequently,
$$
 \prod_{j=1}^b a_j
 =\prod_{j=1}^b(r_jN_j+s_jd_j).
$$
Expanding the product on the right hand side, we obtain an integral linear combination of the products $c_1\cdots c_b$, where each $c_j$ is either $N_j$ or $d_j$. We have already proved that every such product is divisible by $q_\lambda$. Hence their integral linear combination is also divisible by $q_\lambda$. Therefore,
$$
 q_\lambda\mid\prod_{j=1}^b a_j
 =\prod_{j=1}^b
 \gcd\bigl(d_{\eta^{(j)}},N_{\eta^{(j)}}\bigr),
$$
as required.
\end{proof}

\begin{ex}\label{seven-columns}
Take $\lambda=(7,7,7)$. The hook formula gives $H_\lambda/R_\lambda=8\binom{9}{2}=288$. Here $C_\lambda=A_\lambda=6^7$ is divisible by $288$, so neither the diagonal pairing nor James' upper bound settles this example. Take two columns for $\rho=(2,2,2)$ and the remaining five for $\sigma=(5,5,5)$. For any six labels $X$, the number of selected tabloids having exactly two of these labels in each row would be
$$
 |B_X|=\frac{1}{288}\frac{6!}{(2!)^3}\frac{15!}{(5!)^3}
      =\frac{90\cdot756756}{288}=\frac{945945}{4}.
$$
This is impossible. The argument uses no mixed pairing and no choice of interchanges.
\end{ex}

\paragraph{Dividing the Young diagram horizontally.}

In the preceding results, we divided the Young diagram of $\lambda$ into several collections of complete columns. We now consider a different way of dividing the diagram. Namely, we divide it horizontally into two Young diagrams and investigate the relation between the greatest common divisors of the inner products of the corresponding polytabloids.

Let
$$
 \tau=(\tau_1,\ldots,\tau_r),\qquad
 \nu=(\nu_1,\ldots,\nu_{s-r})
$$
be two non-empty partitions such that $\tau_r\ge\nu_1$. Put
$$
 \lambda=(\tau,\nu)
 =(\tau_1,\ldots,\tau_r,\nu_1,\ldots,\nu_{s-r})
$$
and let $m=|\tau|+|\nu|$. Thus, the Young diagram of $\lambda$ is obtained by placing the Young diagram of $\nu$ immediately below that of $\tau$.

For convenience, put $w_0=\nu_1$. Hence $w_0$ is the number of columns of the Young diagram of $\nu$. In particular, the first $w_0$ columns of $\lambda$ have boxes in both parts of the diagram, whereas every column with index greater than $w_0$ lies entirely in the upper part.

Recall that, for every partition $\eta$, we have defined
$$
 d_\eta=\gcd_{t,t'}\langle v_t,v_{t'}\rangle,
 \qquad
 z_\eta=\frac{R_\eta d_\eta}{H_\eta}.
$$
Our aim is to compare $d_\lambda$ with $d_\tau d_\nu$ and consequently $z_\lambda$ with $z_\tau z_\nu$.

\begin{prop}\label{split}
Let $\tau=(\tau_1,\ldots,\tau_r)$ and $\nu=(\nu_1,\ldots,\nu_{s-r})$ be two non-empty partitions such that $\tau_r\ge\nu_1=w_0$, and put $\lambda=(\tau,\nu)$. Then
$$
 d_\tau d_\nu\mid d_\lambda.
$$
Moreover, if
$$
 \tau_r\ge(r+1)w_0,
$$
then
$$
 d_\lambda=d_\tau d_\nu
 \qquad\text{and}\qquad
 z_\lambda<z_\tau z_\nu.
$$
Consequently, if
$$
 \tau_r\ge(r+1)w_0
 \qquad\text{and}\qquad
 z_\tau z_\nu\le1,
$$
then the critical orbital subspace corresponding to $\lambda$ admits no orthogonal $*$-basis.
\end{prop}

\begin{proof}
We first prove that
$$
 d_\tau d_\nu\mid d_\lambda.
$$
For this purpose, it suffices to show that, for every pair of $\lambda$-tableaux $t,t'$, the inner product $\langle v_t,v_{t'}\rangle$ is divisible by
$d_\tau d_\nu$.

Let $F$ be a $\lambda$-tabloid with rows $F_1,\ldots,F_{s}$. Denote by $E(F)$ the set of all entries occurring in the first $r$ rows of $F$. Thus
$$
 E(F)=F_1\cup\cdots\cup F_r
$$
and
$$
 |E(F)|=\tau_1+\cdots+\tau_r=|\tau|.
$$
The remaining entries form the set
$$
 E(F)^c=\{1,\ldots,m\}\setminus E(F)
      =F_{r+1}\cup\cdots\cup F_{s}.
$$

Fix a $\lambda$-tableau $t$. Recall that
$$
 v_t=\sum_{g\in C_t}\operatorname{sgn}(g)\{gt\}.
$$
For every subset $E\subseteq\{1,\ldots,m\}$ with $|E|=|\tau|$, put
$$
 v_{t,E}=
 \sum_{\substack{g\in C_t\\E(\{gt\})=E}}
 \operatorname{sgn}(g)\{gt\}.
$$
In other words, $v_{t,E}$ is the sum of all terms of $v_t$ for which the set of entries in the first $r$ rows is precisely $E$. If there is no such term, we put $v_{t,E}=0$.

Every tabloid occurring in $v_t$ determines a unique set of entries in its first $r$ rows. Consequently,
$$
 v_t=\sum_{\substack{E\subseteq\{1,\ldots,m\}\\
                     |E|=|\tau|}}v_{t,E}.
$$
Moreover, if $E\ne E'$, then no tabloid occurring in $v_{t,E}$ can occur in $v_{t',E'}$. Since the tabloids form an orthonormal basis, we obtain
$$
 \langle v_{t,E},v_{t',E'}\rangle=0
 \qquad\text{whenever }E\ne E'.
$$
Therefore,
\begin{equation}\label{eq:horizontal-decomposition}
 \langle v_t,v_{t'}\rangle
 =\sum_{\substack{E\subseteq\{1,\ldots,m\}\\
                   |E|=|\tau|}}
 \langle v_{t,E},v_{t',E}\rangle.
\end{equation}

We shall show that every non-zero summand in \eqref{eq:horizontal-decomposition} is, up to sign, the product of an inner product of two polytabloids
of shape $\tau$ and an inner product of two polytabloids of shape $\nu$.

Fix a subset $E$ with $|E|=|\tau|$ and suppose that $v_{t,E}\ne0$. Put
$$
 E^c=\{1,\ldots,m\}\setminus E.
$$
Choose $g_0\in C_t$ such that
$$
 E(\{g_0t\})=E.
$$
Let $P$ be the tableau consisting of the first $r$ rows of $g_0t$, and let $Q$ be the tableau consisting of its remaining $s-r$ rows. Thus $P$ is a tableau of shape $\tau$ with entries in $E$, and $Q$ is a tableau of shape $\nu$ with entries in $E^c$.

We use the linear map
$$
 J_E:M^\tau_{\mathbb C}(E)\otimes
 M^\nu_{\mathbb C}(E^c)
 \longrightarrow M^\lambda_{\mathbb C}
$$
defined as follows. If $T$ is a $\tau$-tabloid on $E$ and $N$ is a $\nu$-tabloid on $E^c$, then
$$
 J_E(T\otimes N)=F,
$$
where
$$
 F_i=
 \begin{cases}
 T_i,&1\le i\le r,\\
 N_{i-r},&r+1\le i\le s.
 \end{cases}
$$
Thus $J_E(T\otimes N)$ is obtained by placing the tabloid $N$ immediately below the tabloid $T$.

Since the tensors $T\otimes N$ form an orthonormal basis of the tensor product, this correspondence extends uniquely to a linear map. Furthermore, the
first $r$ rows and the last $s-r$ rows of $F$ recover $T$ and $N$, respectively. Hence distinct basis tensors have distinct images. It follows that $J_E$ is an isometry.

We claim that
\begin{equation}\label{eq:horizontal-factorization}
 v_{t,E}=\operatorname{sgn}(g_0)J_E(v_P\otimes v_Q).
\end{equation}
To prove this equality, we determine all permutations $g\in C_t$ satisfying $ E(\{gt\})=E$. Since $g_0$ is a column permutation of $t$, the
tableaux $t$ and $g_0t$ have precisely the same sets of entries in their corresponding columns. Therefore $ C_{g_0t}=C_t$. For every $g\in C_t$, put $ h=gg_0^{-1}$. Then $h\in C_{g_0t}$ and $ gt=h(g_0t)$. The set of entries in the first $r$ rows of $g_0t$ is $E$. Hence the set of entries in the first $r$ rows of $h(g_0t)$ is $h(E)$. Consequently,
$$
 E(\{gt\})=E
 \quad\Longleftrightarrow\quad
 h(E)=E.
$$

Now $h$ permutes the entries within each column of $g_0t$. The additional condition $h(E)=E$ means that, within each column, $h$ permutes the entries belonging to the upper part among themselves and the entries belonging to the lower part among themselves.

Regard each element of $C_P$ as a permutation of $\{1,\ldots,m\}$ fixing $E^c$ pointwise. Similarly, regard each element of $C_Q$ as a permutation fixing $E$ pointwise. It follows that $h$ has a unique expression
$$
 h=ab,\qquad a\in C_P,\quad b\in C_Q.
$$
Conversely, every permutation of this form belongs to $C_{g_0t}$ and preserves $E$. We have therefore proved that
$$
 \{g\in C_t:E(\{gt\})=E\}
 =\{abg_0:a\in C_P,\ b\in C_Q\}.
$$

For such a permutation, we have
$$
 \{abg_0t\}=J_E(\{aP\}\otimes\{bQ\})
$$
and
$$
 \operatorname{sgn}(abg_0)
 =\operatorname{sgn}(a)\operatorname{sgn}(b)
  \operatorname{sgn}(g_0).
$$
Consequently,
$$
\begin{aligned}
 v_{t,E}
 &=\sum_{a\in C_P}\sum_{b\in C_Q}
   \operatorname{sgn}(abg_0)\{abg_0t\}\\
 &=\operatorname{sgn}(g_0)
   \sum_{a\in C_P}\sum_{b\in C_Q}
   \operatorname{sgn}(a)\operatorname{sgn}(b)
   J_E(\{aP\}\otimes\{bQ\})\\
 &=\operatorname{sgn}(g_0)J_E
   \left(
   \sum_{a\in C_P}\operatorname{sgn}(a)\{aP\}
   \otimes
   \sum_{b\in C_Q}\operatorname{sgn}(b)\{bQ\}
   \right)\\
 &=\operatorname{sgn}(g_0)J_E(v_P\otimes v_Q).
\end{aligned}
$$
This proves \eqref{eq:horizontal-factorization}.

Applying the same argument to $t'$, provided that $v_{t',E}\ne0$, we obtain tableaux $P'$ and $Q'$ of shapes $\tau$ and $\nu$, respectively, and a
permutation $g'_0\in C_{t'}$ such that
$$
 v_{t',E}=\operatorname{sgn}(g'_0)
 J_E(v_{P'}\otimes v_{Q'}).
$$
Since $J_E$ is an isometry, we have
$$
\begin{aligned}
 \langle v_{t,E},v_{t',E}\rangle
 &=\operatorname{sgn}(g_0)\operatorname{sgn}(g'_0)
   \langle v_P\otimes v_Q,v_{P'}\otimes v_{Q'}\rangle\\
 &=\operatorname{sgn}(g_0)\operatorname{sgn}(g'_0)
   \langle v_P,v_{P'}\rangle
   \langle v_Q,v_{Q'}\rangle.
\end{aligned}
$$
By the definitions of $d_\tau$ and $d_\nu$, we have
$$
 d_\tau\mid\langle v_P,v_{P'}\rangle,
 \qquad
 d_\nu\mid\langle v_Q,v_{Q'}\rangle.
$$
Recall from the proof of Proposition~\ref{columns} that replacing the sets of entries by $E$ and $E^c$ does not change these greatest common divisors.
It follows that
$$
 d_\tau d_\nu\mid
 \langle v_{t,E},v_{t',E}\rangle.
$$
This divisibility is also true when either $v_{t,E}$ or $v_{t',E}$ is zero. Using \eqref{eq:horizontal-decomposition}, we conclude that
$$
 d_\tau d_\nu\mid\langle v_t,v_{t'}\rangle
$$
for every pair of $\lambda$-tableaux $t,t'$. Taking the greatest common divisor over all such pairs gives $ d_\tau d_\nu\mid d_\lambda$.

We now assume that
$$
 \tau_r\ge(r+1)w_0
$$
and prove the reverse divisibility.

Our aim is to show that, for arbitrary tableaux $P, P'$ of shape $\tau$ and arbitrary tableaux $Q, Q'$ of shape $\nu$, we can construct two tableaux $t, t'$ of shape $\lambda$ satisfying
\begin{equation}\label{eq:horizontal-product}
 \langle v_t,v_{t'}\rangle
 =\langle v_P,v_{P'}\rangle
  \langle v_Q,v_{Q'}\rangle.
\end{equation}
For this purpose, we shall arrange the columns of $P'$ in such a way that only one subset $E$ contributes to the sum in \eqref{eq:horizontal-decomposition}.

Fix a subset $E_0\subseteq\{1,\ldots,m\}$ with $|E_0|=|\tau|$ and put
$$
 E_0^c=\{1,\ldots,m\}\setminus E_0.
$$
Let $P,P'$ be arbitrary $\tau$-tableaux with entries in $E_0$, and let $Q,Q'$ be arbitrary $\nu$-tableaux with entries in $E_0^c$.

Denote by $X$ the set of all entries occurring in the first $w_0$ columns of $P$. Since $\tau_r\ge w_0$, each of these columns has exactly $r$ boxes. Hence $ |X|=rw_0$.

Consider now the tableau $P'$. The number of columns of height exactly $r$ in $P'$ is $\tau_r$. Since $X$ contains only $rw_0$ entries, at most $rw_0$ of these columns can contain an entry belonging to $X$. Consequently, the number of columns of height $r$ in $P'$ containing no entry of $X$ is at least
$$
 \tau_r-rw_0
 \ge(r+1)w_0-rw_0
 =w_0.
$$
We may therefore choose $w_0$ such columns and move them to the first $w_0$ positions of $P'$ by permuting the columns of height $r$.

Let $\widetilde P'$ be the resulting tableau. Since we have only interchanged complete columns of equal height, the set of entries in each row remains
unchanged. Moreover, the collection of column sets also remains unchanged. Thus
$$
 \{\widetilde P'\}=\{P'\},
 \qquad
 C_{\widetilde P'}=C_{P'}.
$$
It follows that
$$
\begin{aligned}
 v_{\widetilde P'}
 &=\sum_{g\in C_{\widetilde P'}}
   \operatorname{sgn}(g)\{g\widetilde P'\}\\
 &=\sum_{g\in C_{P'}}
   \operatorname{sgn}(g)\{gP'\}\\
 &=v_{P'}.
\end{aligned}
$$
Hence we may replace $P'$ by $\widetilde P'$ without changing the inner product $\langle v_P,v_{P'}\rangle$.

For simplicity, we continue to denote the resulting tableau by $P'$. Let $X'$ be the set of entries in its first $w_0$ columns. By our construction,
$$
 X\cap X'=\varnothing.
$$

Construct a $\lambda$-tableau $t$ by placing $Q$ immediately below $P$. Similarly, construct $t'$ by placing $Q'$ immediately below $P'$.

We claim that every tabloid $F$ occurring in both $v_t$ and $v_{t'}$ satisfies
$$
 E(F)=E_0.
$$
To prove this, let $x\in E_0$. Since $X\cap X'$ is empty, at least one of the following two conditions holds:
$$
 x\notin X\qquad\text{or}\qquad x\notin X'.
$$
Suppose first that $x\notin X$. Then $x$ occurs in a column of $P$ with index greater than $w_0$. Since the lower diagram $\nu$ has exactly $w_0$ columns, this column of $t$ lies entirely in the first $r$ rows.

Every permutation in $C_t$ preserves the set of entries of each column. Therefore $x$ must remain in one of the first $r$ rows of every tableau $gt$
with $g\in C_t$. In particular, $x$ belongs to the first $r$ rows of every tabloid occurring in $v_t$.

Similarly, if $x\notin X'$, then $x$ belongs to the first $r$ rows of every tabloid occurring in $v_{t'}$.

Consequently, every tabloid $F$ occurring in both $v_t$ and $v_{t'}$ satisfies
$$
 x\in E(F).
$$
Since $x$ was an arbitrary element of $E_0$, we obtain
$$
 E_0\subseteq E(F).
$$
But
$$
 |E_0|=|\tau|=|E(F)|,
$$
and hence $E(F)=E_0$, as claimed.

It follows that, for every $E\ne E_0$, the vectors $v_{t,E}$ and $v_{t',E}$ have no common tabloid in their expansions. Therefore
$$
 \langle v_{t,E},v_{t',E}\rangle=0
 \qquad(E\ne E_0).
$$
Using \eqref{eq:horizontal-decomposition}, we obtain
$$
 \langle v_t,v_{t'}\rangle
 =\langle v_{t,E_0},v_{t',E_0}\rangle.
$$

The entries in the first $r$ rows of both $t$ and $t'$ already form the set $E_0$. Therefore, in \eqref{eq:horizontal-factorization}, we may take
$g_0=g'_0=1$. Hence
$$
 v_{t,E_0}=J_{E_0}(v_P\otimes v_Q)
$$
and
$$
 v_{t',E_0}=J_{E_0}(v_{P'}\otimes v_{Q'}).
$$
Since $J_{E_0}$ is an isometry, we conclude that
$$
\begin{aligned}
 \langle v_t,v_{t'}\rangle
 &=\langle v_{t,E_0},v_{t',E_0}\rangle\\
 &=\langle v_P\otimes v_Q,v_{P'}\otimes v_{Q'}\rangle\\
 &=\langle v_P,v_{P'}\rangle
   \langle v_Q,v_{Q'}\rangle.
\end{aligned}
$$
This proves \eqref{eq:horizontal-product}.

By the definition of $d_\lambda$, it follows that
$$
 d_\lambda\mid
 \langle v_P,v_{P'}\rangle
 \langle v_Q,v_{Q'}\rangle
$$
for every choice of $P,P',Q,Q'$.

Fixing $Q,Q'$ and taking the greatest common divisor over all pairs $P,P'$, we obtain
$$
 d_\lambda\mid
 d_\tau\langle v_Q,v_{Q'}\rangle.
$$
Taking the greatest common divisor once more, this time over all pairs $Q,Q'$, gives
$$
 d_\lambda\mid d_\tau d_\nu.
$$
Together with the first part of the proof, this yields
$$
 d_\lambda=d_\tau d_\nu.
$$

It remains to compare $z_\lambda$ with $z_\tau z_\nu$. Since the rows of $\lambda$ are precisely the rows of $\tau$ followed by those of $\nu$, we have
$$
\begin{aligned}
 R_\lambda
 &=\tau_1!\cdots\tau_r!\nu_1!\cdots\nu_{s-r}!\\
 &=R_\tau R_\nu.
\end{aligned}
$$

For a partition $\eta$, denote by $h_\eta(i,j)$ the hook length of the box $(i,j)$ in its Young diagram. Placing the diagram of $\nu$ below that of $\tau$ does not change any hook length in the lower diagram. Thus
$$
 h_\lambda(r+i,j)=h_\nu(i,j)
$$
for every box $(i,j)$ of $\nu$.

On the other hand, for every box $(i,j)$ of $\tau$, the number of boxes to its right remains unchanged, whereas the number of boxes below it increases by $\nu'_j$. Therefore
$$
 h_\lambda(i,j)=h_\tau(i,j)+\nu'_j,
$$
where $\nu'_j=0$ if $j>w_0$.

Consequently, every hook length in the upper diagram either remains unchanged or increases. Moreover, since $\nu$ is non-empty, we have $\nu'_1>0$, and hence
$$
 h_\lambda(1,1)>h_\tau(1,1).
$$
Multiplying all the hook lengths, we obtain the strict inequality
$$
 H_\lambda>H_\tau H_\nu.
$$

Under the assumption $\tau_r\ge(r+1)w_0$, we have already proved that $d_\lambda=d_\tau d_\nu$. It follows that
$$
\begin{aligned}
 z_\lambda
 &=\frac{R_\lambda d_\lambda}{H_\lambda}\\
 &=\frac{R_\tau R_\nu d_\tau d_\nu}{H_\lambda}\\
 &<\frac{R_\tau R_\nu d_\tau d_\nu}{H_\tau H_\nu}\\
 &=\frac{R_\tau d_\tau}{H_\tau}
   \frac{R_\nu d_\nu}{H_\nu}\\
 &=z_\tau z_\nu.
\end{aligned}
$$

Finally, if $z_\tau z_\nu\le1$, then
$$
 0<z_\lambda<z_\tau z_\nu\le1.
$$
In particular, $z_\lambda$ is not an integer. By Theorem~\ref{mainarith}, the critical orbital subspace corresponding to $\lambda$ admits no orthogonal $*$-basis.
\end{proof}

\section{Families of partitions}\label{sec:families}
In this section, we apply the results of the preceding sections to several families of partitions. Our main aim is to prove that the corresponding full symmetry classes admit no orthogonal $*$-basis. In most cases, we achieve this by showing that the necessary condition $q_\lambda\mid d_\lambda$ of Theorem~\ref{mainarith} fails.

We first consider partitions with two rows or two columns, hook partitions, rectangular partitions and partitions with three rows. We then investigate partitions with a sufficiently long first row and, more generally, partitions obtained by adding several equal rows above a fixed Young diagram. Finally, we show that if either the number of rows or the number of columns is bounded, our necessary conditions rule out an orthogonal $*$-basis for
all but finitely many such partitions with $\chi^\lambda(1)>1$. In particular, for each fixed dimension $n$ and all sufficiently large $m$, the only non-zero full symmetry class admitting an orthogonal $*$-basis is the symmetric power $\operatorname{Sym}^m(V)$.

We write $\lambda=(\lambda_1,\ldots,\lambda_s)\vdash m$. Unless otherwise stated, we assume that $\chi^\lambda(1)>1$ and $n\ge s$, so that the corresponding full symmetry class is non-zero.

\paragraph{Two rows or two columns.}

\begin{thm}\label{two-lines}
If $\lambda$ has two rows or two columns, the divisibility $q_\lambda\mid d_\lambda$ fails. Hence the whole symmetry class has no orthogonal $*$-basis.
\end{thm}

\begin{proof}
\emph{Two rows.} For $(a,b)$ with $a>b$ apply Corollary \ref{Cor-distinct}. For $(a,a)$ non-linearity gives $a\ge2$. There are $a$ columns of height two. The cycle of their top entries gives pairing $2(1!)^a=2$. The top row contributes hook lengths $a+1,a,\ldots,2$ and the bottom row $a,\ldots,1$. Since $R_\lambda=(a!)^2$, the scaled pairing is $2/(a+1)$, strictly between zero and one.

\emph{Two columns.} Write $\lambda=(2^b,1^{a-b})$. The column heights are $a\ge b\ge1$ with $a\ge2$. In the first column the top $b$ hooks have lengths $a+1,a,\ldots,a-b+2$. The remaining ones have lengths $a-b,\ldots,1$. The second column contributes $b!$. Hence
$$
 R_\lambda=2^b,\quad C_\lambda=a!b!,\quad
 H_\lambda=\frac{(a+1)!b!}{a-b+1}.
$$
A $k$-entry interchange of the two columns gives a scaled pairing
$$
 z_k=\frac{2^b(a-b+1)}{(a+1)\binom ak},\qquad 0\le k\le b .
$$
We exhibit a permitted index with $0<z_k<1$. If $b\ge\lfloor a/2\rfloor$, choose $k=\lfloor a/2\rfloor$. This binomial coefficient is maximal, by the ratio $\binom{a}{j+1}/\binom{a}{j}=(a-j)/(j+1)$. As $a\ge2$, the coefficients are not all equal, so their maximum strictly exceeds their average $2^a/(a+1)$. Furthermore $2^{a-b}\ge1+(a-b)$. Multiplying by $2^b/(a+1)$ gives the desired strict bound on $z_k$.

If $b<\lfloor a/2\rfloor$, choose $k=b$. Then $a>2b$, and for $0\le j<b$ we have $a-j>2(b-j)$. Thus $\binom ab=\prod_{j=0}^{b-1}(a-j)/(b-j)>2^b$. Since $(a-b+1)/(a+1)\le1$, again $z_b<1$. In both cases Theorem \ref{mainarith} applies.
\end{proof}

\paragraph{Hook partitions and constant-weight codes.}
 Suppose now we are given a hook $\lambda=(\ell,1^{m-\ell})$, $2\le \ell<m$.  We first show that the critical orbital subspace corresponding
to $\lambda$ admits no orthogonal $*$-basis. For this purpose, we shall construct two tableaux $t$ and $t'$ of shape $\lambda$ for which
$$
 \frac{R_\lambda}{H_\lambda}
 \langle v_t,v_{t'}\rangle\notin\mathbb Z.
$$

Let $t$ be an arbitrary tableau of shape $\lambda$. Its first column has length $m-\ell+1$, while each of its remaining $\ell-1$ columns has length one. Let $t'$ be the tableau obtained from $t$ by interchanging the entries in the boxes $(1,1)$ and $(1,2)$. For example, if $m=7$ and $\ell=4$, then
$\lambda=(4,1,1,1)$ and we may take
$$
 t=
 \begin{array}{|c|c|c|c|}\hline
 \mathbf{1}&\mathbf{2}&3&4\\\hline
 5&\multicolumn{3}{c}{}\\\cline{1-1}
 6&\multicolumn{3}{c}{}\\\cline{1-1}
 7&\multicolumn{3}{c}{}\\\cline{1-1}
 \end{array}
 \qquad\xrightarrow{\ (1\,2)\ }\qquad
 t'=
 \begin{array}{|c|c|c|c|}\hline
 \mathbf{2}&\mathbf{1}&3&4\\\hline
 5&\multicolumn{3}{c}{}\\\cline{1-1}
 6&\multicolumn{3}{c}{}\\\cline{1-1}
 7&\multicolumn{3}{c}{}\\\cline{1-1}
 \end{array}.
$$

In the notation of Theorem~\ref{path}, we have
$$
 \lambda'=(m-\ell+1,1^{\ell-1}),
$$
and hence
$$
 a_1=m-\ell+1,\qquad
 a_2=\cdots=a_\ell=1.
$$
Our construction corresponds to the choice
$$
 k_1=1,\qquad k_j=0\quad(2\le j\le\ell-1),
$$
with $I_1=\{1\}$ and all the remaining sets $I_j$ empty. Clearly, these choices satisfy the hypotheses of Theorem~\ref{path}. Since
$$
 C_\lambda=\prod_{j=1}^{\ell}a_j!=(m-\ell+1)!,
$$
the formula in that theorem gives
$$
 \langle v_t,v_{t'}\rangle
 =\frac{C_\lambda}{\binom{a_1}{1}}
 =\frac{(m-\ell+1)!}{m-\ell+1}
 =(m-\ell)!.
$$

We can also see this equality directly. Put $x=t_{11}$, $y=t_{12}$ and
$$
 X=\{t_{21},t_{31},\ldots,t_{m-\ell+1,1}\}.
$$
Thus the first columns of $t$ and $t'$ have sets of entries $\{x\}\cup X$ and $\{y\}\cup X$, respectively. Suppose that a tabloid $F$ occurs in both $v_t$ and $v_{t'}$. Since $y$ is the only entry of the second column of $t$, it must belong to the first row of $F$. Similarly, since $x$ is
the only entry of the second column of $t'$, it must also belong to the first row of $F$. Consequently, the entries of $X$ must occupy the remaining $m-\ell$ rows of $F$, one entry in each row.

Conversely, every arrangement of the entries of $X$ in these $m-\ell$ rows gives a tabloid occurring in both polytabloids. Indeed, if $g$ is the corresponding permutation of $X$, extended by fixing all the other entries, then
$$
 g\in C_t\cap C_{t'}
 \qquad\text{and}\qquad
 \{gt\}=\{gt'\}.
$$
Moreover, the coefficient of this tabloid in both $v_t$ and $v_{t'}$ is $\operatorname{sgn}(g)$. Thus each common tabloid contributes $ \operatorname{sgn}(g)^2=1$ to the inner product. Since there are exactly $(m-\ell)!$ permutations of $X$, we obtain again $ \langle  v_t,v_{t'}\rangle=(m-\ell)!$.

In fact, this computation determines $d_\lambda$ exactly. Since the part $1$ occurs $m-\ell$ times in $\lambda$, James' lower bound in Lemma~\ref{rev} gives $ (m-\ell)!\mid d_\lambda$. On the other hand, by the definition of $d_\lambda$,
$$
 d_\lambda\mid\langle v_t,v_{t'}\rangle=(m-\ell)!.
$$
Therefore $ d_\lambda=(m-\ell)!$.

We next compute $H_\lambda$. The hook of the box $(1,1)$ contains all the boxes of the diagram, so its length is $m$. The remaining boxes of the first row have hook lengths
$$
 \ell-1,\ell-2,\ldots,2,1,
$$
since there are no boxes below any of them. Similarly, the remaining boxes of the first column have hook lengths
$$
 m-\ell,m-\ell-1,\ldots,2,1,
$$
since there are no boxes to their right. These are all the boxes of the diagram. Hence
$$
 H_\lambda=m(\ell-1)!(m-\ell)!.
$$
Also, by the definition of $R_\lambda$,
$$
 R_\lambda=\ell!(1!)^{m-\ell}=\ell!.
$$
It follows that
$$
 z_\lambda
 =\frac{R_\lambda d_\lambda}{H_\lambda}
 =\frac{\ell!(m-\ell)!}{m(\ell-1)!(m-\ell)!}
 =\frac{\ell}{m}.
$$
Since $2\le\ell<m$, we have
$$
 0<z_\lambda<1.
$$
In particular, $z_\lambda$ is not an integer, or equivalently, $q_\lambda\nmid d_\lambda$. By Theorem~\ref{mainarith}, the critical orbital subspace and consequently the full symmetry class $V_{\chi^\lambda}(S_m)$ admit no orthogonal $*$-basis.

A more precise result for hook partitions was obtained by Torres and Silva~\cite{ts12}. They determined the maximum number of mutually orthogonal tensors in the critical orbital set in terms of binary constant-weight codes. We recall their result in the next proposition, but before that we review an example.

Suppose that $\ell=2$. Recall that the \emph{weight} of a binary sequence is the number of its entries equal to one, and the \emph{Hamming distance} between two binary sequences of the same length is the number of positions at which they differ.

A binary sequence of length $m$ and weight two has exactly two entries equal to one. We may therefore identify such a sequence with the pair
$\{i,j\}$ of positions occupied by these two entries. For instance,
$$
 (0,1,0,0,1,0)\longleftrightarrow\{2,5\}.
$$
Hence, if $B$ and $E$ are two distinct pairs and $x_B$ and $x_E$ are their corresponding binary sequences, then the Hamming distance is
$$
 d_H(x_B,x_E)=
 \begin{cases}
  2,&\text{if }|B\cap E|=1,\\
  4,&\text{if }B\cap E=\varnothing.
 \end{cases}
$$

Let $A(m,d,\ell)$ denote the maximum cardinality of a set $\mathcal C$ of binary sequences of length $m$ satisfying the following two conditions.
\begin{enumerate}
 \item Every member of $\mathcal C$ has weight $\ell$.
 \item For every two distinct members $x,y\in\mathcal C$,
 we have $d_H(x,y)\ge d$.
\end{enumerate}
Such a set $\mathcal C$ is called a \emph{binary constant-weight code}. For example, let us compute $A(m,4,2)$. To this end, we only need to determine how many mutually disjoint pairs can be chosen from
$\{1,\ldots,m\}$.

Suppose that we have chosen $k$ such pairs. Since they contain altogether $2k$ distinct elements, we have $2k\le m$, and hence $k\le\lfloor m/2\rfloor$. Conversely, putting $k=\lfloor m/2\rfloor$, the pairs
$$
 \{1,2\},\{3,4\},\ldots,\{2k-1,2k\}
$$
are mutually disjoint. Therefore,
$$
 A(m,4,2)=\left\lfloor\frac m2\right\rfloor.
$$

\begin{prop}[Torres and Silva {\cite{ts12}}]
Let $\lambda=(\ell,1^{m-\ell})$, where $2\le \ell<m$, and let $\alpha$ have multiplicity partition $\lambda$. Denote by $t_\alpha$ the maximum number of mutually orthogonal tensors in the critical orbital set $\{e_\beta^*:\beta\in O_\alpha\}$. Then
$$
  t_\alpha=A(m,4,\ell)
  \le \frac{1}{\ell}\binom{m}{\ell-1}
  <\binom{m-1}{\ell-1}
  =\dim V_\alpha^*.
$$
In particular, $V_\alpha^*$ has no orthogonal $*$-basis.
\end{prop}

\begin{proof}
Put $r=m-\ell$, so that $\lambda=(\ell,1^r)$. Recall from Section~\ref{sec:orb} that the map
$$
 \Phi_\alpha:M^\lambda_{\mathbb C}\longrightarrow W_\alpha
$$
is a unitary $S_m$-isomorphism which commutes with the corresponding symmetrizers. Thus, instead of computing the inner products of the symmetrized tensors $e_\beta^*$, $\beta\in O_\alpha$, we may compute the inner products of the corresponding symmetrized tabloids.

For simplicity, put $\chi=\chi^\lambda$ and denote by $P$ the symmetrizer $S_\chi$ acting on $M^\lambda_{\mathbb C}$. Since $K_{\lambda\lambda}=1$, Young's rule shows that $M^\lambda_{\mathbb C}$ contains exactly one irreducible summand affording the character $\chi^\lambda$, namely
$S^\lambda_{\mathbb C}$. Hence $P$ is the orthogonal projection of $M^\lambda_{\mathbb C}$ onto $S^\lambda_{\mathbb C}$.

Let $F$ be a $\lambda$-tabloid. Since $\lambda$ is a hook, we may write
$$
 F=(B,\{c_1\},\ldots,\{c_r\}),
$$
where $B$ is the set of entries in the first row of $F$. Thus
$$
 |B|=\ell,\qquad
 \{c_1,\ldots,c_r\}=\{1,\ldots,m\}\setminus B.
$$
For every $b\in B$, let $t_b$ be a tableau representing $F$ whose entry in the box $(1,1)$ is $b$. In other words, the first column of $t_b$, from top to bottom, consists of
$$
 b,c_1,\ldots,c_r,
$$
and the remaining boxes of the first row are filled with the elements of $B\setminus\{b\}$ in any order.

Observe that $v_{t_b}$ does not depend on the order of these remaining entries. Indeed, changing their order changes neither the tabloid $\{t_b\}=F$ nor the column stabilizer $C_{t_b}$. For example, suppose that $\lambda=(3,1,1)$ and
$$
 F=(\{1,2,3\},\{4\},\{5\}).
$$
Then we may take
$$
 t_1=
 \begin{array}{|c|c|c|}\hline
 1&2&3\\\hline
 4&\multicolumn{2}{c}{}\\\cline{1-1}
 5&\multicolumn{2}{c}{}\\\cline{1-1}
 \end{array},
 \qquad
 t_2=
 \begin{array}{|c|c|c|}\hline
 2&1&3\\\hline
 4&\multicolumn{2}{c}{}\\\cline{1-1}
 5&\multicolumn{2}{c}{}\\\cline{1-1}
 \end{array},
 \qquad
 t_3=
 \begin{array}{|c|c|c|}\hline
 3&1&2\\\hline
 4&\multicolumn{2}{c}{}\\\cline{1-1}
 5&\multicolumn{2}{c}{}\\\cline{1-1}
 \end{array}.
$$

We claim that
\begin{equation}\label{eq:hook-projection}
 P(F)=\frac{1}{m\,r!}\sum_{b\in B}v_{t_b}.
\end{equation}
To prove this identity, define a linear map
$$
 \Theta:M^\lambda_{\mathbb C}
 \longrightarrow S^\lambda_{\mathbb C}
$$
by putting
$$
 \Theta(F)=\sum_{b\in B}v_{t_b}
$$
for every $\lambda$-tabloid $F$ and extending linearly. Since the tabloids form a basis of $M^\lambda_{\mathbb C}$ and each $v_{t_b}$ is independent of the choices made above, the map $\Theta$ is well-defined.

We first show that $\Theta$ is an $S_m$-homomorphism. Let $g\in S_m$. The first row of $gF$ is $gB$, and for each $b\in B$, the tableau $gt_b$ represents $gF$ and has $g(b)$ in its upper-left box. Moreover,
$$
 v_{gt_b}=gv_{t_b}.
$$
It follows that
$$
 \Theta(gF)
 =\sum_{b\in B}v_{gt_b}
 =\sum_{b\in B}gv_{t_b}
 =g\Theta(F).
$$

Since the multiplicity of $S^\lambda_{\mathbb C}$ in $M^\lambda_{\mathbb C}$ is one, Schur's lemma gives
$$
 \dim\operatorname{Hom}_{S_m}
 (M^\lambda_{\mathbb C},S^\lambda_{\mathbb C})=1.
$$
Both $\Theta$ and $P$ belong to this space and $P\ne0$. Consequently, there exists a scalar $c\in\mathbb C$ such that
$$
 \Theta=cP.
$$
It remains to determine $c$.

For every $b\in B$, the coefficient of $F$ in $v_{t_b}$ is one. Indeed, in the expansion
$$
 v_{t_b}=\sum_{g\in C_{t_b}}
             \operatorname{sgn}(g)\{gt_b\},
$$
the identity is the only element of $C_{t_b}$ which preserves the tabloid $F$. Hence
$$
 \langle\Theta(F),F\rangle
 =\sum_{b\in B}\langle v_{t_b},F\rangle
 =|B|=\ell.
$$
On the other hand, since $P$ is an orthogonal projection, we have
$$
 \langle P(F),F\rangle
 =\langle P(F),P(F)\rangle
 =\frac{D}{N},
$$
where
$$
 D=\dim S^\lambda_{\mathbb C}
   =\chi^\lambda(1),
 \qquad
 N=|O_\alpha|.
$$
For this hook, $H_\lambda=m(\ell-1)!\,r!$ and $R_\lambda=\ell!$. Hence
$$
 D=\binom{m-1}{\ell-1},\qquad N=\frac{m!}{\ell!},
 \qquad \frac{D}{N}=\frac{\ell}{m\,r!}.
$$
Since $\Theta=cP$, we obtain
$$
 \ell=\langle\Theta(F),F\rangle
     =c\langle P(F),F\rangle=c\,\frac{\ell}{m\,r!}.
$$
Thus $c=m\,r!$, proving \eqref{eq:hook-projection}.

We now explain how the assertion of the proposition follows from this equality. Let $F$ and $F'$ be two $\lambda$-tabloids with first rows $B$ and $E$, respectively. Since $P$ is an orthogonal projection, we have
$$
 \langle P(F),P(F')\rangle
 =\langle P(F),F'\rangle
 =\frac{1}{m\,r!}\sum_{b\in B}\langle v_{t_b},F'\rangle .
$$
Each column permutation of $t_b$ fixes the entries of $B\setminus\{b\}$. Hence $F'$ occurs in $v_{t_b}$ only if $B\setminus\{b\}\subseteq E$. Conversely, if this inclusion holds, the unique entry of $E\setminus(B\setminus\{b\})$ must occupy the top box of the first column. The singleton rows of $F'$ determine the remaining entries of that column in order. Thus exactly one column permutation gives $F'$, with coefficient $1$ or $-1$.

If $|B\cap E|\le\ell-2$, no $b$ contributes to the sum. If $|B\cap E|=\ell-1$, only the unique element of $B\setminus E$ contributes. Finally, if $B=E$, every $b$ contributes. In this case the column permutation fixes $b$ and rearranges $c_1,\ldots,c_r$ in the order prescribed by the singleton rows of $F'$. Its sign is independent of $b$, so the $\ell$ terms have the same sign. Consequently,
$$
 \bigl|\langle P(F),P(F')\rangle\bigr|
 =\frac{1}{m\,r!}
 \begin{cases}
  0,& |B\cap E|\le\ell-2,\\
  1,& |B\cap E|=\ell-1,\\
  \ell,& B=E.
 \end{cases}
$$
The above equality shows that
$$
 P(F)\perp P(F')
 \quad\Longleftrightarrow\quad
 |B\cap E|\le\ell-2.
$$
In particular, the orthogonality of the two symmetrized tabloids depends only on their first rows and is independent of the order of the entries in the remaining rows. Suppose that
$$
 P(F^{(1)}),\ldots,P(F^{(k)})
$$
are mutually orthogonal symmetrized tabloids, and denote the first row of $F^{(i)}$ by $B_i$. Then the sets $B_1,\ldots,B_k$ are distinct $\ell$-element subsets of $\{1,\ldots,m\}$ satisfying
$$
 |B_i\cap B_j|\le\ell-2
 \qquad(1\le i<j\le k).
$$

Conversely, suppose that $B_1,\ldots,B_k$ are $\ell$-element subsets satisfying the above condition. For each $i$, construct a $\lambda$-tabloid $F^{(i)}$ by taking $B_i$ as its first row and placing the remaining $m-\ell$ entries in its singleton rows in any order. Then the same equality shows that
$$
 P(F^{(1)}),\ldots,P(F^{(k)})
$$
are mutually orthogonal. Moreover, each of these vectors is non-zero, since
$$
 \|P(F^{(i)})\|^2=\frac{\ell}{m(m-\ell)!}>0.
$$

Since $\Phi_\alpha$ is an isometry and maps the symmetrized tabloids onto the corresponding symmetrized tensors, we conclude that $t_\alpha$ is precisely the maximum number of $\ell$-element subsets of $\{1,\ldots,m\}$ such that any two distinct members have at most $\ell-2$ elements in common.

We now show that this maximum is equal to $A(m,4,\ell)$. For every $\ell$-element subset $B$ of $\{1,\ldots,m\}$, define its characteristic sequence
$$
 x_B=(x_1,\ldots,x_m)
$$
by putting
$$
 x_i=
 \begin{cases}
  1,&i\in B,\\
  0,&i\notin B.
 \end{cases}
$$
Clearly, $x_B$ is a binary sequence of length $m$ and weight $\ell$. Conversely, every binary sequence $x=(x_1,\ldots,x_m)$ of length $m$ and weight $\ell$ is the characteristic sequence of the unique $\ell$-element subset
$$
 B=\{i:x_i=1\}.
$$
Thus the correspondence $B\longmapsto x_B$ is a bijection.

Let $B$ and $E$ be two distinct $\ell$-element subsets of $\{1,\ldots,m\}$. The sequences $x_B$ and $x_E$ differ at position $i$ precisely when $i$ belongs to one of the sets $B$ and $E$ but does not belong to the other. Hence
$$
 \begin{aligned}
 d_H(x_B,x_E)
 &=|B\setminus E|+|E\setminus B|\\
 &=(|B|-|B\cap E|)+(|E|-|B\cap E|)\\
 &=2(\ell-|B\cap E|).
 \end{aligned}
$$
It follows that
$$
 \begin{aligned}
 |B\cap E|\le\ell-2
 &\quad\Longleftrightarrow\quad
 \ell-|B\cap E|\ge2\\
 &\quad\Longleftrightarrow\quad
 d_H(x_B,x_E)\ge4.
 \end{aligned}
$$

Consequently, a family $\mathcal B$ of $\ell$-element subsets satisfying our orthogonality condition corresponds bijectively to a binary constant-weight code
$$
 \mathcal C=\{x_B:B\in\mathcal B\}
$$
of length $m$, weight $\ell$ and minimum distance at least four. Moreover, $|\mathcal B|=|\mathcal C|$. Conversely, every such code gives a family of
$\ell$-element subsets satisfying the orthogonality condition. Taking the maximum cardinality on both sides of this correspondence, we obtain
$$
 t_\alpha=A(m,4,\ell).
$$

Each member of $\mathcal B$ contains exactly $\ell$ subsets of size $\ell-1$. No two distinct members can contain the same such subset, since their intersection has size at most $\ell-2$. Taking a family of maximum size gives
$$
 \ell\,t_\alpha\le\binom{m}{\ell-1}.
$$
Finally,
$$
 \frac{1}{\ell}\binom{m}{\ell-1}
 =\frac{m}{\ell(m-\ell+1)}\binom{m-1}{\ell-1}
 <\binom{m-1}{\ell-1}=\dim V_\alpha^*,
$$
since $\ell(m-\ell+1)-m=(\ell-1)(m-\ell)>0$.
\end{proof}

\paragraph{Rectangular partitions.}
For $\lambda=(a^s)$ the minimum permissible dimension of $V$ is $s$. In that dimension a multiplicity partition $\mu$ with $K_{\lambda\mu}>0$ must be $\lambda$. Indeed $\ell(\mu)\le s$, and all $\mu_1$ entries equal to one in a semi-standard filling of shape $\lambda$ must be in its first row. Hence $\mu_1\le a$. Suppose that a partition of $as$ has at most $s$ parts, each of which is at most $a$. If the number of parts were less than $s$, their sum would be at most $(s-1)a<as$. Hence there must be exactly $s$ parts. Moreover, if any one of these parts were less than $a$, their sum would
again be less than $as$. Consequently, all the parts must be equal to $a$, and the partition is $(a^s)$.

\begin{thm}\label{rectall}
Let $\lambda=(a^s)$ with $a,s\ge2$ and $m=as$. Then $m!\nmid \chi^\lambda(1)(a!)^sd_\lambda$. Consequently $V_{\chi^\lambda}(S_m)$ has no orthogonal $*$-basis for every $n\ge s$.
\end{thm}

\begin{proof}
Consider the row having exactly $i$ rows below it, where $0\le i\le s-1$. In our usual numbering, this is row $s-i$. For each $1\le j\le a$, the box $(s-i,j)$ has exactly $a-j$ boxes to its right and $i$ boxes below it. Including the box itself, its hook length is therefore
$$
 h(s-i,j)=(a-j)+i+1.
$$
Thus, reading this row from left to right, we obtain the hook lengths
$$
 a+i,\ a+i-1,\ \ldots,\ i+2,\ i+1.
$$
Their product is
$$
 \prod_{j=1}^a h(s-i,j)
 =(a+i)(a+i-1)\cdots(i+1)
 =\frac{(a+i)!}{i!}.
$$
On the other hand, the contribution of this row to $R_\lambda$ is $a!$. Hence its contribution to the quotient $H_\lambda/R_\lambda$ is
$$
 \frac{(a+i)!}{i!\,a!}=\binom{a+i}{i}.
$$
Multiplying over all the rows of $\lambda$, we obtain
$$
 \frac{H_\lambda}{R_\lambda}
 =\prod_{i=0}^{s-1}\binom{a+i}{i}
 =\prod_{i=1}^{s-1}\binom{a+i}{i},
$$
where the last equality follows from $\binom{a}{0}=1$.

Since each binomial coefficient in the above product is an integer, we have $R_\lambda\mid H_\lambda$. Consequently, by the definition of $q_\lambda$, we obtain
$$
 q_\lambda
 =\frac{H_\lambda}{\gcd(H_\lambda,R_\lambda)}
 =\frac{H_\lambda}{R_\lambda}
 =\prod_{i=1}^{s-1}\binom{a+i}{i}.
$$

By Theorem~\ref{mainarith}, it suffices to prove that $q_\lambda\nmid d_\lambda$. For this purpose, we shall compare the prime factorizations of these two integers. More precisely, we shall find a prime $p$ such that $ v_p(q_\lambda)>v_p(d_\lambda)$.

We first obtain an upper bound for $v_p(d_\lambda)$ using Theorem~\ref{path}. Since $\lambda=(a^s)$, we have $ \lambda'=(s^a)$.  In the notation of Theorem~\ref{path}, we have
$$
 a_1=a_2=\cdots=s,
 \qquad C_\lambda=(s!)^a.
$$
Let $k$ be a non-negative integer such that $2k\le s$. In Theorem~\ref{path}, take
$$
 k_0=k_a=0,\qquad
 k_1=k_2=\cdots=k_{a-1}=k.
$$
Then
$$
 k_{j-1}+k_j\le 2k\le s=a_j
 \qquad(1\le j\le a).
$$
Hence all the hypotheses of that theorem are satisfied. Applying this theorem, we obtain
\begin{equation}\label{eq:rectpair}
 d_\lambda\mid
 \frac{C_\lambda}
 {\displaystyle\prod_{j=1}^{a-1}\binom{a_j}{k_j}}
 =\frac{(s!)^a}{\ \ \ \ \displaystyle\binom{s}{k}^{a-1}}.
\end{equation}
We shall use this divisibility to obtain two observations about the prime divisors of $d_\lambda$. First, taking $k=0$ in \eqref{eq:rectpair}, we obtain $ d_\lambda\mid(s!)^a$. Therefore, every prime divisor of $d_\lambda$ is at most $s$. In particular,
$$
 v_p(d_\lambda)=0
 \qquad\text{for every prime }p>s.
$$

Next, let $p$ be a prime satisfying
$$
 \left\lceil\frac{s}{2}\right\rceil<p\le s,
$$
and put $ k=\left\lfloor\frac{s}{2}\right\rfloor$. Clearly, $2k\le s$, so we may use \eqref{eq:rectpair} with this choice of $k$. Since $ p\le s<2p$,
the only multiple of $p$ among the integers $1,\ldots,s$ is $p$ itself. Thus $ v_p(s!)=1$. On the other hand,
$$
 k=\left\lfloor\frac{s}{2}\right\rfloor<p,
 \qquad
 s-k=\left\lceil\frac{s}{2}\right\rceil<p.
$$
Hence neither $k!$ nor $(s-k)!$ is divisible by $p$. Consequently,
$$
 \begin{aligned}
 v_p\left(\binom{s}{k}\right)
 &=v_p(s!)-v_p(k!)-v_p((s-k)!)\\
 &=1.
 \end{aligned}
$$
Applying $v_p$ to the divisibility in \eqref{eq:rectpair}, we obtain
$$
 \begin{aligned}
 v_p(d_\lambda)
 &\le av_p(s!)
 -(a-1)v_p\left(\binom{s}{k}\right)\\
 &=a-(a-1)=1.
 \end{aligned}
$$
Summarizing these two observations, we have
\begin{equation}\label{eq:rectval}
 v_p(d_\lambda)\le
 \begin{cases}
  0,&\text{if }p>s,\\
  1,&\text{if }\lceil s/2\rceil<p\le s.
 \end{cases}
\end{equation}

We now turn to the prime divisors of $q_\lambda$. We consider separately the cases $s>a$ and $a\ge s$.\\

Suppose first that $s>a$. Put
$$
 h=\left\lfloor\frac{s+a-1}{2}\right\rfloor.
$$
Since $s\ge3$ and $a\ge2$, we have $h\ge2$. By Bertrand's postulate, there exists a prime $p$ such that $ h<p<2h$. Since $p$ is an integer and
$h=\lfloor(s+a-1)/2\rfloor$, it follows that
$$
 \frac{s+a-1}{2}<p\le s+a-1.
$$
Moreover, since $s\ge a+1$, we have
$$
 \frac{s+a-1}{2}\ge a,
$$
and since $a\ge2$, we also have
$$
 \frac{s+a-1}{2}
 \ge\frac{s+1}{2}
 \ge\left\lceil\frac{s}{2}\right\rceil.
$$
Consequently,
$$
 p>a
 \qquad\text{and}\qquad
 p>\left\lceil\frac{s}{2}\right\rceil.
$$
Recall that $R_\lambda=(a!)^s$. Since $p>a$, we have $p\nmid R_\lambda$, and hence
$$
 v_p(q_\lambda)
 =v_p(H_\lambda)-v_p(R_\lambda)
 =v_p(H_\lambda).
$$
We know  that the largest hook length of $\lambda$ is $a+s-1$, corresponding to the box $(1,1)$. Since
$$
 p>\frac{a+s-1}{2},
$$
we have $ h(i,j)\le a+s-1<2p$ for every box $(i,j)$ of $\lambda$. Consequently, a hook length is divisible by $p$ if and only if it is equal to $p$. Moreover, each such hook contributes exactly one to $v_p(H_\lambda)$. Thus
$$
 v_p(q_\lambda)=v_p(H_\lambda)
 =|\{(i,j)\in\lambda:h(i,j)=p\}|.
$$
Thus, in order to estimate $v_p(q_\lambda)$, it suffices to determine how many hooks of $\lambda$ have length $p$.

For this purpose, consider the columns of the Young diagram of $\lambda$, starting from the rightmost column. The hook lengths in these columns, read from bottom to top, are respectively
$$
 \begin{array}{c|cccc}
 \text{Column from the right}
 &\multicolumn{4}{c}{\text{Hook lengths}}\\ \hline
 1&1&2&\cdots&s\\
 2&2&3&\cdots&s+1\\
 3&3&4&\cdots&s+2\\
 \vdots&\vdots&\vdots&&\vdots\\
 a&a&a+1&\cdots&s+a-1
 \end{array}
$$
Indeed, every box in the $j$th column from the right has exactly $j-1$ boxes to its right. The number of boxes below it varies from $0$ to $s-1$. Hence the hook lengths in this column are precisely
$$
 j,j+1,\ldots,s+j-1.
$$

There are now two possibilities:\\

If $p>s$, then, since $p\le s+a-1$ and $p>a$, the integer $p$ occurs among the hook lengths of the leftmost column, which are
$$
 a,a+1,\ldots,s+a-1.
$$
Therefore $p\mid H_\lambda$, and by \eqref{eq:rectval} we obtain
$$
 v_p(q_\lambda)=v_p(H_\lambda)
 \ge1>0=v_p(d_\lambda).
$$

If $p\le s$, then for every $1\le j\le a$ we have
$$
 j\le a<p\le s\le s+j-1.
$$
Thus $p$ occurs among the hook lengths of every column of $\lambda$. Since there are $a$ columns, at least $a$ hooks have length $p$. Consequently,
$$
 v_p(q_\lambda)=v_p(H_\lambda)\ge a\ge2.
$$
On the other hand, since $\lceil s/2\rceil<p\le s$, \eqref{eq:rectval} gives $v_p(d_\lambda)\le1$. Hence
$$
 v_p(q_\lambda)\ge2>1\ge v_p(d_\lambda).
$$
This completes the proof in the case $s>a$.\\

Suppose now that $a\ge s$. Recall that
$$
 q_\lambda=\prod_{i=1}^{s-1}\binom{a+i}{i}.
$$
Expanding the binomial coefficients, we obtain
$$
 \begin{aligned}
 q_\lambda
 &=\prod_{i=1}^{s-1}
   \frac{(a+1)(a+2)\cdots(a+i)}{i!}\\
 &=\frac{(a+1)^{s-1}(a+2)^{s-2}\cdots
          (a+s-2)^2(a+s-1)}
        {1!\,2!\cdots(s-1)!}.
 \end{aligned}
$$
Indeed, for each $1\le j\le s-1$, the integer $a+j$ occurs in the numerator of $\binom{a+i}{i}$ precisely when $i\ge j$. Since there are $s-j$ such values of $i$, the exponent of the factor $a+j$ in the above product is $s-j$.

Let $p\ge s$ be a prime. None of the integers $1!,2!,\ldots,(s-1)!$ is divisible by $p$. Therefore
$$
 v_p(q_\lambda)
 =\sum_{j=1}^{s-1}(s-j)v_p(a+j).
$$
In particular, if $p\mid a+j$ for some $1\le j\le s-1$, then
\begin{equation}\label{eq:rectlower}
 v_p(q_\lambda)
 \ge(s-j)v_p(a+j)\ge s-j.
\end{equation}

We shall use the following classical theorem of Sylvester and Schur (see \cite{hanson}). Let $a$ and $k$ be positive integers such that $a\ge k\ge2$. Then among the $k$ consecutive integers
$$
 a+1,a+2,\ldots,a+k,
$$
there is at least one integer having a prime divisor greater than $k$. In other words, there exist a prime $p>k$ and an integer $j$, with $1\le j\le k$, such that $ p\mid a+j$.

Suppose first that $s$ is composite. In particular, $s\ge4$. Consider the $s-1$ consecutive integers
$$
 a+1,a+2,\ldots,a+s-1.
$$
Since $a\ge s$, each of these integers is greater than $s-1$. Applying the Sylvester--Schur theorem with $k=s-1$, we obtain a prime $p>s-1$ dividing their product. Thus $ p\mid a+j$ for some $1\le j\le s-1$. Since $s$ is composite, the prime $p$ cannot be equal to $s$. Consequently, $p>s$. By \eqref{eq:rectlower} and \eqref{eq:rectval}, we obtain
$$
 v_p(q_\lambda)\ge s-j\ge1>0=v_p(d_\lambda).
$$

Suppose next that $s\ge5$ is prime. In this case we apply the Sylvester--Schur theorem to the shorter list of $s-2$ consecutive integers
$$
 a+1,a+2,\ldots,a+s-2.
$$
The reason for omitting the last integer $a+s-1$ is that we may obtain the prime $p=s$, in which case we need at least two factors of $p$ in $q_\lambda$. Every integer in the shorter list occurs at least twice in the numerator of the above expression for $q_\lambda$. Since $s-2\ge3$ and each member of this list is greater than $s-2$, the Sylvester--Schur theorem gives a prime $p>s-2$ such that $ p\mid a+j$ for some $1\le j\le s-2$.
As $s\ge5$ is an odd prime, the integer $s-1$ is even and greater than two. Hence $p\ne s-1$, and therefore $p\ge s$.

Now \eqref{eq:rectlower} gives
$$
 v_p(q_\lambda)\ge s-j\ge2.
$$
On the other hand, since $p\ge s$, \eqref{eq:rectval} gives $v_p(d_\lambda)\le1$. Consequently,
$$
 v_p(q_\lambda)\ge2>1\ge v_p(d_\lambda).
$$

It remains to consider $s=2$ and $s=3$. If $s=2$, then
$$
 q_\lambda=\binom{a+1}{1}=a+1\ge3.
$$
Taking $k=1$ in \eqref{eq:rectpair}, we obtain
$$
 d_\lambda\mid
 \frac{(2!)^a}{\ \ \ \binom21^{a-1}}
 =\frac{2^a}{2^{a-1}}=2.
$$
Thus $q_\lambda>d_\lambda$, and hence $q_\lambda\nmid d_\lambda$.

Finally, suppose that $s=3$. In this case
$$
 q_\lambda
 =\binom{a+1}{1}\binom{a+2}{2}
 =\frac{(a+1)^2(a+2)}{2}.
$$
Taking $k=1$ in \eqref{eq:rectpair}, we obtain
$$
 d_\lambda\mid
 \frac{(3!)^a}{\ \ \ \binom31^{a-1}}
 =\frac{6^a}{3^{a-1}}
 =3\cdot2^a.
$$
Consequently, every odd divisor of $d_\lambda$ is either $1$ or $3$. If $a$ is even, then $a+1$ is odd and $a+2$ is even. Hence
$$
 q_\lambda=(a+1)^2\frac{a+2}{2},
$$
so $(a+1)^2$ is an odd divisor of $q_\lambda$. Since $(a+1)^2\ge9$, it cannot divide $d_\lambda$. If $a$ is odd, then $a+1$ is even and $a+2$ is odd. Hence
$$
 q_\lambda=\frac{(a+1)^2}{2}(a+2),
$$
so $a+2$ is an odd divisor of $q_\lambda$. Since $a\ge3$, we have $a+2\ge5$, and again this integer cannot divide $d_\lambda$.

Thus in both cases $q_\lambda\nmid d_\lambda$. We have proved that $q_\lambda\nmid d_\lambda$ for every rectangular partition $\lambda=(a^s)$
with $a,s\ge2$. Equivalently,
$$
 H_\lambda\nmid R_\lambda d_\lambda.
$$
Since $H_\lambda=m!/\chi^\lambda(1)$ and $R_\lambda=(a!)^s$, this is equivalent to
$$
 m!\nmid\chi^\lambda(1)(a!)^sd_\lambda.
$$
The assertion now follows from Theorem~\ref{mainarith}.
\end{proof}

\paragraph{Three rows.}
We now consider partitions with exactly three rows. By Corollary~\ref{Cor-distinct}, the problem is already settled when all parts greater than one are distinct. Moreover, the case where all three parts are equal follows from Theorem~\ref{rectall}. Thus it remains to consider partitions in which exactly two parts are equal and their common value is greater than one.

\begin{thm}\label{three-rows}
Let $\lambda=(a,b,c)$ be a partition of $m$, where $a\ge b\ge c\ge1$ and $\chi^\lambda(1)>1$. Then
$$
 q_\lambda\nmid d_\lambda.
$$
Consequently, the critical orbital subspace and the full symmetry class $V_{\chi^\lambda}(S_m)$ admit no orthogonal $*$-basis for every $n\ge3$.
\end{thm}

\begin{proof}
In view of the preceding observations, we may assume that one of the following two conditions holds:
$$
 a=b>c\ge1
 \qquad\text{or}\qquad
 a>b=c\ge2.
$$
In either case, $b\ge2$ and $b$ is the unique part of $\lambda$ which occurs twice.

Recall that $m_r$ denotes the multiplicity of the part $r$ in $\lambda$. Thus
$$
 m_b=2,\qquad m_r\le1\quad(r\ne b).
$$
Consequently, $ \prod_r m_r!=2$ and
$$
 A_\lambda=\prod_r(m_r!)^r=(2!)^b=2^b.
$$
Applying James' bounds in Lemma~\ref{rev}, we obtain $ 2\mid d_\lambda\mid 2^b$. In particular,
$$
 d_\lambda=2^e
 \qquad\text{for some }1\le e\le b.
$$
We shall use this observation throughout the proof.

Since $\lambda$ is not rectangular, we have $a>c$. We consider separately the cases $a-c\ge2$ and $a-c=1$.\\

Suppose first that $a-c\ge2$. We claim that $d_\lambda=2$. To prove this, recall that $v_2(d_\lambda)$ is the $2$-Schaper number of $\lambda$. By Fayers' criterion \cite[Theorem~3.8]{fayers}, also stated in \cite[Theorem~2.5]{jm}, this number is at least two if and only if at least one of the following conditions holds:
\begin{enumerate}
 \item There are two disjoint pairs of consecutive  rows of equal lengths.
 \item There exist three consecutive rows, of lengths  $\lambda_i,\lambda_{i+1},\lambda_{i+2}$, such that
 $$
  \lambda_i-\lambda_{i+2}\le1
  \qquad\text{and}\qquad
  \lambda_{i+1}\ge2.
 $$
\end{enumerate}

The first condition is impossible, since $\lambda$ has only three rows. As for the second condition, the only three consecutive rows of $\lambda$ have
lengths $a,b,c$. Hence this condition would require $a-c\le1$, contrary to our assumption. It follows that $v_2(d_\lambda)<2$. On the other
hand, we have already proved that $d_\lambda=2^e$ with $e\ge1$. Therefore $e=1$, and hence $ d_\lambda=2$.

We next show that
$$
 \frac{H_\lambda}{R_\lambda}>2.
$$
Recall that the contribution of row $i$ to the quotient $H_\lambda/R_\lambda$ is
$$
 \frac{\displaystyle\prod_{j=1}^{\lambda_i}h(i,j)}
      {\lambda_i!}
 =
 \prod_{j=1}^{\lambda_i}
 \frac{h(i,j)}{\lambda_i-j+1}.
$$
Since the hook of the box $(i,j)$ contains at least the $\lambda_i-j+1$ boxes from $(i,j)$ to the end of its row, every factor in this product is at
least one.

Now consider the upper of the two rows of equal length $b$. Every box of this row has at least one box below it. Hence the hook lengths in this row,
from left to right, are at least
$$
 b+1,b,\ldots,3,2,
$$
respectively. Consequently, the contribution of this row to $H_\lambda/R_\lambda$ is at least
$$
 \frac{(b+1)b\cdots3\cdot2}{b!}=b+1.
$$
Since the contribution of every other row is at least one, we obtain
$$
 \frac{H_\lambda}{R_\lambda}\ge b+1\ge3.
$$
Combining this inequality with $d_\lambda=2$ gives
$$
 0<z_\lambda
 =\frac{R_\lambda d_\lambda}{H_\lambda}
 =\frac{2}{H_\lambda/R_\lambda}
 \le\frac{2}{b+1}<1.
$$
In particular, $z_\lambda$ is not an integer. Therefore $q_\lambda\nmid d_\lambda$, as required.\\

Suppose now that $a-c=1$. Since $a\ge b\ge c$, we must have either $b=a$ or $b=c$. Thus the two possible shapes are
$$
 \lambda=(a,a,a-1)
 \qquad\text{and}\qquad
 \lambda=(a,a-1,a-1).
$$
If $a=2$, the diagram of $\lambda$ has exactly two columns, and the assertion follows from Theorem~\ref{two-lines}. Hence we may assume that
$a\ge3$. In this case we do not need to determine the exact value of $d_\lambda$. We shall show that $q_\lambda$ has an odd prime divisor. Since $d_\lambda$ is a power of two, this will prove the assertion.

We first compute the hook product for an arbitrary partition $\lambda=(a,b,c)$ with three rows. The hook length of a box in the first row is
$$
 h(1,j)=
 \begin{cases}
  a-j+3,&1\le j\le c,\\
  a-j+2,&c<j\le b,\\
  a-j+1,&b<j\le a.
 \end{cases}
$$
Indeed, the first $c$ boxes have two boxes below them, the next $b-c$ boxes have one box below them, and the remaining $a-b$ boxes have no boxes below
them. It follows from the above formula that the set of hook lengths in the first row is
$$
 \{h(1,j):1\le j\le a\}
 =\{1,2,\ldots,a+2\}
 \setminus\{a-b+1,a-c+2\}.
$$
Indeed, the hook lengths decrease by one as we move from one box to the next along the first row, except when the number of boxes below them decreases. The two missing hook lengths are precisely $a-b+1$ and $a-c+2$. Consequently,
$$
 \prod_{j=1}^{a}h(1,j)
 =\frac{(a+2)!}{(a-b+1)(a-c+2)}.
$$
Similarly, in the second row, the first $c$ boxes have one box below them and the remaining $b-c$ boxes have no boxes below them. Therefore
$$
 h(2,j)=
 \begin{cases}
  b-j+2,&1\le j\le c,\\
  b-j+1,&c<j\le b.
 \end{cases}
$$
The hook lengths in this row are precisely the integers from $1$ to $b+1$, with $b-c+1$ omitted. Consequently,
$$
 \prod_{j=1}^{b}h(2,j)
 =\frac{(b+1)!}{b-c+1}.
$$

Finally, the hook lengths in the third row are $c,c-1,\ldots,1$, and hence
$$
 \prod_{j=1}^{c}h(3,j)=c!.
$$
Multiplying the contributions of the three rows, we obtain
$$
 H_\lambda
 =\frac{(a+2)!(b+1)!c!}
 {(a-b+1)(a-c+2)(b-c+1)}.
$$
Since $R_\lambda=a!b!c!$, it follows that
\begin{equation}\label{eq:three-row-hooks}
 \frac{H_\lambda}{R_\lambda}
 =
 \frac{(a+2)(a+1)(b+1)}
 {(a-b+1)(a-c+2)(b-c+1)}.
\end{equation}

We now use the assumption $a-c=1$. Clearly,
$$
 a-c+2=3.
$$
Moreover, since $b=a$ or $b=c$, we have
$$
 (a-b+1)(b-c+1)
 =
 \begin{cases}
  1\cdot2=2,&\text{if }b=a,\\
  2\cdot1=2,&\text{if }b=c.
 \end{cases}
$$
Thus, in both cases, \eqref{eq:three-row-hooks} reduces to
$$
 \frac{H_\lambda}{R_\lambda}
 =\frac{(a+1)(a+2)(b+1)}{6}.
$$

Recall that $q_\lambda$ is the denominator of $R_\lambda/H_\lambda$ in lowest terms, or equivalently, the numerator of $H_\lambda/R_\lambda$ in lowest
terms. Therefore
$$
 q_\lambda=
 \frac{(a+1)(a+2)(b+1)}
 {\gcd\bigl((a+1)(a+2)(b+1),6\bigr)}.
$$

Since $a+1$ and $a+2$ are consecutive integers, exactly one of them is odd. Denote this odd integer by $u$. As $a\ge3$, we have $u\ge5$.
Moreover,
$$
 u\mid(a+1)(a+2)(b+1).
$$
When we reduce the fraction
$$
 \frac{(a+1)(a+2)(b+1)}{6}
$$
to its lowest terms, the only odd factor that can be cancelled from its numerator is $3$. Consequently,
$$
 \frac{u}{\gcd(u,3)}\mid q_\lambda.
$$
Since $u$ is odd and $u\ge5$, the integer $u/\gcd(u,3)$ is odd and greater than one. Thus $q_\lambda$ has an odd prime divisor.

On the other hand, we have already proved that $d_\lambda=2^e$ for some positive integer $e$. It follows that
$$
 q_\lambda\nmid d_\lambda.
$$

We have therefore proved the required non-divisibility in all cases. The assertion about the critical orbital subspace and the full symmetry class now follows from Theorem~\ref{mainarith}.
\end{proof}

The argument used in the first case of the proof of Theorem~\ref{three-rows} can be extended to partitions with an arbitrary number of rows. We obtain the following corollary.

\begin{cor}\label{one-repeated-part}
Let $\lambda=(\lambda_1,\ldots,\lambda_s)$ be a partition of $m$ such that $\chi^\lambda(1)>1$. Suppose that exactly one part $r$ occurs twice and all the other parts occur only once. Suppose further that, if $r\ge2$, neither $r-1$ nor $r+1$ occurs as a part of $\lambda$. Then
$$
 d_\lambda=2
 \qquad\text{and}\qquad
 q_\lambda\nmid d_\lambda.
$$
Consequently, the critical orbital subspace and the full symmetry class $V_{\chi^\lambda}(S_m)$ admit no orthogonal $*$-basis for every $n\ge s$.
\end{cor}

\begin{proof}
By assumption, $m_r=2$ and $m_j\le1$ for every $j\ne r$. Hence James' bounds in Lemma~\ref{rev} give
$$
 2\mid d_\lambda\mid 2^r.
$$
Thus $d_\lambda=2^e$ for some integer $e$ satisfying $1\le e\le r$.

If $r=1$, the above divisibilities immediately give $d_\lambda=2$. Suppose therefore that $r\ge2$. We show that neither of the two conditions of
Fayers' criterion, recalled in the proof of Theorem~\ref{three-rows}, is satisfied.

Since $r$ is the only repeated part and occurs exactly twice, there cannot be two disjoint pairs of consecutive rows of equal lengths. Suppose that there exist three consecutive rows such that
$$
 \lambda_j-\lambda_{j+2}\le1
 \qquad\text{and}\qquad
 \lambda_{j+1}\ge2.
$$
Since
$$
 \lambda_j\ge\lambda_{j+1}\ge\lambda_{j+2},
$$
these three parts can have at most two distinct values. Consequently, at least two of them must be equal. By our assumption, their common value must be $r$. Moreover, since $r$ occurs exactly twice, the three parts cannot all be equal. We must therefore have either
$$
 (\lambda_j,\lambda_{j+1},\lambda_{j+2})
 =(r+1,r,r)
$$
or
$$
 (\lambda_j,\lambda_{j+1},\lambda_{j+2})
 =(r,r,r-1).
$$
Both possibilities contradict our assumption that neither $r+1$ nor $r-1$ occurs as a part of $\lambda$.

Thus neither condition of Fayers' criterion is satisfied. It follows that $v_2(d_\lambda)<2$. Since $d_\lambda=2^e$ with $e\ge1$, we conclude that
$$
 d_\lambda=2.
$$
It remains to show that
$$
 \frac{H_\lambda}{R_\lambda}>2.
$$
Recall that
$$
 H_\lambda=\prod_{(i,j)\in\lambda}h(i,j)
$$
and
$$
 R_\lambda
 =\prod_{i=1}^s\lambda_i!
 =\prod_{(i,j)\in\lambda}(\lambda_i-j+1).
$$
Consequently,
$$
 \frac{H_\lambda}{R_\lambda}
 =\prod_{(i,j)\in\lambda}
 \frac{h(i,j)}{\lambda_i-j+1}.
$$
Since every hook contains its horizontal part, each factor in this product is at least one.

Let $\lambda_k=\lambda_{k+1}=r$ be the two equal parts of $\lambda$. Consider the box $(k,r)$, which is the last box of row $k$. There is no box
to its right and there is exactly one box below it, namely $(k+1,r)$. Indeed, all rows below row $k+1$ have length strictly less than $r$. Hence
$$
 h(k,r)=2,
$$
and the contribution of this box to the above product is
$$
 \frac{h(k,r)}{\lambda_k-r+1}
 =\frac{2}{1}=2.
$$
Next, consider the box $(1,1)$. Its hook contains all the boxes of the first row and the remaining $s-1$ boxes of the first column. Therefore $ h(1,1)=\lambda_1+s-1$, and its contribution to the product is
$$
 \frac{h(1,1)}{\lambda_1}
 =\frac{\lambda_1+s-1}{\lambda_1}>1.
$$
Observe that the boxes $(k,r)$ and $(1,1)$ are distinct. Indeed, if they were equal, then $k=r=1$ and consequently $\lambda_1=1$, contrary to
$\chi^\lambda(1)>1$. Since all the remaining factors are at least one, we obtain
$$
 \frac{H_\lambda}{R_\lambda}
 \ge 2\frac{\lambda_1+s-1}{\lambda_1}>2.
$$
Recalling that $d_\lambda=2$, we conclude that
$$
 0<z_\lambda
 =\frac{R_\lambda d_\lambda}{H_\lambda}
 =\frac{2}{H_\lambda/R_\lambda}<1.
$$
Thus $z_\lambda$ is not an integer, or equivalently, $q_\lambda\nmid d_\lambda$. The assertion now follows from Theorem~\ref{mainarith}.
\end{proof}

\paragraph{Partitions with a long first row.}
Write $\lambda=(L,\nu)$, where $\nu$ is a non-empty sub-partition and $L\ge w=\nu_1$.
We first record the one-row case of Proposition~\ref{split}.

\begin{prop}\label{long-row}
We have $d_\nu\mid d_{(L,\nu)}$. If $L\ge2w$, then $d_{(L,\nu)}=d_\nu$.
\end{prop}

\begin{proof}
Apply Proposition~\ref{split} with $\tau=(L)$. Since $\tau$ has only one row, its column stabilizer is trivial and there is only one $\tau$-tabloid.
Hence $d_\tau=1$. It follows that
$$
 d_\nu=d_\tau d_\nu\mid d_{(L,\nu)}.
$$
Moreover, since $r=1$, the condition $\tau_r\ge(r+1)\nu_1$ reduces to $L\ge2w$. Under this assumption, Proposition~\ref{split} gives
$$
 d_{(L,\nu)}=d_\tau d_\nu=d_\nu.
$$
\end{proof}

We now fix a non-empty partition $\nu=(\nu_1,\ldots,\nu_s)$ and consider all partitions obtained by adjoining a new first row of length
$L\ge\nu_1$ to the Young diagram of $\nu$. Thus we consider partitions of the form
$$
 \lambda=(L,\nu_1,\ldots,\nu_s).
$$
Our aim is to show that, among the infinitely many possible values of $L$, only finitely many can satisfy the necessary condition $q_\lambda\mid d_\lambda$. Moreover, we shall obtain an explicit arithmetic condition on these possible values of $L$.

\begin{cor}\label{fixed-tail}
Let $\nu=(\nu_1,\ldots,\nu_s)$ be a fixed non-empty partition and put $w=\nu_1$. Write
$$
 z_\nu=\frac{R_\nu d_\nu}{H_\nu}=\frac{u}{v},
$$
where $u$ and $v$ are relatively prime positive integers. Then there are only finitely many integers $L\ge w$ for which
$$
 q_{(L,\nu)}\mid d_{(L,\nu)}.
$$
More precisely, if $L\ge2w$ and the above divisibility holds, then
$$
 L+s\mid u\,s(s+1)\cdots(s+w-1).
$$
Furthermore, if $z_\nu\le1$, then
$$
 q_{(L,\nu)}\nmid d_{(L,\nu)}
$$
for every $L\ge2w$.
\end{cor}

\begin{proof}
Put $\lambda=(L,\nu)$ and suppose first that $L\ge2w$. By Proposition~\ref{long-row}, we have $ d_\lambda=d_\nu$. Moreover, by the definition of $R_\lambda$,
$$
 R_\lambda=L!\nu_1!\cdots\nu_s!=L!R_\nu.
$$
We next determine the relation between $H_\lambda$ and $H_\nu$. Observe that adjoining a new row above the Young diagram of $\nu$ does not change the hook length of any of its boxes. Indeed, the number of boxes to the right of each box and the number of boxes below it remain unchanged. Thus, in order to compute $H_\lambda$, it suffices to multiply $H_\nu$ by the product of the hook lengths in the new first row. Let
$$
 \nu'=(\nu'_1,\ldots,\nu'_w)
$$
be the conjugate partition of $\nu$. For every $1\le j\le w$, the box $(1,j)$ in the Young diagram of $\lambda$ has $L-j$ boxes to its right and
$\nu'_j$ boxes below it. Hence
$$
 h_\lambda(1,j)=L-j+1+\nu'_j.
$$
For $w<j\le L$, there are no boxes below $(1,j)$, and therefore $ h_\lambda(1,j)=L-j+1$. Consequently,
$$
 \begin{aligned}
 H_\lambda
 &=H_\nu\prod_{j=1}^{L}h_\lambda(1,j)\\
 &=H_\nu
   \prod_{j=1}^{w}(L-j+1+\nu'_j)
   \prod_{j=w+1}^{L}(L-j+1)\\
 &=H_\nu(L-w)!
   \prod_{j=1}^{w}(L-j+1+\nu'_j).
 \end{aligned}
$$
Combining the above equalities, we obtain
$$
 \begin{aligned}
 z_\lambda
 &=\frac{R_\lambda d_\lambda}{H_\lambda}\\
 &=\frac{L!R_\nu d_\nu}
 {H_\nu(L-w)!\displaystyle
  \prod_{j=1}^{w}(L-j+1+\nu'_j)}\\
 &=\frac{R_\nu d_\nu}{H_\nu}
   \prod_{j=1}^{w}
   \frac{L-j+1}{L-j+1+\nu'_j}\\
 &=\frac{u}{v}
   \prod_{j=1}^{w}
   \frac{L-j+1}{L-j+1+\nu'_j}.
 \end{aligned}
$$
Here we have used the equality
$$
 \frac{L!}{(L-w)!}
 =L(L-1)\cdots(L-w+1).
$$
Suppose now that $q_\lambda\mid d_\lambda$. Equivalently, $z_\lambda$ is an integer. It follows from the above expression for $z_\lambda$ that
$$
 v\prod_{j=1}^{w}(L-j+1+\nu'_j)
 \ \biggm|\
 u\prod_{j=1}^{w}(L-j+1).
$$
Since $\nu$ has exactly $s$ rows, the first column of its Young diagram has height $\nu'_1=s$. Hence the factor corresponding to $j=1$ in the
product on the left hand side is $ L-1+1+\nu'_1=L+s$. In particular,
$$
 L+s\mid uL(L-1)\cdots(L-w+1).
$$
We now show that this divisibility gives a bound for $L$ which depends only on $\nu$. Since
$$
 L\equiv-s\pmod{L+s},
$$
we have, for every $1\le j\le w$,
$$
 L-j+1\equiv-(s+j-1)\pmod{L+s}.
$$
Multiplying these congruences, we obtain
$$
 \begin{aligned}
 &uL(L-1)\cdots(L-w+1)\\
 &\qquad\equiv
 (-1)^w u\,s(s+1)\cdots(s+w-1)
 \pmod{L+s}.
 \end{aligned}
$$
The left hand side is divisible by $L+s$. Therefore
$$
 L+s\mid u\,s(s+1)\cdots(s+w-1).
$$
Since $\nu$ is fixed, the integers $u$, $s$ and $w$ are fixed. Thus the positive integer
$$
 u\,s(s+1)\cdots(s+w-1)
$$
has only finitely many positive divisors. Consequently, there are only finitely many possible values of $L+s$, and hence only finitely many possible values of $L$ with $L\ge2w$ satisfying $q_\lambda\mid d_\lambda$. There are also only finitely many integers in the remaining range $w\le L<2w$. This proves the first assertion.

Finally, suppose that $z_\nu\le1$ and $L\ge2w$. Since $\nu'_j\ge1$ for every $1\le j\le w$, we have
$$
 0<\frac{L-j+1}{L-j+1+\nu'_j}<1.
$$
It follows that
$$
 0<z_\lambda
 =z_\nu\prod_{j=1}^{w}
 \frac{L-j+1}{L-j+1+\nu'_j}
 <z_\nu\le1.
$$
Thus $z_\lambda$ cannot be an integer, and consequently $q_\lambda\nmid d_\lambda$.
\end{proof}

For example, the pairing $144$ above gives $d_\nu R_\nu/H_\nu\le144/280<1$ for $\nu=(3,3,2,2,1)$. Thus the same example excludes every $(L,3,3,2,2,1)$ with $L\ge6$. The scaled gcd is again less than one, so further first rows may be adjoined successively whenever each is at least twice the preceding
first row length.

\paragraph{Varying the first row and the first column.}
In fact, fix all boxes off the first row and first column. Among the non-linear shapes with this fixed diagram, at most finitely many can
pass the critical divisibility test. For an empty diagram the shapes are hooks, already settled above. Otherwise write them as $\lambda=(L,\eta_1,\ldots,\eta_t,1^b)$, where $t\ge1$, the fixed parts $\eta_i$ are at least two, and $L\ge\eta_1$. Put
$M=A_\eta(t+1)^{\eta_1}$. James' bound gives $d_\lambda\le b!M$. Indeed the extra first row either has a new size or increases the multiplicity of the part $\eta_1$ from $h$ to $h+1$, multiplying $A_\eta$ by $(h+1)^{\eta_1}$. The singleton rows contribute $b!$. In $H_\lambda/R_\lambda$ these same singleton rows contribute $b!$, and the hook at $(2,1)$ divided by its horizontal length is at least $(\eta_1+b)/\eta_1$. Every other ratio is at least one. A shape passing the test must satisfy $H_\lambda/R_\lambda\le d_\lambda$, so $b\le\eta_1(M-1)$. Only finitely many tails $(\eta_1,\ldots,\eta_t,1^b)$ remain. Corollary~\ref{fixed-tail} applies to each of them.

\paragraph{Several equal rows above a fixed diagram.}
For example, take $\tau=(L,L)$, $\nu=(a,a)$ and $L\ge3a$, $a\ge2$. For any two equal rows of length $c$ the gcd is two. James' lower bound gives the factor two, and shifting the first row cyclically gives pairing two. The computation in Theorem~\ref{two-lines} gives $H_{(c,c)}/R_{(c,c)}=c+1$. Thus
$$
 d_{(L,L,a,a)}=4,\qquad z_{(L,L,a,a)}<
 \frac4{(L+1)(a+1)}<1.
$$

To treat $r$ equal rows of length $L$ above a fixed diagram, we need an upper bound for $d_{(L^r)}$ which is independent of $L$. Later, in the proof of Theorem~\ref{fixedheight}, we shall need a bound for $d_\eta$ when only the number of rows of $\eta$ is fixed. For $r\ge1$ put
$$
 b_r=\prod_{i=1}^{r-1}\frac{(2i)!}{i!},
 \qquad
 B_r=\prod_{h=1}^r b_h
     =\prod_{i=1}^{r-1}\left(\frac{(2i)!}{i!}\right)^{r-i},
$$
where an empty product is one. Theorem~\ref{thm:gram-bound} in Appendix~\ref{app:gram} gives both bounds in the following form.
\begin{equation}\label{eq:height-bound}
 d_{(L^r)}\mid b_r\quad(L\ge1),
 \qquad
 d_\eta\mid B_r\quad\text{if }\ell(\eta)\le r.
\end{equation}
For example, $b_3=24$ and $B_3=48$. Thus $d_{(L,L,L)}$ divides $24$ for every $L$, and $d_\eta$ divides $48$ for every partition with at most three rows.

\begin{cor}\label{top-rectangle}
Let $\nu$ be a non-empty partition and let $r\ge2$ be an integer. Suppose that $\lambda=(L^r,\nu)$, where
$$
 L\ge(r+1)\nu_1
 \qquad\text{and}\qquad
 L+1\ge b_r z_\nu.
$$
Then the critical orbital subspace corresponding to $\lambda$ admits no orthogonal $*$-basis. In particular, for fixed $\nu$ and $r\ge2$, this conclusion holds for all sufficiently large values of $L$.
\end{cor}

\begin{proof}
Put $\tau=(L^r)$. In the row of $\tau$ with $i$ rows below it, the hook lengths, from left to right, are $L+i,L+i-1,\ldots,1+i$. Their product is $(L+i)!/i!$, whereas the contribution of that row to $R_\tau$ is $L!$. Hence
$$
 \frac{H_\tau}{R_\tau}
 =\prod_{i=0}^{r-1}\frac{(L+i)!}{i!\,L!}
 =\prod_{i=0}^{r-1}\binom{L+i}{i}\ge L+1.
$$
Indeed, the factor for $i=1$ occurs since $r\ge2$, and every other factor is at least one. By the rectangular case of \eqref{eq:height-bound}, $d_\tau\le b_r$. Thus the second hypothesis gives
$$
 z_\tau z_\nu
 =\frac{d_\tau}{H_\tau/R_\tau}\,z_\nu
 \le\frac{b_r z_\nu}{L+1}\le1.
$$
Since $\tau_r=L\ge(r+1)\nu_1$, Proposition~\ref{split} implies that
$$
 0<z_\lambda<z_\tau z_\nu\le1.
$$
It follows that
$$
 z_\lambda=\frac{R_\lambda d_\lambda}{H_\lambda}
 \notin\mathbb Z,
$$
or equivalently, $q_\lambda\nmid d_\lambda$. The assertion now follows from Theorem~\ref{mainarith}.

Finally, since $\nu$ and $r$ are fixed, both $(r+1)\nu_1$ and $b_r z_\nu$ are constants independent of $L$. Hence both hypotheses of the corollary are satisfied for all sufficiently large values of $L$.
\end{proof}

\paragraph{The hooks in the first column.}
We fix the number $w\ge2$ of columns and allow the number $s\ge2$ of rows to vary. Our aim is to give an explicit upper bound for $s$ under the assumption that the critical orbital subspace admits an orthogonal $*$-basis. By Theorem~\ref{mainarith}, it suffices to obtain such a bound under the necessary condition
$$
 q_\lambda\mid d_\lambda
 \quad\Longleftrightarrow\quad
 H_\lambda\mid R_\lambda d_\lambda.
$$
Write $\lambda=(\lambda_1,\ldots,\lambda_s)$ and $\lambda'=(a_1,\ldots,a_w)$, so $a_1=s$ and $\lambda_1=w$. Put
$$
 x=a_2=\bigl|\{i:\lambda_i\ge2\}\bigr|.
$$
Thus the first $x$ rows meet the second column and the remaining $s-x$ rows have length one. Since $w\ge2$, we have $1\le x\le s$. The hook at $(i,1)$ consists of the $\lambda_i$ boxes in row $i$ and the $s-i$ boxes below $(i,1)$. Its length is $ h(i,1)=\lambda_i+s-i$. In particular, for $1\le i<s$,
$$
 h(i,1)-h(i+1,1)=1+\lambda_i-\lambda_{i+1}.
$$
Thus equal consecutive parts give consecutive hook lengths in the first column. For fixed $w$, at least $\lceil s/w\rceil$ rows have the same length, since there are only $w$ possible row lengths. These rows occur consecutively.

We shall use the same observation in every column. Whenever two successive rows have different lengths, the difference of their lengths tells us exactly how many integers are missing between the two corresponding hook lengths. This allows us to compare the products $C_\lambda$ and $H_\lambda$.

\begin{lem}\label{column-gaps}
For $1\le j\le w$, let $E_j$ be the set of integers in $\{1,\ldots,a_j\}$ which do not occur as hook lengths in column $j$. Put
$$
 G_j=\prod_{c\in E_j}c,\qquad G=\prod_{j=1}^w G_j,
$$
where an empty product is one. Then
$$
 C_\lambda\mid G H_\lambda
 \qquad\text{and}\qquad
 G\le s^{\binom{w}{2}}.
$$
\end{lem}

\begin{proof}
Fix $j$. For $1\le i\le a_j$ we have
$$
 h(i,j)=\lambda_i-j+a_j-i+1.
$$
As in the first column, the difference between two successive hook lengths is $1+\lambda_i-\lambda_{i+1}\ge1$. Hence the $a_j$ hook lengths in column $j$ are distinct positive integers, and the largest is $h(1,j)=a_j+w-j$. It follows that exactly $(a_j+w-j)-a_j=w-j$ integers in $\{1,\ldots,a_j+w-j\}$ do not occur in column $j$. Only those missing integers that are at most $a_j$ belong to $E_j$. Hence
$$
 |E_j|\le w-j,\qquad G_j\le a_j^{w-j}\le s^{w-j}.
$$
Multiplying over all columns gives
$$
 G\le s^{\sum_{j=1}^w(w-j)}=s^{\binom{w}{2}}.
$$

Let $H_j=\prod_{i=1}^{a_j}h(i,j)$. In the product $G_jH_j$ each integer from $1$ to $a_j$ occurs as a factor. Indeed, it occurs either among the hook lengths in column $j$ or in $E_j$. After collecting these factors we have
$$
 G_jH_j=a_j!\prod_{\substack{1\le i\le a_j\\h(i,j)>a_j}}h(i,j).
$$
Thus $a_j!\mid G_jH_j$. Multiplying over $j$ gives $C_\lambda\mid G H_\lambda$.
\end{proof}

\begin{ex}
Take $\lambda=(4,4,2,1)$. Its conjugate is $\lambda'=(4,3,2,2)$. Writing the hook length in each box, we obtain
$$
 \begin{array}{|c|c|c|c|}\hline
 7&5&3&2\\ \hline
 6&4&2&1\\ \hline
 3&1\\ \cline{1-2}
 1\\ \cline{1-1}
 \end{array}
$$
In the first column the hook lengths are $7,6,3,1$. Of the integers $1,2,3,4$, only $2$ and $4$ are missing. In the second column the hook lengths are $5,4,1$, so $2$ and $3$ are missing from $1,2,3$. Proceeding in the same way in the other two columns, we obtain
$$
 E_1=\{2,4\},\quad E_2=\{2,3\},\quad
 E_3=\{1\},\quad E_4=\varnothing.
$$
Thus $G=(2\cdot4)(2\cdot3)\cdot1\cdot1=48$. Here $C_\lambda=4!\,3!\,2!\,2!=576$ and $H_\lambda=30240$. In particular, $H_\lambda/C_\lambda=105/2$, whereas $G H_\lambda/C_\lambda=2520$ is an integer.
\end{ex}

\paragraph{A fixed number of columns.}
We now apply Theorem~\ref{path} to the first two columns. Their heights are $s$ and $x$, so we may interchange their entries in any $k$ common rows, where $0\le k\le x$. The resulting binomial coefficient $\binom{s}{k}$ will give the required bound on $s$. We write $\pi(w)$ for the number of primes at most $w$ and put $ D_w=\binom{w}{2}+\pi(w)$.

\begin{lem}\label{column-binomial}
Suppose that $q_\lambda\mid d_\lambda$. Then, for every integer $k$ with $0\le k\le x$, we have
\begin{equation}\label{eq:column-binomial}
 \binom{s}{k}\mid R_\lambda G
 \qquad\text{and}\qquad
 \binom{s}{k}\le s^{D_w},
\end{equation}
where $G$ is defined in Lemma~\ref{column-gaps}. Moreover,
\begin{equation}\label{eq:second-column}
 s\le w!\,x.
\end{equation}
\end{lem}

\begin{proof}
Set $k_1=k$ and $k_j=0$ for all other indices, including $0$ and $w$. The sums $k_{j-1}+k_j$ are $k$ for $j=1,2$ and zero for $j>2$. Since $k\le x=a_2\le a_1=s$, the hypotheses of Theorem~\ref{path} hold. Writing $B=\binom{s}{k}$, we obtain
$$
 d_\lambda\mid\frac{C_\lambda}{B}.
$$
By assumption $H_\lambda\mid R_\lambda d_\lambda$. Multiplying by $B$ and using Lemma~\ref{column-gaps}, we obtain
\begin{equation}\label{eq:column-chain}
 B H_\lambda\mid B R_\lambda d_\lambda
 \mid R_\lambda C_\lambda
 \mid R_\lambda G H_\lambda.
\end{equation}
Cancelling $H_\lambda$ from the first and last terms gives $B\mid R_\lambda G$.

We next estimate how much of $B$ can divide $R_\lambda$. Put $g=\gcd(B,R_\lambda)$. Since $B/g$ and $R_\lambda/g$ are relatively prime, the divisibility $B\mid R_\lambda G$ implies $B/g\mid G$. Thus $B\le gG$. We already have a bound for $G$, so it remains to bound $g$.

Every prime divisor of $R_\lambda=\prod_i\lambda_i!$ is at most $w$, since $\lambda_i\le w$ for every $i$. For any prime $p$, counting the multiples of $p,p^2,\ldots$ in the three factorials of $\binom{s}{k}$ gives
$$
 v_p(B)=\sum_{e\ge1}
 \left(
 \left\lfloor\frac{s}{p^e}\right\rfloor
 -\left\lfloor\frac{k}{p^e}\right\rfloor
 -\left\lfloor\frac{s-k}{p^e}\right\rfloor
 \right).
$$
Each summand is either zero or one. Indeed, when $k$ and $s-k$ are divided by $p^e$, the sum of their remainders is less than $2p^e$. The summand is one precisely when this sum is at least $p^e$. Also, all summands with $p^e>s$ vanish. Hence $v_p(B)$ is at most the number of positive powers of $p$ that do not exceed $s$, and so $p^{v_p(B)}\le s$. It follows that
$$
 g=\prod_{\substack{p\le w\\p\ \text{prime}}}p^{v_p(g)}
 \le\prod_{\substack{p\le w\\p\ \text{prime}}}p^{v_p(B)}
 \le s^{\pi(w)}.
$$
Together with Lemma~\ref{column-gaps}, this gives
$$
 B\le gG\le s^{\pi(w)}s^{\binom{w}{2}}=s^{D_w},
$$
as asserted in \eqref{eq:column-binomial}.

Finally, we use the middle term $R_\lambda C_\lambda$ in \eqref{eq:column-chain}. For each box $(i,j)$ we have $h(i,j)\ge a_j-i+1$, since its hook contains the box itself and all boxes below it. Multiplication down column $j$ gives $\prod_{i=1}^{a_j} h(i,j)\ge a_j!$, and hence $H_\lambda\ge C_\lambda$. Consequently,
$$
 \binom{s}{k}\le \frac{R_\lambda C_\lambda}{H_\lambda}
 \le R_\lambda\le (w!)^x.
$$
The last inequality follows because only the first $x$ rows have length greater than one.

For $1\le k\le s$ we have
\begin{equation}\label{eq:binomial-lower}
 \binom{s}{k}=\prod_{i=0}^{k-1}\frac{s-i}{k-i}
 \ge\left(\frac{s}{k}\right)^k.
\end{equation}
Indeed, $k(s-i)-s(k-i)=i(s-k)\ge0$ for every $i$ in the product. Taking $k=x$ in the last two bounds gives
$$
 \left(\frac{s}{x}\right)^x\le\binom{s}{x}\le(w!)^x.
$$
Since $x\ge1$, we obtain $s/x\le w!$, proving \eqref{eq:second-column}.
\end{proof}

The last inequality explains why the rows of length one cause no difficulty. At least $s/w!$ rows have length at least two, so a bound on the height of the second column also bounds the total number of rows.

\begin{thm}\label{fixedwidth}
Let $\lambda\vdash m$ have $s\ge2$ rows and $w\ge2$ columns. Put $D_w=\binom{w}{2}+\pi(w)$. If
$$
 s>\max\{4D_w^2,(2D_w-1)w!\},
$$
then $q_\lambda\nmid d_\lambda$. Consequently, for every $n\ge s$, the critical orbital subspace  admits no orthogonal $*$-basis. In particular, for each fixed $w$, only finitely many such partitions can satisfy $q_\lambda\mid d_\lambda$.
\end{thm}

\begin{proof}
Suppose that $q_\lambda\mid d_\lambda$. We shall prove that the number $s$ of rows of $\lambda$ is bounded by a constant depending only on the number $w$ of columns.

Recall that $x=a_2$ is the number of rows of $\lambda$ having length at least two and  since $w$ is fixed, $D_w$ is also fixed. By Lemma~\ref{column-binomial}, for every integer $k$ satisfying $1\le k\le x$, we have
$$
 \binom{s}{k}\le s^{D_w}.
$$
On the other hand, by \eqref{eq:binomial-lower},
$$
 \binom{s}{k}\ge\left(\frac{s}{k}\right)^k.
$$
Combining these two inequalities, we obtain
$$
 \frac{s^k}{k^k}\le s^{D_w},
$$
and consequently,
$$
 s^{k-D_w}\le k^k.
$$
We use this inequality  when $k>D_w$, since in this case the exponent $k-D_w$ is positive and we obtain
$$
 s\le k^{\frac{k}{k-D_w}}.
$$
Thus, if we can choose an integer $k$ depending only on $w$ such that $ D_w<k\le x$, then we obtain an upper bound for $s$ depending only
on $w$. A convenient choice is $k=2D_w$, since in this case
$$
 \frac{k}{k-D_w}
 =\frac{2D_w}{2D_w-D_w}=2.
$$
However, the applicability of Lemma~\ref{column-binomial} requires $k\le x$. We therefore consider the following two cases.

Suppose first that $x\ge2D_w$. Then we may take $k=2D_w$ in the above inequality. It follows that
$$
 s^{2D_w-D_w}\le(2D_w)^{2D_w},
$$
or equivalently,
$$
 s^{D_w}\le(2D_w)^{2D_w}.
$$
Since $D_w>0$, taking the $D_w$th root of both sides gives
$$
 s\le(2D_w)^2=4D_w^2.
$$

Now suppose that $x<2D_w$. In this case the number of rows having length at least two is already bounded in terms of $w$. However, we must also bound the number of rows of length one. For this purpose, we use \eqref{eq:second-column}, which gives $ s\le w!\,x$. Since $x$ and $2D_w$ are integers, the assumption $x<2D_w$ implies that $x\le2D_w-1$. Therefore $ s\le w!\,x\le(2D_w-1)w!$.

Combining these two cases, we have proved that
$$
 q_\lambda\mid d_\lambda
 \quad\Longrightarrow\quad
 s\le\max\{4D_w^2,(2D_w-1)w!\}.
$$
Consequently, if $ s>\max\{4D_w^2,(2D_w-1)w!\}$, then $q_\lambda\nmid d_\lambda$. By Theorem~\ref{mainarith}, the critical orbital subspace
admits no orthogonal $*$-basis whenever $n\ge s$.

Finally, since every row of $\lambda$ has length at most $w$, we have
$$
 m=\lambda_1+\cdots+\lambda_s\le ws.
$$
Thus every partition satisfying $q_\lambda\mid d_\lambda$ must also satisfy
$$
 m\le w\max\{4D_w^2,(2D_w-1)w!\}.
$$
The right hand side depends only on $w$. Since there are only finitely many partitions of each positive integer, it follows that, for any fixed number of columns $w$, only finitely many partitions can satisfy $q_\lambda\mid d_\lambda$.
\end{proof}

\paragraph{A fixed number of rows.}
We now allow the number of columns to vary. If the critical orbit alone does not give an obstruction, we can use Proposition~\ref{moveone}
with $k=1$. The resulting conditions bound the lengths of the rows successively, starting with the last row. For $\mu\vdash m$ such that $\ell(\mu)\le s$ and $K_{\lambda\mu}>0$, put
$$
 z_{\lambda\mu}=\frac{K_{\lambda\mu}R_\mu d_{\lambda\mu}}{H_\lambda}.
$$
By the hook-length formula, the divisibility in Theorem~\ref{allmu} is equivalent to $z_{\lambda\mu}\in\mathbb Z$. For $\mu=\lambda$
we have $z_{\lambda\lambda}=z_\lambda$. For each $i<s$ such that $\lambda_i-\lambda_{i+1}\ge2$, denote by $\mu^{(i)}$ the partition obtained by decreasing $\lambda_i$ by one and increasing $\lambda_{i+1}$ by one. These are the one-box transfers we shall use.

\begin{prop}\label{onebox}
Suppose that $z_\lambda$ and all the numbers $z_{\lambda,\mu^{(i)}}$ are integers. For each consecutive pair $a=\lambda_i$, $b=\lambda_{i+1}$ with $a-b\ge2$ we have
$$
 a\mid z_\lambda b(b+1).
$$
In particular $\lambda_i\le z_\lambda\lambda_{i+1}(\lambda_{i+1}+1)$ for every $1\le i<s$.
\end{prop}

\begin{proof}
Recall that
$$
 z_\lambda=\frac{R_\lambda d_\lambda}{H_\lambda}.
$$
Since $R_\lambda$, $d_\lambda$ and $H_\lambda$ are positive integers and, by assumption, $z_\lambda$ is an integer, we have $z_\lambda\ge1$.
Fix an integer $i$ with $1\le i<s$ and put
$$
 a=\lambda_i,\qquad b=\lambda_{i+1}.
$$
Suppose first that $a-b\ge2$. Let $\mu=\mu^{(i)}$ be the partition obtained from $\lambda$ by replacing the two consecutive parts $a$ and $b$ by $a-1$ and $b+1$, respectively. Thus
$$
 \mu=(\lambda_1,\ldots,\lambda_{i-1},
 a-1,b+1,\lambda_{i+2},\ldots,\lambda_s).
$$
Notice that $a-b\ge2$ implies $a-1\ge b+1$, so that $\mu$ is indeed a partition of $m$ having exactly $s$ parts.
We apply Proposition~\ref{moveone} with $k=1$. Since $2k=2\le a-b$, all the hypotheses of that proposition are satisfied, and we obtain
$$
 K_{\lambda\mu}=1,\qquad
 d_{\lambda\mu}\mid(a-b)d_\lambda.
$$
Consequently, there exists a positive integer $c$ such that
$$
 (a-b)d_\lambda=c\,d_{\lambda\mu}.
$$
By assumption, $z_{\lambda\mu}$ is an integer. Since $K_{\lambda\mu}=1$, we have
$$
 z_{\lambda\mu}
 =\frac{R_\mu d_{\lambda\mu}}{H_\lambda}
 \in\mathbb Z.
$$
Multiplying this integer by $c$, we conclude that
$$
 c\,z_{\lambda\mu}
 =\frac{R_\mu(a-b)d_\lambda}{H_\lambda}
 \in\mathbb Z.
$$
We now express this last number in terms of $z_\lambda$. Recall that
$$
 R_\lambda=\lambda_1!\cdots\lambda_s!,
 \qquad
 R_\mu=\mu_1!\cdots\mu_s!.
$$
Since $\lambda$ and $\mu$ differ only in their $i$th and $(i+1)$st parts, cancellation of the common factors gives
$$
 \frac{R_\mu}{R_\lambda}
 =\frac{(a-1)!(b+1)!}{a!b!}
 =\frac{b+1}{a}.
$$
Therefore
$$
\begin{aligned}
 c\,z_{\lambda\mu}
 &=\frac{R_\mu(a-b)d_\lambda}{H_\lambda}\\
 &=\frac{R_\lambda d_\lambda}{H_\lambda}
   \frac{R_\mu}{R_\lambda}(a-b)\\
 &=z_\lambda\frac{(a-b)(b+1)}{a}\\
 &=z_\lambda(b+1)
   -\frac{z_\lambda b(b+1)}{a}.
\end{aligned}
$$
It follows that
$$
 \frac{z_\lambda b(b+1)}{a}
 =z_\lambda(b+1)-c\,z_{\lambda\mu}
 \in\mathbb Z,
$$
because both terms on the right hand side are integers. This proves that
$$
 a\mid z_\lambda b(b+1).
$$
Since all the integers involved are positive, we also obtain
$$
 a\le z_\lambda b(b+1).
$$

It remains to prove this inequality when $a-b\le1$. In this case, since $a\ge b$, we have either $a=b$ or $a=b+1$. Hence, using $b\ge1$ and $z_\lambda\ge1$, we obtain
$$
 a\le b+1\le b(b+1)\le z_\lambda b(b+1).
$$
Thus the inequality holds in both cases. Finally, replacing $a$ and $b$ by $\lambda_i$ and $\lambda_{i+1}$, respectively, we obtain
$$
 \lambda_i\le
 z_\lambda\lambda_{i+1}(\lambda_{i+1}+1)
 \qquad(1\le i<s).
$$
\end{proof}

The last inequality in Proposition~\ref{onebox} allows us to obtain an upper bound for the length of each row of $\lambda$ in terms of $z_\lambda$ and the length of the row immediately below it. For example, we have
$$
 \lambda_{s-1}\le
 z_\lambda\lambda_s(\lambda_s+1),
$$
and
$$
 \lambda_{s-2}\le
 z_\lambda\lambda_{s-1}(\lambda_{s-1}+1)
$$
when $s\ge3$. Therefore, if we can bound both $z_\lambda$ and $\lambda_s$ by constants depending only on $s$, then we can successively obtain upper bounds for
$$
 \lambda_{s-1},\lambda_{s-2},\ldots,\lambda_1
$$
depending only on $s$. This is the main idea of the proof of the following theorem.

\begin{thm}\label{fixedheight}
For each fixed number $s\ge2$ of rows, only finitely many partitions with $\chi^\lambda(1)>1$ satisfy all the integrality conditions in Proposition~\ref{onebox}. Consequently, for fixed $s$ and all sufficiently large $m$, the full symmetry class $V_{\chi^\lambda}(S_m)$
admits no orthogonal $*$-basis whenever $\ell(\lambda)=s$, $\chi^\lambda(1)>1$ and $n\ge s$.
\end{thm}

\begin{proof}
Fix an integer $s\ge2$ and let
$$
 \lambda=(\lambda_1,\ldots,\lambda_s)\vdash m
$$
be a partition satisfying $\chi^\lambda(1)>1$. Suppose that $z_\lambda$ and all the numbers $z_{\lambda,\mu^{(i)}}$ appearing in
Proposition~\ref{onebox} are integers. Our aim is to find an upper bound for $m$ depending only on $s$. To do this, we shall first find upper bounds for $z_\lambda$ and $\lambda_s$, and then apply Proposition~\ref{onebox} to obtain upper bounds for all the remaining parts of $\lambda$.

Recall from \eqref{eq:height-bound} that
$$
 B_s=\prod_{j=1}^{s-1}
 \left(\frac{(2j)!}{j!}\right)^{s-j}.
$$
In particular, $B_s$ is a positive integer depending only on $s$. Since $\lambda$ has exactly $s$ rows, Theorem~\ref{thm:gram-bound} of Appendix~\ref{app:gram} gives $ d_\lambda\mid B_s$, and consequently $ d_\lambda\le B_s$.

We first show that $z_\lambda\le B_s$. For every box $(i,j)$ in the Young diagram of $\lambda$, the hook at $(i,j)$ contains the box itself and all the boxes to its right in row $i$. Therefore
$$
 h(i,j)\ge\lambda_i-j+1.
$$
Multiplying these inequalities over all the boxes in row $i$, we obtain
$$
 \prod_{j=1}^{\lambda_i}h(i,j)
 \ge
 \prod_{j=1}^{\lambda_i}(\lambda_i-j+1)
 =\lambda_i!.
$$
Taking the product over all rows gives
$$
 H_\lambda
 =\prod_{i=1}^s\prod_{j=1}^{\lambda_i}h(i,j)
 \ge\prod_{i=1}^s\lambda_i!
 =R_\lambda.
$$
Since $z_\lambda$ is a positive integer, it follows that
$$
 1\le z_\lambda
 =\frac{R_\lambda d_\lambda}{H_\lambda}
 \le d_\lambda\le B_s.
$$
Thus we have obtained the required upper bound for $z_\lambda$. We next find an upper bound for the length $\lambda_s$ of the last row. For this purpose, we first show that at least two parts of $\lambda$ must be equal. Suppose, on the contrary, that all the parts of $\lambda$
are distinct. Then every part occurs with multiplicity at most one. Hence, in the notation of Lemma~\ref{rev}, we have
$$
 A_\lambda=\prod_{r\ge1}(m_r!)^r=1.
$$
Since $d_\lambda\mid A_\lambda$, we conclude that $d_\lambda=1$. On the other hand, since $s\ge2$, the hook at the box $(1,1)$ contains at least one box below it. In fact,
$$
 h(1,1)=\lambda_1+s-1>\lambda_1.
$$
Thus at least one of the inequalities used above in proving $H_\lambda\ge R_\lambda$ is strict. Consequently, $ H_\lambda>R_\lambda$. It follows that
$$
 0<z_\lambda
 =\frac{R_\lambda d_\lambda}{H_\lambda}
 =\frac{R_\lambda}{H_\lambda}<1,
$$
contrary to the assumption that $z_\lambda$ is an integer. We have therefore proved that at least two parts of $\lambda$ are equal. Since the parts of a partition are arranged in decreasing order, there exists an integer $i$, with $1\le i<s$, such that
$$
 \lambda_i=\lambda_{i+1}=b
$$
for some positive integer $b$.

Consider the boxes of row $i$. Since the next row also has length $b$, every box $(i,j)$, with $1\le j\le b$, has a box immediately below it, namely $(i+1,j)$. Therefore the hook at $(i,j)$ contains at least $b-j+1$ boxes in row $i$ and at least one additional box below it. Hence
$$
 h(i,j)\ge b-j+2
 \qquad(1\le j\le b).
$$
Multiplying these inequalities, we obtain
$$
 \prod_{j=1}^b h(i,j)
 \ge (b+1)b(b-1)\cdots 2
 =(b+1)!.
$$
The contribution of row $i$ to $R_\lambda$ is $b!$. Consequently, the contribution of this row to $H_\lambda/R_\lambda$ is at least
$$
 \frac{\displaystyle\prod_{j=1}^b h(i,j)}{b!}
 \ge\frac{(b+1)!}{b!}=b+1.
$$
As we have already seen, the contribution of every other row to $H_\lambda/R_\lambda$ is at least one. More precisely,
$$
 \frac{H_\lambda}{R_\lambda}
 =
 \prod_{r=1}^s
 \frac{\displaystyle\prod_{j=1}^{\lambda_r}h(r,j)}
      {\lambda_r!}
 \ge b+1.
$$
Since $\lambda_s$ is the smallest part of $\lambda$, we have $\lambda_s\le b$. It follows that
$$
 \lambda_s+1
 \le b+1
 \le\frac{H_\lambda}{R_\lambda}.
$$
But, by the definition of $z_\lambda$,
$$
 \frac{H_\lambda}{R_\lambda}
 =\frac{d_\lambda}{z_\lambda}.
$$
Using $z_\lambda\ge1$ and $d_\lambda\le B_s$, we obtain
$$
 \lambda_s+1
 \le\frac{d_\lambda}{z_\lambda}
 \le d_\lambda
 \le B_s.
$$
In particular, $ \lambda_s\le B_s-1$. We have now obtained upper bounds for both $z_\lambda$ and $\lambda_s$ which depend only on $s$. Now, using  Proposition~\ref{onebox} we bound the remaining parts of $\lambda$. Define the positive integers $L_s,L_{s-1},\ldots,L_1$ recursively by $ L_s=B_s$
and
$$
 L_i=B_sL_{i+1}(L_{i+1}+1)
 \qquad(i=s-1,s-2,\ldots,1).
$$
Notice that all these integers depend only on $s$. We claim that
$$
 \lambda_i\le L_i
 \qquad(1\le i\le s).
$$
To prove this assertion we use downward induction on $i$. For $i=s$, we have already proved that
$$
 \lambda_s\le B_s-1<B_s=L_s.
$$
Now suppose that $1\le i<s$ and that $\lambda_{i+1}\le L_{i+1}$. By Proposition~\ref{onebox},
$$
 \lambda_i\le
 z_\lambda\lambda_{i+1}(\lambda_{i+1}+1).
$$
Using the induction hypothesis together with $z_\lambda\le B_s$, we obtain
$$
\begin{aligned}
 \lambda_i
 &\le z_\lambda\lambda_{i+1}(\lambda_{i+1}+1)\\
 &\le B_sL_{i+1}(L_{i+1}+1)\\
 &=L_i.
\end{aligned}
$$
This completes the induction. Consequently,
$$
 m=\lambda_1+\cdots+\lambda_s
 \le L_1+\cdots+L_s.
$$
The integer
$$
 M_s=\sum_{i=1}^s L_i
$$
depends only on $s$. Therefore every partition with exactly $s$ rows satisfying all the integrality conditions in Proposition~\ref{onebox} must be a
partition of an integer $m\le M_s$. Since there are only finitely many partitions of each positive integer, this proves the first assertion.

Finally, suppose that $m>M_s$ and let $\lambda$ be a partition of $m$ with exactly $s$ rows such that $\chi^\lambda(1)>1$. By what we have just proved, at least one of the integrality conditions in Proposition~\ref{onebox} must fail. Thus either $ z_\lambda\notin\mathbb Z$ or there exists an integer $i$, with $1\le i<s$ and $\lambda_i-\lambda_{i+1}\ge2$, such that
$$
 z_{\lambda,\mu^{(i)}}\notin\mathbb Z.
$$
In the first case, put $\mu=\lambda$, and in the second case, put $\mu=\mu^{(i)}$. In both cases we have
$$
 \ell(\mu)=s,\qquad
 K_{\lambda\mu}=1,\qquad
 z_{\lambda\mu}\notin\mathbb Z.
$$
Indeed, in the first case we use $K_{\lambda\lambda}=1$ and $z_{\lambda\lambda}=z_\lambda$, and in the second case we apply Proposition~\ref{moveone} with $k=1$.

Now suppose that $n\ge s$. Since $\mu$ has exactly $s$ parts, we can choose a sequence $\alpha\in\Gamma_n^m$ whose multiplicity partition
is $\mu$. By Young's rule and the dimension formula for orbital subspaces,
$$
 \dim V_\alpha^*
 =\chi^\lambda(1)K_{\lambda\mu}
 =\chi^\lambda(1)>0.
$$
Hence $V_\alpha^*$ is a non-zero orbital subspace. If $V_\alpha^*$ admitted an orthogonal $*$-basis, Theorem~\ref{allmu} would imply that
$$
 m!\mid\chi^\lambda(1)K_{\lambda\mu}R_\mu d_{\lambda\mu}.
$$
Since $\chi^\lambda(1)=m!/H_\lambda$, this is equivalent to
$$
 \frac{K_{\lambda\mu}R_\mu d_{\lambda\mu}}{H_\lambda}
 =z_{\lambda\mu}\in\mathbb Z,
$$
a contradiction. Thus the non-zero orbital subspace $V_\alpha^*$ admits no orthogonal $*$-basis. Since the existence of an orthogonal $*$-basis for the full symmetry class requires the existence of such a basis for every non-zero orbital subspace, we conclude that $V_{\chi^\lambda}(S_m)$ admits no orthogonal $*$-basis.
\end{proof}

\paragraph{Asymptotic non-existence for partitions with a bounded number of rows or columns.}
A Young diagram has $\ell(\lambda)$ rows and $\lambda_1$ columns. By combining Theorems~\ref{fixedwidth} and~\ref{fixedheight}, we obtain a single threshold for $m$ that applies to every partition with at most $k$ rows or at most $k$ columns.

\begin{thm}\label{bounded-rows-or-columns}
For every positive integer $k$ there exists a positive integer $M(k)$ with the following property. If $m\ge M(k)$ and $\lambda\vdash m$ satisfies
$$
 \chi^\lambda(1)>1
 \qquad\text{and}\qquad
 \min\{\ell(\lambda),\lambda_1\}\le k,
$$
then $V_{\chi^\lambda}(S_m)$ admits no orthogonal $*$-basis for any $n\ge\ell(\lambda)$.
\end{thm}

\begin{proof}
Suppose that $\chi^\lambda(1)>1$ and that, for some $n\ge s=\ell(\lambda)$, the class $V_{\chi^\lambda}(S_m)$ admits an orthogonal $*$-basis. By Section~\ref{sec:orb}, every non-zero orbital subspace must then admit such a basis. In particular, the critical orbital subspace does, so
Theorem~\ref{mainarith} gives $q_\lambda\mid d_\lambda$. Equivalently, $z_\lambda$ is an integer.

For each $i<s$ such that $\lambda_i-\lambda_{i+1}\ge2$, the partition $\mu^{(i)}$ defined above has $s$ parts, and Proposition~\ref{moveone} gives $K_{\lambda,\mu^{(i)}}=1$. Since $s\le n$, a sequence of multiplicity partition $\mu^{(i)}$ exists and its orbital subspace is non-zero.
Theorem~\ref{allmu} therefore gives $z_{\lambda,\mu^{(i)}}\in\mathbb Z$. Thus all the integrality conditions in Proposition~\ref{onebox} hold.

For each fixed number of columns $w\ge2$, Theorem~\ref{fixedwidth} gives the explicit bound
$$
 m\le ws\le w\max\{4D_w^2,(2D_w-1)w!\}.
$$
Thus only finitely many partitions of width $w$ can satisfy $q_\lambda\mid d_\lambda$. For each fixed number of rows $s\ge2$,
Theorem~\ref{fixedheight} leaves only finitely many possibilities satisfying all the integrality conditions just obtained. These conditions depend only on $\lambda$, so the same finite sets suffice for every $n\ge\ell(\lambda)$.

If $\chi^\lambda(1)>1$, the diagram has at least two rows and at least two columns. Hence, if $\min\{\ell(\lambda),\lambda_1\}\le k$, it suffices to
consider the finitely many values $2,\ldots,k$ for the number of rows or the number of columns. Let $\mathcal E_k$ be the union of the corresponding finite sets of partitions. Taking
$$
 M(k)=1+\max\bigl(\{0\}\cup
          \{|\eta|:\eta\in\mathcal E_k\}\bigr)
$$
excludes every partition in $\mathcal E_k$ when $m\ge M(k)$. This also covers $k=1$, for which $\mathcal E_k$ is empty.
\end{proof}

We now fix the dimension of $V$ and allow $m$ to vary. Recall from Section~\ref{sec:orb} that
$$
 V_{\chi^\lambda}(S_m)\ne0
 \quad\Longleftrightarrow\quad
 \ell(\lambda)\le\dim V.
$$
Thus Theorem~\ref{bounded-rows-or-columns} applies with $k=\dim V$ whenever $\chi^\lambda(1)>1$ and the class is non-zero.

\begin{cor}\label{fixed-dimension}
Let $V$ be a complex inner product space of dimension $n\ge1$. There exists an integer $m_0(n)>n$ such that, for every $m\ge m_0(n)$ and every partition $\lambda\vdash m$ with $\ell(\lambda)\le n$, the symmetry class $V_{\chi^\lambda}(S_m)$ admits an orthogonal $*$-basis if and only if $\lambda=(m)$.
\end{cor}

\begin{proof}
Put $m_0(n)=\max\{M(n),n+1\}$ and let $m\ge m_0(n)$. Suppose that $\ell(\lambda)\le n$ and that $V_{\chi^\lambda}(S_m)$ admits an orthogonal $*$-basis. Applying Theorem~\ref{bounded-rows-or-columns} with $k=n$, we obtain $\chi^\lambda(1)=1$. The only partitions affording
linear characters of $S_m$ are $(m)$ and $(1^m)$. The latter has $m>n$ rows, so $\lambda=(m)$.
\end{proof}

\section{Finite verification and open questions}\label{sec:finite}
In the preceding section, we proved the non-existence of orthogonal $*$-bases for several infinite families of non-linear irreducible characters of $S_m$. In this section, we use our divisibility conditions together with some computations to prove that, for $m\le50$, a non-zero full
symmetry class admits an orthogonal $*$-basis if and only if the corresponding character is linear. We then establish
the same result for all partitions having at most ten columns, without any restriction on $m$.

Finally, we formulate two conjectures, either of which, if proved, would give a complete solution to the problem of the existence of orthogonal $*$-bases for full symmetry classes of tensors. We also discuss some possible approaches to these conjectures.

\paragraph{The divisibility test for $m\le 50$.}
The program processes the columns from shortest to tallest. Write $c_i=a_{\ell+1-i}$, so $c_1\le\cdots\le c_\ell$, and let $k_i$ in this
calculation denote the size of the interchange between the columns of heights $c_i$ and $c_{i+1}$. Reversing the indices in
Theorem~\ref{path} gives $k_{i-1}+k_i\le c_i$ with $k_0=k_\ell=0$, and the binomial factor for this interchange is $\binom{c_{i+1}}{k_i}$.
Let $b_\lambda$ be the least common multiple of the denominators $\prod_{i<\ell}\binom{c_{i+1}}{k_i}$ in Theorem \ref{path}, over all admissible choices. Each denominator divides $C_\lambda$ by the exact counting formula. For an admissible choice $\mathbf{k}=(k_1,\ldots,k_{\ell-1})$, denote this product by $b(\mathbf{k})$ and the corresponding pairing by $P(\mathbf{k})=C_\lambda/b(\mathbf{k})$. For every prime $p$ we have $v_p(P(\mathbf{k}))=v_p(C_\lambda)-v_p(b(\mathbf{k}))$. On minimizing over the choices of $\mathbf{k}$, the left side gives the valuation of the gcd and the right side becomes $v_p(C_\lambda)-v_p(b_\lambda)$. This proves that the gcd of the quotients is $C_\lambda/b_\lambda$. Hence
$$
 d_\lambda\mid U_\lambda
 :=\gcd(A_\lambda,C_\lambda/b_\lambda).
$$
If $q_\lambda\nmid U_\lambda$, it cannot divide any divisor of $U_\lambda$, in particular $d_\lambda$. If $q_\lambda\mid U_\lambda$, one may use another pairing to test the same partition, as in Example \ref{exception}.

\begin{ex}
For $(7,7,7,4)$ the hook product divided by $(7!)^3 4!$ is $1728$. From right to left the heights are $3,3,3,4,4,4,4$. For the choice $(1,1,2,2,2,2)$, the numbers of used boxes in successive columns are $1,2,3,4,4,4,2$, each bounded by the corresponding height. Theorem \ref{path} therefore gives
$$
 P(\mathbf{k})=\frac{(3!)^3(4!)^4}{3^2\,6^4}=6144.
$$
Its $3$-adic valuation is one, whereas $v_3(1728)=3$.

There is a shorter non-existence proof if the multiplicity partition is allowed to vary. Apply Proposition \ref{moveone} to the last two parts $7,4$, taking $\mu=(7,7,6,5)$. The critical norm test alone gives the integer $C_\lambda/1728=41472$. On the new orbit, $K_{\lambda\mu}=1$ and the scaled norm becomes
$$
 41472\cdot\frac{(7-4)(4+1)}7=\frac{622080}{7}\notin\mathbb Z.
$$
This witness applies for every $n\ge4$.
\end{ex}

For completeness, a smaller pairing in this example has absolute value $96$. Here is a reproducible specification. Number the columns of $t$ from zero in decreasing height order. Form the columns of $t'$ using entries from the following columns of $t$, in the indicated order (write the short columns first for this list).
$$
 (0,2,1),\ (3,0,4),\ (5,6,1),\
 (6,4,2,0),\ (3,1,0,6),\ (5,1,5,3),\ (3,2,2,4).
$$
Read the displayed list in order. At each occurrence take the next unused entry from the indicated original column, top to bottom. Once the columns have been filled, put those of length four first to draw $t'$ in Young diagram order. This reordering preserves the order within each column and hence every signed row assignment. The auxiliary routine in Appendix~\ref{app:python} computes the signed sum. It assigns final rows one column of $t'$ at a time. The sign in $t'$ counts inversions in that assignment. For $t$, each newly assigned row contributes one inversion for every smaller still unused row of its original column, since these entries come later in that column. This counts each inversion exactly once. A repeated row in a column is forbidden. Completion therefore enumerates precisely the common tabloids with their signs. This extra calculation is unnecessary for the theorem.

\begin{ex}\label{exception}
For $\lambda=(15,7,7,1^7)$ the heights in decreasing order are $10$, six copies of $3$, and eight copies of $1$. To check the arithmetic directly, the hooks of row one contribute $24(16!/10!)8!$, those of rows two and three contribute $15\cdot7!$ and $14\cdot6!$, and the tail contributes $7!$. Reducing $H_\lambda/R_\lambda$ with $R_\lambda=15!(7!)^2$ gives numerator $645120$.

Pair each of the seven non-singleton columns with a distinct singleton column. Exchange their top entries. In addition cycle the seven second entries of the non-singleton columns. In any common tabloid both members of each exchanged pair must finish in row one, since each is a singleton in one tableau. Conversely these conditions settle all first entries. In each longer column only the second entry now changes its assigned row list potentially. Its incoming and outgoing entries must have equal final rows. Cycling forces one common choice, either row two or row three. Conversely either choice works. In each of the six columns of height three, row one has already been assigned and the second entry has just received its row. Exactly one row remains for its third entry. In the column of height ten, the eight remaining entries may fill the eight remaining rows in any order. All singleton entries have their prescribed rows. Conversely each of these assignments is admissible for both tableaux, since the incoming and outgoing entries have equal final rows at every exchanged position. The lists of final rows agree column by column, so the pairing is $2\cdot8!=80640$. This is a proper divisor of $645120$. Thus $d_\lambda\mid 80640$, whereas $q_\lambda=645120$. It follows that $q_\lambda\nmid d_\lambda$, so Theorem~\ref{mainarith} also excludes this partition.
\end{ex}

\begin{thm}[Finite verification]\label{finite}
For $m\le50$ and $\chi^\lambda(1)>1$ we have $q_\lambda\nmid d_\lambda$. Thus for these $m$ a non-zero $V_{\chi^\lambda}(S_m)$ admits an orthogonal $*$-basis exactly for the linear characters.
\end{thm}

\begin{proof}
Recall that, for every partition $\lambda$ of $m$, we have
$$
 d_\lambda\mid U_\lambda,
 \qquad
 U_\lambda=\gcd\left(A_\lambda,
                    \frac{C_\lambda}{b_\lambda}\right).
$$
Consequently,
$$
 q_\lambda\nmid U_\lambda
 \quad\Longrightarrow\quad
 q_\lambda\nmid d_\lambda.
$$
Our aim is therefore to determine all partitions $\lambda$ of integers $m\le50$, with $\chi^\lambda(1)>1$, satisfying $ q_\lambda\mid U_\lambda$.
For any partition satisfying this divisibility, further investigation will be necessary. The integers $q_\lambda$, $A_\lambda$ and $C_\lambda$
can be computed directly from the Young diagram of $\lambda$. The main part of the computation is the determination of $b_\lambda$.

Let $\lambda'=(a_1,\ldots,a_\ell)$ and, as before, put
$$
 c_i=a_{\ell+1-i}\qquad(1\le i\le\ell).
$$
Thus the column heights, when read from right to left, are $ c_1\le c_2\le\cdots\le c_\ell$. Recall that $b_\lambda$ is the least common multiple
of all the integers
$$
 b(\mathbf{k})=
 \prod_{i=1}^{\ell-1}\binom{c_{i+1}}{k_i},
$$
where $\mathbf{k}=(k_1,\ldots,k_{\ell-1})$ ranges over all tuples of non-negative integers satisfying
$$
 k_0=k_\ell=0,\qquad
 k_{i-1}+k_i\le c_i
 \quad(1\le i\le\ell).
$$
We call such a tuple admissible. One possible method of computing $b_\lambda$ is to determine all admissible tuples, compute the corresponding
products $b(\mathbf{k})$, and then take their least common multiple. However, the number of admissible tuples may be very large. We therefore compute $b_\lambda$ successively, considering one column at a time.

Suppose that the first $i-1$ integers $ k_1,\ldots,k_{i-1}$ have already been chosen in such a way that
$$
 k_{r-1}+k_r\le c_r
 \qquad(1\le r\le i-1).
$$
The corresponding product of binomial coefficients is
$$
 \prod_{r=1}^{i-1}\binom{c_{r+1}}{k_r}.
$$
For each possible value $j$ of $k_{i-1}$, let $F_i(j)$ denote the least common multiple of all such products for which $k_{i-1}=j$. More explicitly, for $2\le i\le\ell$ and $0\le j\le c_{i-1}$, put
$$
 F_i(j)=
 \operatorname{lcm}
 \left\{
 \prod_{r=1}^{i-1}\binom{c_{r+1}}{k_r}
 \ \middle|\
 \begin{array}{l}
 k_0=0,\quad k_{i-1}=j,\\
 k_r\ge0,\\
 k_{r-1}+k_r\le c_r\\
 (1\le r\le i-1)
 \end{array}
 \right\},
$$
where all the $k_r$ are integers. Initially, no interchange has been made. Since $k_0=0$ and the empty product is one, we put $ F_1(0)=1$.
We  explain how to compute the numbers $F_{i+1}(k)$ from the numbers $F_i(j)$. Suppose that $k_i=k$, where $0\le k\le c_i$. The condition imposed by column $i$ is $ k_{i-1}+k_i\le c_i$. Thus, if $k_{i-1}=j$, we must have $ j+k\le c_i$, or equivalently $ j\le c_i-k$. Conversely, every previously chosen tuple ending in an integer $j$ satisfying this inequality can be extended by adjoining $k_i=k$. Moreover, adjoining $k_i=k$ multiplies the previous product by the single factor
$$
 \binom{c_{i+1}}{k}.
$$
This factor depends only on $k$ and is independent of the preceding choices $k_1,\ldots,k_{i-1}$. Consequently, taking the least common multiple over all possible preceding choices gives the recurrence relation
$$
 F_{i+1}(k)=
 \binom{c_{i+1}}{k}
 \operatorname{lcm}_{\substack{j\le c_i-k\\
                              j\in J_i}}F_i(j),
 \qquad 0\le k\le c_i,
$$
where
$$
 J_1=\{0\},\qquad
 J_i=\{0,1,\ldots,c_{i-1}\}
 \quad(2\le i\le\ell).
$$
The importance of this recurrence is that, in order to determine the possible values of $k_i$, we only need to know the preceding value $k_{i-1}$. All earlier choices have already been taken into account in the computation of $F_i(k_{i-1})$.

After completing this process, we obtain the integers
$$
 F_\ell(0),F_\ell(1),\ldots,F_\ell(c_{\ell-1}).
$$
Since $k_\ell=0$ and
$$
 k_{\ell-1}\le c_{\ell-1}\le c_\ell,
$$
the condition corresponding to the last column is automatically satisfied. Hence every tuple considered in the final step is admissible, and every admissible tuple has been considered. Therefore
$$
 b_\lambda=
 \operatorname{lcm}
 \bigl(F_\ell(0),F_\ell(1),\ldots,
 F_\ell(c_{\ell-1})\bigr).
$$
The Python program given in Appendix~\ref{app:python} implements precisely the above recurrence. The list \texttt{dp} initially consists of the single integer $1$. After the computation corresponding to column $i$, this list consists of the integers
$$
 F_{i+1}(0),F_{i+1}(1),\ldots,F_{i+1}(c_i).
$$
Taking the least common multiple of the entries of the final list gives $b_\lambda$.

For each integer $m$ with $3\le m\le50$, the program generates all partitions of $m$. This is done recursively by choosing the first part and then generating all partitions of the remaining integer whose parts do not exceed the chosen first part. In this way every partition of $m$ is generated exactly once.

The two partitions $(m)$ and $(1^m)$ are omitted, since they correspond to the linear characters of $S_m$. For every remaining partition $\lambda$, the program first computes
$$
 q_\lambda=\frac{H_\lambda}{\gcd(H_\lambda,R_\lambda)}
$$
and
$$
 A_\lambda=\prod_{r\ge1}(m_r!)^r.
$$
If $q_\lambda\nmid A_\lambda$, then $q_\lambda\nmid d_\lambda$ by Lemma~\ref{rev}, and no further computation is necessary for this partition.

If $q_\lambda\mid A_\lambda$, the program computes $b_\lambda$ by the recurrence described above and determines whether
$$
 q_\lambda\mid\frac{C_\lambda}{b_\lambda}.
$$
Thus a partition is retained by the program if and only if
$$
 q_\lambda\mid
 \gcd\left(A_\lambda,\frac{C_\lambda}{b_\lambda}\right)
 =U_\lambda.
$$
Among the $1\,295\,871$ partitions examined by the program, exactly one partition satisfies this condition, namely
$$
 \lambda=(15,7,7,1^7).
$$
Therefore $q_\lambda\nmid d_\lambda$ for every other partition considered in the computation.
For the remaining partition, Example~\ref{exception} shows that
$$
 q_\lambda=645120,\qquad d_\lambda\mid80640.
$$
Since $80640<645120$, we also have $q_\lambda\nmid d_\lambda$ in this case.

We have thus proved that
$$
 q_\lambda\nmid d_\lambda
$$
for every partition $\lambda\vdash m$ satisfying $m\le50$ and $\chi^\lambda(1)>1$. By Theorem~\ref{mainarith}, the corresponding critical
orbital subspace and hence the full symmetry class $V_{\chi^\lambda}(S_m)$ admit no orthogonal $*$-basis whenever $n\ge\ell(\lambda)$. This completes the proof.
\end{proof}

\begin{rem}
The restriction $m\le50$ in Theorem~\ref{finite} is purely computational. The same program can be used to examine partitions of larger integers. More precisely, to perform the computation for $m\le M$, it suffices to replace \texttt{range(3,51)} by \texttt{range(3,M+1)} in the Python code given in Appendix~\ref{app:python}, after assigning the desired value to $M$. However, the number of partitions to be examined increases rapidly with $M$. Indeed, if $p(m)$ denotes the number of partitions of $m$, then the total number of partitions examined by the program is
$$
 \sum_{m=3}^{M}\bigl(p(m)-2\bigr),
$$
since for each $m$ the two partitions $(m)$ and $(1^m)$, corresponding to the linear characters of $S_m$, are excluded.

For example, this number is $1\,295\,871$ for $M=50$, whereas for $M=100$ it is $1\,642\,992\,368$. Thus increasing the upper bound from $50$ to $100$
increases the number of partitions to be examined by a factor of approximately $1268$. Moreover, the arithmetic computations for individual partitions may become more expensive as $m$ increases. Any partition which survives the computational test requires further investigation, as illustrated by
Example~\ref{exception}.
\end{rem}

\paragraph{Prime divisors of the hooks in the first column.}
Theorem~\ref{fixedwidth} bounds the number of rows for each fixed
number of columns. This bound still leaves many partitions to examine. We can reduce their number by
considering the individual hook lengths in the first column.

As in Section~\ref{sec:families}, let $\lambda=(\lambda_1,\ldots,\lambda_s)$, $\lambda'=(a_1,\ldots,a_w)$, $s=a_1$, $w=\lambda_1$ and $x=a_2$,
where $s,w\ge2$. Write $m_j$ for the number of parts equal to $j$. Then
$$
 m_1=s-x,\qquad m_2+\cdots+m_w=x.
$$
The first-column hook lengths are
$$
 h_i=h(i,1)=s-i+\lambda_i\qquad(1\le i\le s).
$$
For $i>x$ we have $\lambda_i=1$. Thus the last $s-x$ rows contribute exactly $(s-x)!$ to $H_\lambda$, with the usual convention $0!=1$. We shall examine $h_1,\ldots,h_x$.

\begin{lem}\label{prime}
Put
$$
 u=\min\{x,\lceil s/2\rceil\},
 \qquad M=\max\{w,u\}.
$$
If a prime $p>M$ divides at least one of the numbers $h_1,\ldots,h_x$, then $q_\lambda\nmid d_\lambda$. Consequently, for $n\ge s$, the critical orbital subspace admits no orthogonal $*$-basis.
\end{lem}

\begin{proof}
Suppose that $p>M$ and $p\mid h_i$ for some $1\le i\le x$. Since $p>w$ and $\lambda_j\le w$ for every $j$, none of the factorials in $R_\lambda=\lambda_1!\cdots\lambda_s!$ is divisible by $p$. Thus it suffices to prove that
$$
 v_p(H_\lambda)>v_p(d_\lambda).
$$
Indeed, this inequality gives $v_p(H_\lambda)>v_p(R_\lambda d_\lambda)$, so $H_\lambda\nmid R_\lambda d_\lambda$, as required.

Suppose first that $p>x$. For $2\le j\le w$ we have $m_j\le x<p$. Hence the only factor that can be divisible by $p$ in James' upper bound
$$
 d_\lambda\mid A_\lambda
   =(s-x)!\prod_{j=2}^w(m_j!)^j
$$
is $(s-x)!$. By Lemma~\ref{rev},
$$
 v_p(d_\lambda)\le v_p((s-x)!).
$$
The hooks in the last $s-x$ rows already contribute $(s-x)!$ to $H_\lambda$. Since $i\le x$, the factor $h_i$ occurs in a different row and contributes at least one further factor of $p$. Consequently,
$$
 v_p(H_\lambda)\ge v_p((s-x)!)+1>v_p(d_\lambda).
$$

Now suppose that $p\le x$. Since $p>u$ and $u=\min\{x,\lceil s/2\rceil\}$, we must have $p>\lceil s/2\rceil$. In particular,
$$
 s\le 2p-2.
$$
If $m_j<p$ for every $j$, then $p\nmid A_\lambda$. In this case Lemma~\ref{rev} gives $v_p(d_\lambda)=0$, whereas $p\mid h_i$ gives $v_p(H_\lambda)\ge1$.

It remains to consider the case in which some part $b$ occurs at least $p$ times. Since $m_1=s-x\le s-p\le p-2$, we have $b\ge2$. We shall prove that
$$
 v_p(H_\lambda)\ge b\qquad\text{and}\qquad v_p(d_\lambda)\le1.
$$

Choose $p$ consecutive rows of length $b$. This is possible because equal parts occur consecutively in a partition. Fix a column $j$ with $1\le j\le b$. In each of the chosen rows, say row $i'$, the hook length in column $j$ is $ h(i',j)=b-j+a_j-i'+1$. Thus, as in the proof of Lemma~\ref{column-gaps}, the $p$ hook lengths in this column are consecutive integers. Exactly one is divisible by $p$. Applying this argument to each of the first $b$ columns gives $b$ distinct boxes whose hook lengths are divisible by $p$. Hence $v_p(H_\lambda)\ge b$.

To estimate $v_p(d_\lambda)$, observe that the chosen $p$ rows meet every column $j\le b$ and none of the columns $j>b$. A column $j>b$ can therefore meet at most the other $s-p$ rows. It follows that
$$
 p\le a_j\le 2p-2\quad(1\le j\le b),
 \qquad a_j\le s-p<p\quad(b<j\le w).
$$
Thus each of $a_1!,\ldots,a_b!$ contains exactly one factor of $p$. Our aim is to use Theorem~\ref{path} to cancel this factor in each of the first $b-1$ factorials.

Write $\mathbf{k}=(k_1,\ldots,k_{w-1})$ and put $k_0=k_w=0$.
Recall that if the $k_j$ are non-negative integers satisfying $k_{j-1}+k_j\le a_j$ for $1\le j\le w$, then Theorem~\ref{path} gives
\begin{equation}\label{eq:path}
 d_\lambda\mid P(\mathbf{k}),\qquad
 P(\mathbf{k})=\frac{C_\lambda}
 {\displaystyle\prod_{j=1}^{w-1}\binom{a_j}{k_j}},
 \qquad C_\lambda=\prod_{j=1}^w a_j!.
\end{equation}
For $j<b$ we want both $k_j$ and $a_j-k_j$ to be less than $p$, since
$$
 \frac{a_j!}{\binom{a_j}{k_j}}=k_j!\,(a_j-k_j)!.
$$
We therefore choose $a_j-k_j=p-1$ for $j<b$. More explicitly, put $k_0=0$ and
$$
 k_j=\begin{cases}
       a_j-p+1,&1\le j<b,\\
       0,&b\le j\le w.
     \end{cases}
$$
For $j<b$ the inequalities $p\le a_j\le2p-2$ give $1\le k_j\le p-1$. Hence
$$
 k_{j-1}+k_j\le(p-1)+(a_j-p+1)=a_j\qquad(1\le j<b).
$$
For $j=b$ we have $k_{b-1}+k_b\le p-1<a_b$, and for $j>b$ both summands are zero. Thus all the hypotheses of Theorem~\ref{path} are satisfied. Substituting in \eqref{eq:path}, we obtain
$$
 P(\mathbf{k})=\left(\prod_{j=1}^{b-1}\bigl(k_j!\,(p-1)!\bigr)\right)
          a_b!\left(\prod_{j=b+1}^w a_j!\right).
$$
The only factorial on the right divisible by $p$ is $a_b!$, and $p\le a_b<2p$. It follows that
$$
 v_p(d_\lambda)\le v_p(P(\mathbf{k}))=1<b\le v_p(H_\lambda).
$$
This proves the required inequality in all cases.
\end{proof}

\begin{ex}
Let $\lambda=(4,4,4,4,4,3,2,1)$. Then
$\lambda'=(8,7,6,5)$, so that
$$
 s=8,\qquad w=4,\qquad x=7,\qquad u=4,\qquad M=4.
$$
The hook lengths in the first column, from top to bottom, are
$$
 11,\ 10,\ 9,\ 8,\ 7,\ 5,\ 3,\ 1.
$$
Taking $p=11$ gives the first case of the proof of Lemma~\ref{prime}, since $11\mid h_1$ and $11>x$. This alone excludes an orthogonal
$*$-basis of the critical orbital subspace. To illustrate the second case, take $p=5$. We have $M<5\le x$ and $5\mid h_2$. The first five rows have length $b=4$. The hook lengths in these rows are
$$
 \begin{array}{c|rrrr}
    &j=1&j=2&j=3&j=4\\ \hline
 i=1&11&9&7&\mathbf{5}\\
 i=2&\mathbf{10}&8&6&4\\
 i=3&9&7&\mathbf{5}&3\\
 i=4&8&6&4&2\\
 i=5&7&\mathbf{5}&3&1
 \end{array}
$$
The four entries in bold give $v_5(H_\lambda)\ge4$. On the other hand, the choice $k_j=a_j-5+1$ for $j<4$ gives $(k_1,k_2,k_3)=(4,3,2)$. Thus
$$
 P(\mathbf{k})=\frac{8!\,7!\,6!\,5!}
 {\binom84\binom73\binom62}
 =(4!\,4!)(3!\,4!)(2!\,4!)\,5!.
$$
Only the last factorial contains a factor of $5$. Therefore $v_5(d_\lambda)\le1$, as required.
\end{ex}

\paragraph{Bounds for the finite verification.}
For each fixed $w$ we shall first list the possible values of $u$ and $s$, and then determine the possible values of $x$. The next lemma gives two inequalities that shorten these lists. The first uses the rows of length one. The second uses the fact that the first $u$ hook lengths belong to a short interval and that their prime divisors are bounded by Lemma~\ref{prime}.

\begin{lem}\label{size}
Suppose that $q_\lambda\mid d_\lambda$. With $u$ and $M$ as in Lemma~\ref{prime}, put $r=\pi(M)$. Then
\begin{equation}\label{eq:ones}
 (s-x+2)^x\le w^x(x!)^w
\end{equation}
and
\begin{equation}\label{eq:hook-interval}
 (s-u+2)^u\le (u+w-2)!\,(s+w-1)^r.
\end{equation}
\end{lem}

\begin{proof}
We first prove \eqref{eq:ones}. For a box $(i,j)$, the number of boxes in row $i$ from column $j$ to the end of the row, including $(i,j)$ itself, is $\lambda_i-j+1$. In a fixed row $i$ these numbers are $\lambda_i,\lambda_i-1,\ldots,1$. Their product is $\lambda_i!$. Hence
$$
 \frac{H_\lambda}{R_\lambda}
 =\prod_{i=1}^s\prod_{j=1}^{\lambda_i}
      \frac{h(i,j)}{\lambda_i-j+1}.
$$
Every factor is at least one, since the hook contains all these boxes and possibly some boxes below $(i,j)$. The last $s-x$ rows contribute exactly $(s-x)!$ to this product, since the denominator in each of these rows is one. In each of the first $x$ rows we retain only the first factor.
For $1\le i\le x$ we have $\lambda_i\ge2$, $s-i\ge s-x$ and $\lambda_i\le w$. Thus
$$
 \frac{h_i}{\lambda_i}
 =\frac{s-i+\lambda_i}{\lambda_i}
 \ge\frac{s-x+2}{w}.
$$
Omitting the other factors, all of which are at least one, gives the lower bound
$$
 \frac{H_\lambda}{R_\lambda}
 \ge (s-x)!\left(\frac{s-x+2}{w}\right)^x.
$$
For the upper bound, recall that $q_\lambda\mid d_\lambda$ implies that $R_\lambda d_\lambda/H_\lambda$ is a positive integer. It is therefore at least one, so $H_\lambda/R_\lambda\le d_\lambda$. By Lemma~\ref{rev},
$$
 \frac{H_\lambda}{R_\lambda}
 \le d_\lambda\le (s-x)!\prod_{j=2}^w(m_j!)^j.
$$
Since $m_2+\cdots+m_w=x$, the multinomial coefficient
$$
 \binom{x}{m_2,\ldots,m_w}=\frac{x!}{m_2!\cdots m_w!}
$$
is a positive integer. Thus $m_2!\cdots m_w!\le x!$. Also $j\le w$ for each factor, whence
$$
 \prod_{j=2}^w(m_j!)^j
 \le\left(\prod_{j=2}^w m_j!\right)^w\le (x!)^w.
$$
Combining the two bounds, cancelling $(s-x)!$ and multiplying by $w^x$ gives \eqref{eq:ones}.

To prove \eqref{eq:hook-interval}, consider the first $u$ hooks in the first column. Since $u\le x$, each of these hooks belongs to a row of length at least two. Hence
$$
 s-u+2\le h_i\le s+w-1\qquad(1\le i\le u).
$$
The $h_i$ are distinct, since $h_i-h_{i+1}=1+\lambda_i-\lambda_{i+1}\ge1$. Put $N=s+w-1$ and $L=u+w-2$. There are exactly $L$ integers
from $s-u+2=N-L+1$ to $N$, inclusive. Therefore
$$
 h_1\cdots h_u\mid (N-L+1)\cdots N=L!\binom{N}{L}.
$$
By Lemma~\ref{prime}, every prime divisor of $h_1\cdots h_u$ is at most $M$. Thus, in the binomial coefficient on the right, we need retain only the powers of primes at most $M$. More precisely, if $B=\binom{N}{L}$, then
$$
 h_1\cdots h_u\mid
 L!\prod_{\substack{p\le M\\p\ \text{prime}}}p^{v_p(B)}.
$$
Indeed, for each $p\le M$ the exponent on the right is unchanged, and for $p>M$ the exponent on the left is zero. As in the proof of Lemma~\ref{column-binomial}, $p^{v_p(B)}\le N$ for every prime $p$. There are $r$ primes at most $M$, so
$$
 (s-u+2)^u\le h_1\cdots h_u\le L!N^r.
$$
Substituting the values of $L$ and $N$ gives \eqref{eq:hook-interval}.
\end{proof}

\paragraph{Partitions with at most ten columns.}
We now apply the preceding bounds to all partitions of width at most ten, with no restriction on $m$. The columns are numbered from left to right as in Theorem~\ref{path}.

\begin{thm}[Computer-assisted]\label{ten}
If $\chi^\lambda(1)>1$ and $\lambda_1\le10$, then $q_\lambda\nmid d_\lambda$. Consequently, for every $n\ge s$, the critical orbital subspace and $V_{\chi^\lambda}(S_m)$ admit no orthogonal $*$-basis.
\end{thm}

\begin{proof}
Theorem~\ref{two-lines} settles the case $w=2$. Suppose that $3\le w\le10$ and $q_\lambda\mid d_\lambda$. We first show that
$$
 u=\min\{x,\lceil s/2\rceil\}\le256.
$$
Indeed, $D_w\le\binom{10}{2}+\pi(10)=49$. If $s\ge512$ and $x\ge256$, Lemma~\ref{column-binomial} gives $\binom{s}{256}\le s^{49}$. On the other hand, for $0\le i\le255$ we have
$$
 \frac{s-i}{512-i}\ge\frac{s}{512},
$$
since $i(s-512)\ge0$. Multiplying these inequalities gives
$$
 \frac{\binom{s}{256}}{\binom{512}{256}}
 =\prod_{i=0}^{255}\frac{s-i}{512-i}
 \ge\left(\frac{s}{512}\right)^{256}.
$$
The largest of the $513$ binomial coefficients $\binom{512}{j}$ is the middle one, and their sum is $2^{512}$. It follows that
$$
 \binom{512}{256}\ge\frac{2^{512}}{513}
 >2^{441}=512^{49}.
$$
Since $s/512\ge1$, we obtain
$$
 \binom{s}{256}>
 \left(\frac{s}{512}\right)^{256}512^{49}
 \ge\left(\frac{s}{512}\right)^{49}512^{49}=s^{49},
$$
a contradiction. Thus either $s\le511$ or $x\le255$. In both cases $u\le256$.

For each $w$ and each $1\le u\le256$, put $M=\max\{w,u\}$ and $r=\pi(M)$. Since $u\le\lceil s/2\rceil$, the first possible value of $s$ is $\max\{2,2u-1\}$. We consider successive values of $s$ starting with this one.

We now use the two inequalities in Lemma~\ref{size}. When $u>r$, we stop as soon as \eqref{eq:hook-interval} fails. To justify this step, observe that
$$
 \frac{(s-u+2)^u}{(s+w-1)^r}
 =(s-u+2)^{u-r}
  \left(1-\frac{u+w-3}{s+w-1}\right)^r
$$
is strictly increasing in $s$. Indeed, both factors are positive. The first is strictly increasing since $u>r$, and the second is non-decreasing since $u+w-3\ge0$. If $u\le r$, we omit this test. For $s>2u$, the equality $u=\min\{x,\lceil s/2\rceil\}$ forces $x=u$. In this range \eqref{eq:ones} becomes $ (s-u+2)^u\le w^u(u!)^w$. The right hand side is fixed and the left hand side increases without bound. We therefore stop at the first failure of this inequality for $s>2u$. This proves that the enumeration terminates even when $u\le r$. For $s=2u-1$ or $s=2u$, we have $\lceil s/2\rceil=u$, so $x$ can be any integer from $u$ to $s$. We test \eqref{eq:ones} separately for each such $x$.

It remains to recover the partitions for fixed $w,s,x$. The first hook length is $h_1=s+w-1$. If it has a prime divisor greater than $M$, Lemma~\ref{prime} excludes all these partitions. Otherwise choose $x-1$ distinct integers from
$$
 \{s-x+2,\ldots,s+w-2\}
$$
whose prime divisors are all at most $M$. Write them in decreasing order as $h_2,\ldots,h_x$. When $x=1$ we make no further choice. The partition is uniquely determined by
$$
 \lambda_1=w,\qquad
 \lambda_i=h_i-s+i\quad(2\le i\le x),\qquad
 \lambda_i=1\quad(x<i\le s).
$$
Indeed, $\lambda_i-\lambda_{i+1}=h_i-h_{i+1}-1\ge0$ for $i<x$, and $\lambda_x=h_x-s+x\ge2$. Conversely, every partition satisfying the necessary conditions above gives one such choice of hook lengths. Thus the program in Appendix~\ref{app:python} includes each possible counterexample exactly once.

For each candidate we compute $q_\lambda=H_\lambda/\gcd(H_\lambda,R_\lambda)$ from its hook lengths and row lengths. We first test whether $q_\lambda\mid A_\lambda$, where $A_\lambda=\prod_j(m_j!)^j$. The results are given in the following table.
$$
\begin{array}{c|r|r|r}
 w&\text{Candidates}&q_\lambda\nmid A_\lambda&q_\lambda\mid A_\lambda\\\hline
 3&9&8&1\\
 4&31&31&0\\
 5&191&190&1\\
 6&394&394&0\\
 7&2877&2872&5\\
 8&6264&6264&0\\
 9&13895&13895&0\\
 10&29619&29619&0\\\hline
 &53280&53273&7
\end{array}
$$
Since $d_\lambda\mid A_\lambda$ by Lemma~\ref{rev}, the $53\,273$ partitions counted in the third column already satisfy $q_\lambda\nmid d_\lambda$. For the seven remaining shapes the following choices, listed from left to right in the diagram, give $q_\lambda\nmid P(\mathbf{k})$ in \eqref{eq:path}.
$$
\begin{array}{c|r|c|r}
 \lambda&q_\lambda&(k_1,\ldots,k_{w-1})&P(\mathbf{k})\\\hline
 (3,3)&4&(1,1)&2\\
 (5,5,5,1,1,1)&2592&(0,1,1,1)&34560\\
 (7,7)&8&(0,1,1,1,1,1)&4\\
 (7,7,7)&288&(1,1,1,1,1,1)&384\\
 (7,7,3,1)&32&(1,0,0,1,1,1)&432\\
 (7,7,7,4)&1728&(0,2,2,2,1,1)&36864\\
 (7,7,7,5)&3456&(0,2,2,2,2,1)&73728
\end{array}
$$
For each row the indicated integers satisfy $k_{j-1}+k_j\le a_j$ with $k_0=k_w=0$. Thus $d_\lambda\mid P(\mathbf{k})$ by Theorem~\ref{path}. As $q_\lambda\nmid P(\mathbf{k})$, we obtain $q_\lambda\nmid d_\lambda$ for each of the seven remaining shapes. Theorem~\ref{mainarith} gives the assertion about orthogonal $*$-bases. The argument places no bound on $m$.
\end{proof}

\begin{rem}
The restriction $w\le10$ in Theorem~\ref{ten} can be relaxed. Indeed, the same method provides a finite computation for every fixed number of columns.
To see this, fix $w>10$ and recall that $ D_w=\binom{w}{2}+\pi(w)$. Choose a positive integer $k>D_w$ sufficiently large so that
$$
 \frac{4^k}{2k+1}>(2k)^{D_w}.
$$
Such an integer always exists, since $D_w$ is fixed and the exponential function $4^k$ grows faster than any polynomial in $k$.
Suppose that $q_\lambda\mid d_\lambda$ and that $s\ge2k$ and $x\ge k$. By Lemma~\ref{column-binomial}, we have
$$
 \binom{s}{k}\le s^{D_w}.
$$
On the other hand, by the same argument as in the proof of Theorem~\ref{ten}, we obtain
$$
\begin{aligned}
 \binom{s}{k}
 &\ge\left(\frac{s}{2k}\right)^k\binom{2k}{k}\\
 &\ge\left(\frac{s}{2k}\right)^k
       \frac{4^k}{2k+1}\\
 &>\left(\frac{s}{2k}\right)^k(2k)^{D_w}\\
 &\ge\left(\frac{s}{2k}\right)^{D_w}(2k)^{D_w}\\
 &=s^{D_w},
\end{aligned}
$$
a contradiction. Consequently, either $s<2k$ or $x<k$. In both cases we have
$$
 u=\min\{x,\lceil s/2\rceil\}\le k.
$$
Thus, for every fixed $w$, we can obtain an explicit upper bound for $u$ and apply the same procedure as in the proof of Theorem~\ref{ten}. However, the number of partitions to be examined may increase considerably as $w$ increases. For example, if $w=11$, then $D_w=60$ and we may
take $k=320$, since
$$
 \frac{2^{640}}{641}>640^{60}.
$$
Using the program in Appendix~\ref{app:python} with the corresponding upper bound $u\le320$, we obtain $299\,364$ candidate partitions, of which exactly one satisfies $q_\lambda\mid A_\lambda$, namely
$$
 \lambda=(11,11,3,1^3).
$$
For this partition we have
$$
 \lambda'=(6,3,3,2^8),\qquad q_\lambda=384.
$$
Taking $k_j=1$ for every $1\le j\le10$ in Theorem~\ref{path}, we obtain
$$
 d_\lambda\mid
 \frac{6!(3!)^2(2!)^8}
      {6\cdot3^2\cdot2^7}
 =960.
$$
Since $384\nmid960$, we conclude that $q_\lambda\nmid d_\lambda$. Hence the conclusion of Theorem~\ref{ten} also holds for all partitions having eleven columns.
\end{rem}

\paragraph{Conjecture A (critical orbit).}
For every partition $\lambda=(\lambda_1,\ldots,\lambda_s)\vdash m$ with $\chi^\lambda(1)>1$,
$$
 m!\nmid \chi^\lambda(1)(\lambda_1!\cdots\lambda_s!)d_\lambda.
$$
Equivalently some prime $p$ satisfies $v_p(m!)>v_p(\chi^\lambda(1))+\sum_i v_p(\lambda_i!)+v_p(d_\lambda)$.\\

Theorems~\ref{finite} and~\ref{ten} prove Conjecture~A for $m\le50$ and for $\lambda_1\le10$, respectively. More generally, Theorem~\ref{fixedwidth} shows that every possible counterexample with $w$ columns must have at most $\max\{4D_w^2,(2D_w-1)w!\}$ rows, where $D_w=\binom{w}{2}+\pi(w)$.
Theorem~\ref{mainarith} gives a necessary condition. If a partition satisfies $q_\lambda\mid d_\lambda$, the existence of an orthogonal $*$-basis for the critical orbital subspace remains a separate question.

Each of the following stronger assertions would imply Conjecture A. One is $R_\lambda d_\lambda<H_\lambda$, because a positive integer strictly smaller than $H_\lambda$ cannot be divisible by it. Another is the existence of tableaux $t,t'$ satisfying
$$
 0<|\langle v_t,v_{t'}\rangle|<H_\lambda/R_\lambda .
$$
Indeed $d_\lambda$ divides the non-zero absolute value, so the latter assertion implies the former. The definition of the gcd only guarantees an integral linear combination of pairings equal to $d_\lambda$. Producing a pair realizing this value would require an additional argument.

For a possible counterexample one could instead seek a known divisor of $d_\lambda$ that is itself divisible by $q_\lambda$. James' lower bound $B_\lambda=\prod_r m_r!$ alone can never suffice. To see this, write $w(i,j)=\lambda_i-j+1$ for the horizontal part of a hook, including its corner. The product of these horizontal lengths is $R_\lambda$. In a block of $b$ equal rows of length $r$, consider their last boxes $(i,r)$. At the bottom of the block this box has hook one, since all lower rows are shorter. At successive rows above it the hooks are $2,\ldots,b$. All $b$ horizontal lengths in those boxes are one. Thus their combined contribution to $H_\lambda/R_\lambda$ is $b!$. In every other box $h(i,j)/w(i,j)\ge1$. For a non-linear shape there are at least two rows and two columns, so the top left box is outside all the selected last boxes and has $h(1,1)>w(1,1)$. Multiplication gives
$$
 H_\lambda/R_\lambda>B_\lambda.
$$
It follows that $H_\lambda\nmid R_\lambda B_\lambda$. Deciding whether the extra factors in $d_\lambda/B_\lambda$ can ever supply all the missing prime powers remains the arithmetic question.\\

Recall that
$$
 q_\lambda=\frac{H_\lambda}{\gcd(H_\lambda,R_\lambda)}.
$$
Consequently, Conjecture~A is equivalent to the assertion that $ q_\lambda\nmid d_\lambda$ for every partition $\lambda$ satisfying
$\chi^\lambda(1)>1$. It is important to distinguish this divisibility condition from those involving the upper bounds for $d_\lambda$
used in our finite verifications. Indeed, we have
$$
 d_\lambda\mid U_\lambda\mid A_\lambda.
$$
Therefore,
$$
 q_\lambda\mid d_\lambda
 \quad\Longrightarrow\quad
 q_\lambda\mid U_\lambda
 \quad\Longrightarrow\quad
 q_\lambda\mid A_\lambda.
$$
The converses of these implications need not hold. For example, among all the non-linear partitions of integers $m\le50$, the only partition satisfying $q_\lambda\mid U_\lambda$ is $ \lambda=(15,7,7,1^7)$. For this partition, we have $ q_\lambda=U_\lambda=A_\lambda=645120$. However, we can determine the exact value of $d_\lambda$ by applying Proposition~\ref{split} twice. Indeed, since $15\ge2\cdot7$, we have
$$
 d_\lambda=d_{(15)}d_{(7,7,1^7)}.
$$
Similarly, since $7\ge3\cdot1$, we obtain
$$
 d_{(7,7,1^7)}=d_{(7,7)}d_{(1^7)}.
$$
By Lemma~\ref{rev},
$$
 d_{(15)}=1,\qquad d_{(1^7)}=7!.
$$
Moreover, James' lower bound gives $2\mid d_{(7,7)}$. On the other hand, applying Theorem~\ref{path} with $k_1=\cdots=k_6=1$, we obtain
$$
 d_{(7,7)}\mid
 \frac{(2!)^7}{\binom21^6}=2.
$$
Hence $d_{(7,7)}=2$, and consequently $ d_\lambda=1\cdot2\cdot7!=10080$. Thus $ q_\lambda=64d_\lambda$, and Conjecture~A holds for this partition as well. In particular, none of the exceptional cases arising in our finite verifications provides a counterexample to Conjecture~A.\\

The following weaker conjecture suffices for the same classification.\\

\paragraph{Conjecture B (a choice of multiplicity partition).}
For each $\lambda\vdash m$ with $\chi^\lambda(1)>1$, there exists a partition $\mu\vdash m$ satisfying
$$
 \ell(\mu)\le\ell(\lambda),\qquad K_{\lambda\mu}>0,\qquad
 m!\nmid \chi^\lambda(1)K_{\lambda\mu}\Bigl(\prod_i\mu_i!\Bigr)d_{\lambda\mu}.
$$
\smallskip

The length bound permits a witness at $n=\ell(\lambda)$, hence at every dimension where the class is non-zero. Condition $K_{\lambda\mu}>0$ ensures a non-zero orbital space there. Conjecture A implies B by taking $\mu=\lambda$, since $K_{\lambda\lambda}=1$ and $d_{\lambda\lambda}=d_\lambda$. If Conjecture B holds, Theorem~\ref{allmu} rules out an orthogonal $*$-basis for every non-zero full symmetry class with $\chi^\lambda(1)>1$. This deduction requires no converse to Theorem~\ref{allmu}.

\begin{cor}\label{growth}
Let $(\lambda^{(j)})_{j\ge1}$ be a sequence of pairwise distinct
counterexamples to Conjecture~B. Then
$$
 \ell(\lambda^{(j)})\longrightarrow\infty
 \qquad\text{and}\qquad \lambda^{(j)}_1\longrightarrow\infty.
$$
\end{cor}
\begin{proof}
Fix an integer $b\ge2$. Every counterexample to Conjecture~B is also a counterexample to Conjecture~A, since $\mu=\lambda$ is allowed. By Theorem~\ref{fixedwidth}, for each of the widths $2,\ldots,b$ there are only finitely many such counterexamples. A counterexample to Conjecture~B must also satisfy every integrality condition in Proposition~\ref{onebox}, since the partitions used there have length $s$ and Kostka number one.
By Theorem~\ref{fixedheight}, there are only finitely many such partitions for each of the heights $2,\ldots,b$. The union of these finite sets is finite. Since the partitions in the sequence are distinct, all but finitely many of them have both dimensions greater than $b$.
\end{proof}

\paragraph{Further choices of the multiplicity partition.}
In practice it suffices to find a prime $p$ and one non-zero integral pairing $c$ on a permissible orbit for which
$$
 v_p(m!)>v_p(\chi^\lambda(1))+v_p(K_{\lambda\mu})+\sum_i v_p(\mu_i!)+v_p(c).
$$
Indeed $d_{\lambda\mu}\mid c$. Proposition \ref{moveone} gives a second way to use this test: for each allowed transfer of $k$ boxes giving $\mu$, take $\gamma$ of multiplicity partition $\mu$. It suffices to find a prime $p$ with
$$
 v_p(|O_\gamma|)>v_p(\chi^\lambda(1))+v_p\binom{a-b}{k}+v_p(d_\lambda).
$$
One may bound the last term by James' theorem. Thus the critical Specht form gives information on a different orbit without computing the Gram matrix of $L_{\lambda\mu}$. For a rectangle in minimum dimension only the critical orbit is available, and Theorem \ref{rectall} settles that case.

Berenstein and Zelevinsky classified the pairs with $K_{\lambda\mu}=1$. The partition formulation appears in \cite[Theorem~3.1]{ggv}.
For other such pairs with $\ell(\mu)\le\ell(\lambda)$, one may seek a $\mathbb Z S_m$-module homomorphism
$$
 F:M^\lambda_{\mathbb Z}\longrightarrow M^\mu_{\mathbb Z}
$$
whose restriction to $S^\lambda_{\mathbb Z}$ is non-zero. Thus $F$ has integral entries in the tabloid bases and satisfies $F(gv)=gF(v)$ for all $g\in S_m$ and $v\in M^\lambda_{\mathbb Z}$.

As in Proposition~\ref{moveone}, extend $F$ by linearity to the complex permutation modules and let $F^*$ be its adjoint with respect to the orthonormal tabloid bases. Since the actions are unitary, taking adjoints in the identity $F(g^{-1}v)=g^{-1}F(v)$, viewed as an identity of operators, gives $F^*(gu)=gF^*(u)$ for every $u\in M^\mu_{\mathbb C}$. Hence $F^*F$ is an $S_m$-endomorphism of $M^\lambda_{\mathbb C}$. Since $K_{\lambda\lambda}=1$, the latter module contains a unique copy of $S^\lambda_{\mathbb C}$. It follows that $F^*F$ preserves this copy. By Schur's lemma there is a scalar $c_F$ such that
$$
 F^*F\big|_{S^\lambda_{\mathbb C}}=c_F I.
$$
Choose a polytabloid $v_t$ with $Fv_t\ne0$. Such a choice is possible because the polytabloids span $S^\lambda_{\mathbb Z}$ over $\mathbb Z$. Then
$$
 c_F=\frac{\|Fv_t\|^2}{\|v_t\|^2}>0.
$$
Both squared norms are integers, so $c_F$ is rational. The matrix of $F^*F$ in the tabloid basis has integer entries, and every rational eigenvalue of an integer matrix is an integer. Thus $c_F$ is a positive integer.

Since $F$ commutes with the action of $S_m$, it also commutes with the symmetrizer $S_\chi$ for $\chi=\chi^\lambda$. For every $\lambda$-tableau $t$ we therefore have
$$
 S_\chi(Fv_t)=F(S_\chi v_t)=Fv_t.
$$
The coefficients of $Fv_t$ are integers, so $Fv_t\in L_{\lambda\mu}$. Consequently, for all $\lambda$-tableaux $t,t'$,
$$
 d_{\lambda\mu}\mid\langle Fv_t,Fv_{t'}\rangle,\qquad
 \langle Fv_t,Fv_{t'}\rangle=c_F\langle v_t,v_{t'}\rangle.
$$
Taking the greatest common divisor over all pairs $t,t'$ gives
$$
 d_{\lambda\mu}\mid c_Fd_\lambda.
$$
A possible approach is to use the semi-standard homomorphisms of James \cite{james} and determine these scalars. The multiplicity-one classification specifies the candidate pairs. It remains open whether they always yield a witness for Conjecture B.

\section*{Declaration of AI use}
During the preparation of this work the author used OpenAI's public model GPT-6.2(6.3) Astra to help develop mathematical arguments and the verification program. The presentation of the statements and their proofs have been simplified by the author so that the reader understand them easily. The author takes responsibility for the manuscript.

\clearpage
\appendix
\section{Exact verification in Python}\label{app:python}
\paragraph{Partitions of integers up to 50.}
The first calculation prints the count and the list of surviving partitions in Theorem \ref{finite}. Indices in the hook product start at zero. The optional second calculation prints $96$. Both use only the standard library.
\small
\begin{verbatim}
# Python 3.9 or later. All arithmetic is exact.
from math import factorial, prod, gcd, lcm, comb
from collections import Counter

def partitions(n, cap):
    if n == 0:
        yield ()
    for i in range(1, min(n, cap)+1):
        for tail in partitions(n-i, i):
            yield (i,) + tail

def survives(rows):
    R = prod(map(factorial, rows))
    A = prod(factorial(v)**r for r,v in Counter(rows).items())
    heights = Counter(j for r in rows for j in range(r))
    H = prod(r-j+heights[j]-i-1
             for i,r in enumerate(rows) for j in range(r))
    q = H // gcd(H,R)
    if A % q:
        return False
    a = sorted(heights.values())
    C = prod(map(factorial,a))
    dp = [1]
    for b,c in zip(a,a[1:]):
        dp = [comb(c,k)*lcm(*dp[:b-k+1]) for k in range(b+1)]
    L = lcm(*dp)
    assert C % L == 0
    return (C//L) % q == 0

count, left = 0, []
for m in range(3,51):
    for rows in partitions(m,m):
        if len(rows)==1 or rows[0]==1:
            continue
        count += 1
        if survives(rows):
            left.append(rows)
print(count,left)

# Optional independent pairing in degree 25.
from itertools import permutations
from functools import lru_cache
cols = [(0,2,1),(3,0,4),(5,6,1),(6,4,2,0),
        (3,1,0,6),(5,1,5,3),(3,2,2,4)]

@lru_cache(None)
def pairing(i, unused):
    if i == len(cols):
        return 1
    total = 0
    for p in permutations(range(len(cols[i]))):
        sets = list(unused)
        inv = sum(x>y for j,x in enumerate(p) for y in p[j+1:])
        for c,x in zip(cols[i],p):
            if x not in sets[c]:
                break
            inv += sum(y<x for y in sets[c])
            sets[c] = sets[c] - {x}
        else:
            total += (-1)**inv * pairing(i+1,tuple(sets))
    return total

initial = tuple(frozenset(range(h)) for h in [4]*4+[3]*3)
print(abs(pairing(0,initial)))
\end{verbatim}
\normalsize

\paragraph{Partitions with three to ten columns.}
The program below reproduces both tables in Theorem~\ref{ten} and can be run independently of the first program. Since $u\le256$ and $w\le10$, every prime at most $M=\max\{w,u\}$ is in the list \texttt{primes}. A hook length $h$ may exceed $256$. The function \texttt{allowed} divides out all powers
of each prime at most $M$. The remaining integer is one precisely when $h$ has no prime divisor greater than $M$.

The function \texttt{possible\_heights} implements the two stopping rules in the proof of Theorem~\ref{ten}. The function \texttt{candidates} then reconstructs the partitions from their first-column hook lengths. For fixed $w$, $u$ and $s$, increasing $x$ by one adds at most one integer to the list of allowed hook lengths, while the number of hooks to be chosen increases by one. Thus if the list has fewer than $x-1$ members, the program may
skip all larger values of $x$ for this $w,u,s$. For the seven shapes that satisfy $q_\lambda\mid A_\lambda$, the function \texttt{check} verifies
the hypotheses of Theorem~\ref{path}, computes the corresponding pairing and checks that it is not divisible by $q_\lambda$.
\small
\begin{verbatim}
# Python 3.9 or later. All arithmetic is exact.
# w is the number of columns, s the number of rows, and x = a_2.
from bisect import bisect_right
from collections import Counter
from functools import lru_cache
from itertools import combinations
from math import comb, factorial, gcd, isqrt, prod

primes = [p for p in range(2, 257)
          if all(p % j for j in range(2, isqrt(p)+1))]


@lru_cache(maxsize=8192)
def allowed(h, M):
    for p in primes:
        if p > M:
            break
        while h % p == 0:
            h //= p
    return h == 1


def possible_heights(w, u, r):
    interval_factor = factorial(u + w - 2)
    row_bound = w**u * factorial(u)**w
    s = max(2, 2*u - 1)
    while True:
        lower = (s-u+2)**u
        if u > r and lower > interval_factor * (s+w-1)**r:
            return
        # For s > 2u we have x = u.
        if s > 2*u and lower > row_bound:
            return
        yield s
        s += 1


def candidates(w):
    for u in range(1, 257):
        M = max(w, u)
        r = bisect_right(primes, M)
        for s in possible_heights(w, u, r):
            top = s + w - 1
            if not allowed(top, M):
                continue
            last_x = s if s <= 2*u else u
            for x in range(u, last_x+1):
                if (s-x+2)**x > w**x * factorial(x)**w:
                    continue
                other = [h for h in range(s-x+2, top)
                         if allowed(h, M)]
                if len(other) < x-1:
                    break
                for choice in combinations(other, x-1):
                    hooks = sorted(choice, reverse=True)
                    rows = (w,) + tuple(
                        h-s+i for i, h in enumerate(hooks, 2))
                    yield rows + (1,) * (s-x)


def check(rows):
    heights = [sum(length > j for length in rows) for j in range(rows[0])]
    hook_product = prod(length-j+heights[j]-i-1
                        for i, length in enumerate(rows)
                        for j in range(length))
    row_product = prod(factorial(length) for length in rows)
    q = hook_product // gcd(hook_product, row_product)
    james = prod(factorial(count)**length
                 for length, count in Counter(rows).items())
    if james % q:
        return True

    # Use column interchanges for the seven remaining shapes.
    sizes = witnesses[rows]
    if len(sizes) != len(heights)-1:
        raise ValueError(rows)
    for i, j, h in zip((0,) + sizes, sizes + (0,), heights):
        if min(i, j) < 0 or i+j > h:
            raise ValueError(rows)
    denominator = prod(comb(h, k) for h, k in zip(heights, sizes))
    value, remainder = divmod(prod(map(factorial, heights)), denominator)
    if remainder or value % q == 0:
        raise ArithmeticError(rows)
    print("   ", rows, "q =", q, "pairing =", value)
    return False


witnesses = {
    (3, 3): (1, 1),
    (5, 5, 5, 1, 1, 1): (0, 1, 1, 1),
    (7, 7): (0, 1, 1, 1, 1, 1),
    (7, 7, 7): (1, 1, 1, 1, 1, 1),
    (7, 7, 3, 1): (1, 0, 0, 1, 1, 1),
    (7, 7, 7, 4): (0, 2, 2, 2, 1, 1),
    (7, 7, 7, 5): (0, 2, 2, 2, 2, 1),
}


if __name__ == "__main__":
    print("width, candidates, James, interchanges")
    for width in range(3, 11):
        total = by_james = 0
        for shape in candidates(width):
            total += 1
            by_james += check(shape)
        print(width, total, by_james, total-by_james, flush=True)
\end{verbatim}
\normalsize

\clearpage
\section{A uniform bound for the gcd of polytabloid inner products}
\label{app:gram}
We prove the divisibilities used in \eqref{eq:height-bound} of Section~\ref{sec:families}. Recall from Section~\ref{sec:orb} that
we take the tabloids of shape $\eta$ to be orthonormal in $M^\eta_{\C}$. For a tableau $t$ of this shape, $C_t$ denotes
its column stabilizer. We have
$$
 v_t=\sum_{g\in C_t}\operatorname{sgn}(g)\{gt\},\qquad
 d_\eta=\gcd_{t,t'}\langle v_t,v_{t'}\rangle,
$$
where $t,t'$ range over all tableaux of shape $\eta$ on the same set of entries. All these inner products are integers. Since $v_t$ has
coefficient one at $\{t\}$, the gcd is positive.

\begin{thm}\label{thm:gram-bound}
For each positive integer $r$ put
$$
 b_r=\prod_{i=1}^{r-1}\frac{(2i)!}{i!},
 \qquad B_r=\prod_{h=1}^r b_h,
 \qquad b_1=B_1=1.
$$
For every positive integer $a$ we have $d_{(a^r)}\mid b_r$. More generally, let $\mathcal H(\eta)$ be the set of distinct heights of the columns of a partition $\eta$. Then
$$
 d_\eta\mid\prod_{h\in\mathcal H(\eta)} b_h.
$$
In particular, $d_\eta\mid B_r$ whenever $\ell(\eta)\le r$.
\end{thm}

For instance, when $\eta=(a^3)$ we have $\langle v_t,v_t\rangle=6^a$, since each of the $a$ columns admits six permutations and they give
distinct tabloids. Yet $d_{(a^3)}$ divides $24$ for every $a$. The main step is to treat a rectangle with $r$ rows and $a$ columns.
We shall express a certain trace as an integral linear combination of inner products of polytabloids of this shape. We then use the
staircase diagram $(r-1,r-2,\ldots,1)$ to show that this trace is equal to $b_r$ for every $a$. Finally, we separate the columns of an
arbitrary diagram according to their heights.

\paragraph{Rectangular polytabloids and alternating operators.}
For $r=1$ each polytabloid is the unique tabloid of its shape and $d_{(a)}=1$. Fix $r\ge2$ and let $U=\C^r$ with orthonormal basis
$e_1,\ldots,e_r$. For a finite ordered set $S$, write $U^{\otimes S}$ for the tensor power with one factor for each element of $S$.
As in Section~\ref{sec:orb}, the permutation operator $P_g$ sends the factor at $x$ to the factor at $g(x)$, so that
$P_gP_h=P_{gh}$. When we enlarge the indexing set, we extend each permutation by fixing the new elements and each operator by
the identity on the new factors.

For $I\subseteq S$, let $S_I$ be the set of permutations of $I$ extended by the identity outside $I$. Define the unnormalized
alternating operator
$$
 \mathcal{A}_I=\sum_{g\in S_I}\operatorname{sgn}(g)P_g.
$$
On $r$ factors put
$$
 \omega=\sum_{\sigma\in S_r}\operatorname{sgn}(\sigma)
          e_{\sigma(1)}\otimes\cdots\otimes e_{\sigma(r)}.
$$
Then $\mathcal{A}_{\{1,\ldots,r\}}x=\langle x,\omega\rangle\omega$, where the inner product is linear in the first argument.
Indeed, both sides vanish on a basis tensor with a repeated entry. On a basis tensor with distinct entries both sides give $\omega$
multiplied by the sign of the corresponding permutation.

\paragraph{The trace of a product of alternating operators.}
Let $Z_1,\ldots,Z_a$ be disjoint ordered sets of size $r$, and write $Z$ for their union, ordered by listing $Z_1$ first, then
$Z_2$, and so on. Let $t$ be the tableau of shape $(a^r)$ whose $j$th column consists of the entries of $Z_j$ in the given order.

For a tabloid $F$ of this shape on $Z$, let $\rho_F(x)$ be the number of the row containing $x$. Identify $Z$ in its given order
with $\{1,\ldots,ar\}$. Take $\alpha$ to consist of $a$ copies of $1$, then $a$ copies of $2$, and so on up to $a$ copies of $r$.
The map $\Phi_\alpha$ of Section~\ref{sec:orb} is then given by
$$
 \Phi_\alpha(F)=\bigotimes_{x\in Z}e_{\rho_F(x)}.
$$
This is an isometry into $U^{\otimes Z}$. Indeed, the row numbers of all entries determine the tabloid, so distinct tabloids give
distinct orthonormal basis tensors. Relabelling a tabloid by $g$ changes the row of $x$ to the former row of $g^{-1}(x)$. Thus the correspondence
commutes with the action of every permutation of $Z$.

Since $\Phi_\alpha(\{t\})=(e_1\otimes\cdots\otimes e_r)^{\otimes a}$, alternating independently in the columns of $t$ gives
$$
 \Phi_\alpha(v_t)=\omega^{\otimes a}=\Omega,\qquad
 \Phi_\alpha(v_{gt})=P_g\Omega .
$$
By the formula for the alternating operator on $r$ factors, the product $\mathcal{A}_{Z_1}\cdots\mathcal{A}_{Z_a}$ sends $x$ to
$\langle x,\Omega\rangle\Omega$. Consequently,
\begin{equation}\label{gram:rect-trace}
 \tr\bigl(P_g\mathcal{A}_{Z_1}\cdots\mathcal{A}_{Z_a}\bigr)
 =\langle P_g\Omega,\Omega\rangle
 =\langle v_{gt},v_t\rangle .
\end{equation}
Here we used the fact that the trace of $x\mapsto\langle x,v\rangle u$ is $\langle u,v\rangle$, which follows by summing its diagonal
entries in an orthonormal basis. In particular, $d_{(a^r)}$ divides every trace in \eqref{gram:rect-trace}. It is important here that the
alternating operators are unnormalized. No factorial occurs in the denominator of this identity.

\paragraph{The partial trace.}
We record two elementary rules for use below. For disjoint sets $S,Z$ and an operator $L$ on $U^{\otimes S}\otimes U^{\otimes Z}$,
define $\tr_Z L$ on $U^{\otimes S}$ by
$$
 \langle(\tr_Z L)x,y\rangle
   =\sum_f\langle L(x\otimes f),y\otimes f\rangle,
$$
where $f$ runs through the decomposable orthonormal basis of $U^{\otimes Z}$. Thus we sum over equal input and output indices
in the factors belonging to $Z$. This is the partial trace over $Z$. Taking the trace of the remaining factors gives $\tr L$.
For operators $B,C$ acting only on the remaining factors,
\begin{equation}\label{gram:pull}
 \tr_Z\bigl((B\otimes\mathrm{id})L(C\otimes\mathrm{id})\bigr)
      =B(\tr_Z L)C.
\end{equation}
Indeed, in the defining sum one replaces $x$ by $Cx$ and $y$ by $B^*y$. Traces over disjoint sets of factors can be taken successively
in any order because all the sums are finite.

In the case of a permutation operator we can evaluate the partial trace by deleting letters from cycles. If $z$ is a single letter and $\widehat g$ is obtained by deleting $z$ from the cycles of $g$, then
\begin{equation}\label{gram:delete}
 \tr_{\{z\}}P_g=
 \begin{cases}
   rP_{\widehat g},&g(z)=z,\\
   P_{\widehat g},&g(z)\ne z.
 \end{cases}
\end{equation}
In the first case all $r$ choices of the basis index at $z$ contribute. In the second case the index at $z$ must equal the index entering from
$g^{-1}(z)$. There is exactly one choice, and this index passes to $g(z)$. This joins the two neighbours of $z$ in its cycle.

\paragraph{Alternating operators on sets which may overlap.}
Formula~\eqref{gram:rect-trace} concerns disjoint sets of $r$ factors. For the staircase diagram we need to alternate repeatedly on sets
of $r-1$ factors, which may overlap. The following observation permits this change.

\begin{lem}\label{gram:trace-lemma}
Let $a\ge1$ and $r\ge2$. Let $I_1,\ldots,I_a$ be subsets of a finite set $S$, each of size $r-1$. Repetitions are allowed. For any permutations $\pi_0,\ldots,\pi_a$ of $S$ we have
$$
 d_{(a^r)}\mid
 \tr\bigl(P_{\pi_0}(\mathcal{A}_{I_1}P_{\pi_1})\cdots
               (\mathcal{A}_{I_a}P_{\pi_a})\bigr)
$$
on $U^{\otimes S}$, where $\dim U=r$.
\end{lem}

\begin{proof}
Since $P_\pi\mathcal{A}_I P_{\pi^{-1}}=\mathcal{A}_{\pi(I)}$, we can move all permutation operators to the left, changing the subsets but preserving
their sizes. It therefore suffices to consider $\tr(P_\pi\mathcal{A}_{I_1}\cdots\mathcal{A}_{I_a})$.

First enlarge a set $I$ of size $r-1$ by one letter $z$. Every permutation of $I\cup\{z\}$ can be written uniquely as a permutation
of $I$ followed by either the identity or one of the transpositions $(i\,z)$ with $i\in I$. Thus
$$
 \mathcal{A}_{I\cup\{z\}}=
 \left(\mathrm{id}-\sum_{i\in I}P_{(i\,z)}\right)\mathcal{A}_I,
$$
where $\mathrm{id}$ is the identity operator. By
\eqref{gram:pull} and \eqref{gram:delete},
\begin{equation}\label{gram:reduction}
 \tr_{\{z\}}\mathcal{A}_{I\cup\{z\}}=(r-(r-1))\mathcal{A}_I=\mathcal{A}_I .
\end{equation}

Next take a set $Z=\{z_1,\ldots,z_r\}$ disjoint from $S$. Write $I=\{i_1,\ldots,i_{r-1}\}$ and put $\rho=(i_1\,z_1)\cdots(i_{r-1}\,z_{r-1})$.
We claim that
\begin{equation}\label{gram:fresh}
 \tr_Z(P_\rho\mathcal{A}_Z)=\mathcal{A}_I .
\end{equation}
First trace over $z_r$. By \eqref{gram:reduction} this leaves $P_\rho\mathcal{A}_{Z\setminus\{z_r\}}$. For a permutation $\sigma$ of
$Z\setminus\{z_r\}$, write $\sigma(z_j)=z_{k(j)}$. In $\rho\sigma$ we have $i_j\mapsto z_j\mapsto i_{k(j)}$. Deleting $z_1,\ldots,z_{r-1}$ therefore gives the permutation $i_j\mapsto i_{k(j)}$ of $I$ with the same sign as $\sigma$. Every cycle meeting these deleted letters also meets $I$, so no
factor $r$ occurs. Summing with signs proves \eqref{gram:fresh}.

For example, if $r=3$, the two terms after tracing over $z_3$ are $P_\rho$ and $-P_{\rho(z_1\,z_2)}$. On deleting $z_1,z_2$ these
give $\mathrm{id}$ and $-P_{(i_1\,i_2)}$, respectively. Their sum is precisely $\mathcal{A}_{\{i_1,i_2\}}$.

For $1\le j\le a$, choose pairwise disjoint sets $Z_j$ of $r$ letters, all disjoint from $S$. Let $\rho_j$ be the permutation just
constructed for $I_j$ and $Z_j$. In the product below, the only factor acting on the letters of $Z_j$ is $P_{\rho_j}\mathcal{A}_{Z_j}$.
Thus \eqref{gram:pull} and \eqref{gram:fresh} allow us to replace this factor by $\mathcal{A}_{I_j}$ when taking the partial trace over $Z_j$, even if
$I_j$ meets some of the other sets $I_i$. Taking these partial traces successively gives the first equality below.
$$
\begin{aligned}
 \tr(P_\pi\mathcal{A}_{I_1}\cdots\mathcal{A}_{I_a})
 &=\tr\bigl(P_\pi(P_{\rho_1}\mathcal{A}_{Z_1})\cdots
                      (P_{\rho_a}\mathcal{A}_{Z_a})\bigr)\\
 &=\tr\bigl(P_{\pi\rho_1\cdots\rho_a}
                       \mathcal{A}_{Z_1}\cdots\mathcal{A}_{Z_a}\bigr).
\end{aligned}
$$
The traces on the right are taken over $S\cup Z$, where $Z=Z_1\cup\cdots\cup Z_a$. The second equality holds because $\rho_j$ fixes $Z_i$ for $i\ne j$.

Put $g=\pi\rho_1\cdots\rho_a$. Let $\widehat g$ be the permutation of $Z$ obtained by deleting the elements of $S$ from the cycles
of $g$, and let $c$ be the number of cycles of $g$ contained entirely in $S$. Each such cycle contributes a factor $r$ when
its last letter is deleted. Every other cycle retains at least one letter of $Z$ and contributes no such factor. Since the
operators $\mathcal{A}_{Z_j}$ act only on $Z$, \eqref{gram:pull}, \eqref{gram:delete} and \eqref{gram:rect-trace} give
$$
 \tr(P_g\mathcal{A}_{Z_1}\cdots\mathcal{A}_{Z_a})
 =r^c\tr(P_{\widehat g}\mathcal{A}_{Z_1}\cdots\mathcal{A}_{Z_a})
 =r^c\langle v_{\widehat g t},v_t\rangle ,
$$
where $t$ has columns $Z_1,\ldots,Z_a$ in their chosen orders. The last integer is divisible by $d_{(a^r)}$.
\end{proof}

\paragraph{The staircase diagram.}
For a Young diagram $D$ let $R(D)$ and $C(D)$ denote the permutations of its boxes within rows and within columns, respectively. On the
tensor factors indexed by its boxes put
$$
 \mathcal{R}(D)=\sum_{\sigma\in R(D)}P_\sigma,\qquad
 \mathcal{A}(D)=\sum_{\sigma\in C(D)}\operatorname{sgn}(\sigma)P_\sigma.
$$
We will use a simple cancellation. If a permutation $g$ carries two boxes of the same row into the same column, then
\begin{equation}\label{gram:cancel}
 \mathcal{A}(D)P_g\mathcal{R}(D)=0 .
\end{equation}
Indeed, let $\sigma$ transpose these two boxes. Then $P_\sigma\mathcal{R}(D)=\mathcal{R}(D)$, whereas $g\sigma g^{-1}$ transposes two boxes of one column. Writing $\gamma=g\sigma g^{-1}$, we have $\mathcal{A}(D)P_\gamma=-\mathcal{A}(D)$ and hence
$$
 \mathcal{A}(D)P_g\mathcal{R}(D)
 =\mathcal{A}(D)P_gP_\sigma\mathcal{R}(D)
 =\mathcal{A}(D)P_\gamma P_g\mathcal{R}(D)
 =-\mathcal{A}(D)P_g\mathcal{R}(D).
$$
This proves \eqref{gram:cancel}.

Take $D=\delta=(r-1,r-2,\ldots,1)$, and write $A=\mathcal{A}(\delta)$, $R=\mathcal{R}(\delta)$. Denote by $J_j$ the set of
boxes in column $j$. Let $w$ act on each row by moving its first box to the last position and every other box one place to the left.
For $r=4$, number the boxes as on the left below. The array on the right shows where $w$ moves their labels.
$$
 \begin{array}{|c|c|c|}\hline
  1&2&3\\\hline
  4&5&\multicolumn{1}{c}{}\\\cline{1-2}
  6&\multicolumn{2}{c}{}\\\cline{1-1}
 \end{array}
 \quad\xrightarrow{\ w\ }\quad
 \begin{array}{|c|c|c|}\hline
  2&3&1\\\hline
  5&4&\multicolumn{1}{c}{}\\\cline{1-2}
  6&\multicolumn{2}{c}{}\\\cline{1-1}
 \end{array}
 \qquad J_1=\{1,4,6\}.
$$
Define $T=P_w\mathcal{A}_{J_1}$. The first column has $r-1$ boxes, as required in Lemma~\ref{gram:trace-lemma}.

\begin{lem}\label{gram:stair}
For every integer $a\ge1$ we have $AT^aR=AR$.
\end{lem}

\begin{proof}
Expand $ATR$ as the signed sum of $AP_{w\sigma}R$ over the permutations $\sigma$ of the first column. The identity contributes $AR$ because $w$ permutes boxes within rows. If $\sigma\ne1$, some first box in a row of length $i$ moves to a row of length $j<i$. Indeed, the row lengths are distinct, and a permutation preserving or increasing every length must fix them all. Under $w\sigma$ this box goes to column $j$. The box in position
$j+1$ of its original row also goes to column $j$. Thus \eqref{gram:cancel} annihilates the term. This proves $ATR=AR$.

We next prove $ATA=|C(\delta)|\,AT$. For a transposition $\gamma$ within the first column, $\mathcal{A}_{J_1}P_\gamma=-\mathcal{A}_{J_1}$,
so $ATP_\gamma=-AT$. For a transposition within column $j>1$, $P_\gamma$ commutes with $\mathcal{A}_{J_1}$, and $w\gamma w^{-1}$ is
a transposition within column $j-1$. Again $ATP_\gamma=-AT$. These transpositions generate $C(\delta)$, so
$ATP_\gamma=\operatorname{sgn}(\gamma)AT$ for every $\gamma\in C(\delta)$. Summing with signs gives the required identity.

Now assume $AT^aR=AR$. Use $AT=ATA/|C(\delta)|$ to insert $A$ after the first $T$, then apply the induction hypothesis and use
$ATA=|C(\delta)|AT$ again. This gives
$$
 AT^{a+1}R
 =\frac{ATA\,T^aR}{|C(\delta)|}
 =\frac{AT(AR)}{|C(\delta)|}
 =ATR=AR .
$$
This completes the induction.
\end{proof}

\paragraph{Evaluation of the trace.}
Expand only the two outside factors $A$ and $R$ in $AT^aR$. For $\sigma\in C(\delta)$ and $\pi\in R(\delta)$ the corresponding term is
$$
 \operatorname{sgn}(\sigma)P_\sigma
   (P_w\mathcal{A}_{J_1})^a P_\pi.
$$
There are exactly $a$ occurrences of $\mathcal{A}_{J_1}$ in this term, and $|J_1|=r-1$. Lemma~\ref{gram:trace-lemma} applies with
$I_1=\cdots=I_a=J_1$. Thus $d_{(a^r)}$ divides the trace of every term in the expansion. By linearity of the trace and Lemma~\ref{gram:stair} we obtain
\begin{equation}\label{gram:constant}
 d_{(a^r)}\mid\tr(AT^aR)=\tr(AR).
\end{equation}
The right hand side is independent of $a$. We compute it here directly, including the normalization.

\begin{lem}\label{gram:content}
If $D$ is any Young diagram, then on $U^{\otimes D}$ one has
$$
 \tr\bigl(\mathcal{A}(D)\mathcal{R}(D)\bigr)=\prod_{(i,j)\in D}(r+j-i),
 \qquad r=\dim U.
$$
Rows and columns are numbered from the top and left, respectively.
\end{lem}

\begin{proof}
Choose a removable box $x=(i,j)$ of $D$ and put $D'=D\setminus\{x\}$. Write $A'=\mathcal{A}(D')$ and $R'=\mathcal{R}(D')$, extended to fix the factor
at $x$. Let $Y$ be the $i-1$ boxes above $x$ in its column and $Z$ the $j-1$ boxes to its left in its row. By separating the
permutations which fix $x$ we get
$$
 \mathcal{A}(D)\mathcal{R}(D)=
 A'\left(\mathrm{id}-\sum_{y\in Y}P_{(x\,y)}\right)
   \left(\mathrm{id}+\sum_{z\in Z}P_{(x\,z)}\right)R' .
$$
Indeed, if a column permutation $g$ has $g^{-1}(x)=y\ne x$, then $y\in Y$ and $g(x\,y)$ fixes $x$. Hence $g$ is uniquely
of the form $g'(x\,y)$ with $g'\in C(D')$. The transposition contributes a minus sign. Similarly, if a row permutation $h$
has $h(x)=z\ne x$, then $z\in Z$ and $(x\,z)h$ fixes $x$. Thus $h=(x\,z)h'$ with $h'\in R(D')$.

Take the partial trace over $x$. The identity term gives $rA'R'$. Each single transposition gives $A'R'$ with its indicated sign,
by \eqref{gram:delete}. Each mixed term gives $-A'P_{(y\,z)}R'$, because deleting $x$ from the cycle of $(x\,y)(x\,z)$ leaves
$(y\,z)$. All these mixed terms vanish. Indeed, write $y=(i',j)$ and $z=(i,j')$. The box $u=(i',j')$ belongs to $D'$. The boxes $y,u$ lie in one row, and $(y\,z)$ sends them to $z,u$ in one column. Apply \eqref{gram:cancel} in $D'$.

The partial trace is therefore
$$
 (r-|Y|+|Z|)A'R'=(r+j-i)A'R'.
$$
Repeated removal of a corner proves the formula, since the trace for the empty diagram is one.
\end{proof}

\begin{proof}[Proof of Theorem~\ref{thm:gram-bound}]
We have already dealt with $r=1$. Suppose $r\ge2$ and apply Lemma~\ref{gram:content} to $D=\delta$. In the staircase $\delta$ the row of length $i$ has row number $r-i$. Its contribution is
$$
 \prod_{j=1}^i\bigl(r+j-(r-i)\bigr)
   =\prod_{j=1}^i(i+j)=\frac{(2i)!}{i!}.
$$
It follows that $\tr(AR)=b_r>0$. Together with \eqref{gram:constant} this proves the assertion for rectangles of every width, including $a=1$.

Now let $\eta$ be an arbitrary partition. For every $h\in \mathcal H(\eta)$ let $a_h$ be the number of columns of height $h$ and put
$\eta(h)=(a_h^h)$. Set aside a set $X_h$ of $ha_h$ entries for these columns, with the sets $X_h$ pairwise disjoint and their union equal
to $\{1,\ldots,|\eta|\}$.

For each $h$ take arbitrary tableaux $t_h,t'_h$ of shape $\eta(h)$ on $X_h$. Place their columns in the diagram of $\eta$ in order of
decreasing height, obtaining two tableaux $t,t'$. Then
$$
 \langle v_t,v_{t'}\rangle
   =\prod_{h\in \mathcal H(\eta)}\langle v_{t_h},v_{t'_h}\rangle.
$$
This is the construction in the proof of Proposition~\ref{columns}. Indeed, the choices of column permutations for the different $X_h$
are independent, and their signs multiply. Two resulting tabloids are equal precisely when their corresponding rows have the same
intersection with every $X_h$. Thus in the expansion of the inner product both the signs and the conditions for equality separate into
the indicated factors.

Since $d_\eta$ divides every such product, we may take the gcd over each pair $t_h,t'_h$ in turn. To see this, hold all the other
pairs fixed. If $c$ is the product of their pairings, the gcd of the integers $c\langle v_{t_h},v_{t'_h}\rangle$ is $|c|d_{\eta(h)}$, since relabelling preserves all pairings. Repeating this for every height gives
$$
 d_\eta\mid\prod_{h\in \mathcal H(\eta)} d_{\eta(h)}
 \quad\text{and hence}\quad
 d_\eta\mid\prod_{h\in \mathcal H(\eta)} b_h.
$$
If $\ell(\eta)\le r$, all these heights belong to $\{1,\ldots,r\}$. Thus the product over these heights divides $B_r$, as required.
\end{proof}

\par\medskip
\noindent\begin{minipage}{\linewidth}
\small\raggedright
\textsc{Mohammad Shahryari}\\
Department of Mathematics, College of Science, Sultan Qaboos University, Muscat, Oman\\
\textit{Email}\quad\texttt{m.ghalehlar@squ.edu.om}
\end{minipage}
\end{document}